\documentclass[11pt,reqno]{amsart}
\usepackage[T1]{fontenc}
\usepackage{graphicx,pgfplots}
\pgfplotsset{compat=1.18}
\usepackage{lmodern}
\usepackage{amsmath,amssymb,mathtools,mathrsfs}
\usepackage{microtype}
\usepackage{xcolor}
\usepackage{enumitem}
\usepackage{placeins}
\usepackage[a4paper,margin=28mm]{geometry}
\usepackage[colorlinks=true,linkcolor=blue,citecolor=blue,urlcolor=blue]{hyperref}
\numberwithin{equation}{section}
\newtheorem{theorem}{Theorem}[section]
\newtheorem{lemma}[theorem]{Lemma}

\newtheorem{proposition}[theorem]{Proposition}

\theoremstyle{definition}

\theoremstyle{remark}
\newtheorem{remark}[theorem]{Remark}
\newtheorem*{remark*}{Remark}
\newcommand{\R}{\mathbb R}
\newcommand{\dd}{\,\mathrm{d}}
\newcommand{\norm}[1]{\lVert #1\rVert}
\newcommand{\pair}[2]{\langle #1,#2\rangle}
\setlist[enumerate]{leftmargin=*,label=\textup{(\roman*)}}

\newcommand{\Om}{\Omega}
\hypersetup{
  pdftitle={Universal boundedness and sharp growth and decay rates for nonlinearly damped wave equations},
  pdfauthor={Menglan Liao}
}

\title[Universal boundedness and sharp growth and decay rates]
{Universal boundedness and sharp growth and decay rates for nonlinearly damped wave equations}
\author[M. Liao]{Menglan Liao}
\address{School of Mathematics, Hohai University, Nanjing, 210098, China \&
Laboratory of Mathematical Modeling and Intelligent Computing for Water Systems, Hohai University, Nanjing, 211100, China.}
\email{liaoml@hhu.edu.cn}
\thanks{This work was supported by the National Natural Science Foundation of China (12401290) and the Natural Science Foundation of Jiangsu Province (BK20230946).}
\date{}

\begin{document}
\begin{abstract}
We study universal boundedness and sharp time-dependent bounds for a wave equation with power-law damping and restoring force under homogeneous Dirichlet or Neumann boundary conditions. We prove that, at every positive time, the Dirichlet solution map has bounded image in the energy space if and only if the restoring exponent $\beta$ exceeds the damping exponent $\alpha$. For $0<\alpha<\beta$, we determine the sharp short-time orders of the energy, displacement, gradient, and velocity, including the time average of the squared velocity norm. We also establish sharp long-time rates under both boundary conditions. These bounds resolve the two open questions posed by Ghisi, Gobbino, and Haraux
(J.~Math. Pures Appl. \textbf{142} (2020), 184--203) on Dirichlet boundedness
and the sharpness of decay rates uniform in the initial data.
\end{abstract}
\maketitle
\vspace{-26pt}
\setcounter{tocdepth}{2}
\tableofcontents
\section{Introduction}\label{sec:introduction}

Let $\Om\subset\R^N$ be a bounded connected domain with smooth
boundary and assume $H^1(\Om)\hookrightarrow L^{2\beta+2}(\Om)$.
We consider the wave equation
\begin{equation}\label{eq1.1}
 u_{tt}(t)-\Delta u(t)-\lambda u(t)
 +b|u(t)|^\beta u(t)+c|u_t(t)|^\alpha u_t(t)=0,
\end{equation}
where $b,c>0$, $\alpha>0$, $\beta\ge0$, and $\lambda\in\mathbb R$.
We impose either homogeneous Dirichlet conditions with $\lambda<\lambda_1(\Om)$, where $\lambda_1(\Om)$ is the first Dirichlet eigenvalue of $-\Delta$, or homogeneous Neumann conditions with $\lambda=0$. We study when the energy at each positive time is
bounded independently of the initial state and determine the sharp time orders of such bounds. These sharp orders are for suprema over initial states. The initial data in a matching lower bound may depend on the observation time $t$, with a constant independent of $t$.

\subsection{Earlier results and the two open problems}

Ghisi, Gobbino, and Haraux \cite{GGH2020} studied universal bounds for second-order evolution equations, including the model
\begin{equation}\label{eq1.2}
 u_{tt}(t)-\Delta u(t)+|u(t)|^\beta u(t)+|u_t(t)|^\alpha u_t(t)=0.
\end{equation}
Their wave application in \cite[Section 4.1]{GGH2020} treats
\begin{equation}\label{eq1.3}
 u_{tt}(t)-\Delta u(t)+b|u(t)|^\beta u(t)-\lambda u(t)+c|u_t(t)|^\alpha u_t(t)-\mu u_t(t)=h(t),
\end{equation}
with $h\in L^\infty((0,T);L^2(\Om))$ and
\begin{equation}\label{eq1.4}
 (N-2)\beta\le 2.
\end{equation}
The parameters $\lambda,\mu$ are real and $b,c,\alpha,\beta$ are positive. In our setting, \eqref{eq1.4} is equivalent to the assumed Sobolev embedding for $N\ge3$ and is automatic for $N\le2$. For $0<\alpha<\beta$ under \eqref{eq1.4}, the values of $\gamma$ in \cite{GGH2020} for the short-time and long-time Neumann bounds are $\gamma_S$ and $\gamma_N$, respectively, given by
\begin{equation}\label{eq:gammas}
 \gamma_S=\min\left\{\frac{\alpha}{2},
       \frac{\beta-\alpha}{(\alpha+1)(\beta+2)}\right\},\quad
 \gamma_N=\max\left\{\frac{\alpha}{2},
       \frac{\beta-\alpha}{(\alpha+1)(\beta+2)}\right\}.
\end{equation}
Let $\norm{\cdot}_q$ denote the $L^q(\Om)$ norm.
When $0<\alpha<\beta$ and \eqref{eq1.4} holds, parts
\textup{(1)}, \textup{(2)}, and \textup{(4)} of
\cite[Proposition~4.1]{GGH2020} provide the following three estimates,
respectively, for weak solutions~of~\eqref{eq1.3}.

\begin{quote}
\raggedright
\begin{enumerate}[label=\textup{(\arabic*)}]
\item In both Neumann and Dirichlet cases, there exist two real numbers $\Gamma$ and $\Gamma_*$ such that any weak solution in $(0,T)$ satisfies
\begin{equation}\label{eq1.5}
 \norm{u_t(t)}_2^2+\norm{\nabla u(t)}_2^2
 +\norm{u(t)}_{\beta+2}^{\beta+2}
 \le \Gamma t^{-1/\gamma_S}+\Gamma_*,
 \quad 0<t<T.
\end{equation}

\item In the Neumann case, if we assume that $\lambda = \mu = 0$ and $h \equiv 0$, then there exists a real number $D$ such that any weak solution in $(0,+\infty)$ satisfies
\begin{equation}\label{eq1.6}
 \norm{u_t(t)}_2^2+\norm{\nabla u(t)}_2^2
 +\norm{u(t)}_{\beta+2}^{\beta+2}
 \le D t^{-1/\gamma_N},
 \quad \forall t\ge1.
\end{equation}

\setcounter{enumi}{3}
\item In the Dirichlet case, if we assume that $\lambda < \lambda_1(\Omega)$, $\mu = 0$, and $h \equiv 0$, then there exists a real number $D$ such that any weak solution in $(0,+\infty)$ satisfies
\begin{equation}\label{eq1.7}
 \norm{u_t(t)}_2^2+\norm{\nabla u(t)}_2^2
 \le D t^{-2/\alpha},
 \quad \forall t\ge1.
\end{equation}
\end{enumerate}
\end{quote}
Estimate \eqref{eq1.5} establishes universal boundedness at positive times when $0<\alpha<\beta$. The long-time estimates \eqref{eq1.6} and \eqref{eq1.7} motivate the sharpness question. In particular, the Dirichlet Poincar\'e’s inequality yields an
$L^2$ displacement bound of order $t^{-1/\alpha}$ from \eqref{eq1.7}. We restate the two questions from \cite[Section~5]{GGH2020} in our notation.

\begin{quote}
\raggedright
\textbf{Open Problem 1.}
Does there exist a counterexample to the uniform bound/decay property for solutions to equation \eqref{eq1.2} with Dirichlet boundary conditions, of course in the regime $0\le \beta \le \alpha$?

\medskip
\textbf{Open Problem 2.}
Are the estimates on $|\nabla u|$ provided by \eqref{eq1.6} optimal? Are the estimates on $u$, $u_t$ and $|\nabla u|$ provided by \eqref{eq1.7} optimal?

\end{quote}
We prove that the Dirichlet solution map has unbounded image at every positive time for $0\le\beta\le\alpha$. When $0<\alpha<\beta$, we determine the sharp large-time orders of the Dirichlet displacement, gradient, and velocity, and of the Neumann gradient and velocities with and without the mean. We also obtain sharp short-time orders under both
boundary conditions and sharp long-time Neumann energy and displacement orders.

Souplet \cite{S1998} constructed an unbounded global solution of the time-reversed scalar equation when $0<\beta\le\alpha$. By translating this trajectory and reversing time, one obtains solutions of the damped equation whose energy at any prescribed positive time is arbitrarily large. Spatially constant solutions of \eqref{eq1.2} under homogeneous Neumann conditions satisfy the same scalar equation. Under homogeneous Dirichlet conditions, a nonzero spatially constant profile is inadmissible, and the local power nonlinearities in \eqref{eq1.2} generally generate additional modes even when the initial data are multiples of a single Dirichlet eigenfunction. For the purely damped Dirichlet equation
\[
 u_{tt}(t)-\Delta u(t)+|u_t(t)|^\alpha u_t(t)=0,
\]
Ghisi, Gobbino, and Haraux \cite[Section~5]{GGH2020} invoke Carpio's construction of a global solution with unbounded energy as $t\to-\infty$ \cite[Theorem~1]{C1994} to rule out a universal bound. At $\beta=0$ in \eqref{eq1.1}, the linear terms $-\lambda u(t)$ and
$bu(t)$ combine into $-(\lambda-b)u(t)$. For $0<\beta\le\alpha$, the superlinear restoring term must be accounted for in estimating how much of a large initial displacement persists up to a fixed observation time. Haraux \cite[Remark~7]{H2025} expected universal boundedness to fail at every positive time when $\alpha\ge\beta$ and highlighted the difficulty of the Dirichlet case.

The optimality question is difficult even in one space dimension \cite[Section~5]{GGH2020}. The estimates discussed in \cite[Remark~4.2]{GGH2020} control displacement, gradient, and velocity
through a common energy bound. Since a single term can determine the sharp order of the total energy, identifying the sharp rate of each quantity requires separate upper and lower bounds. Haraux \cite{H2011} studied the decay and the oscillation threshold $\beta/(\beta+2)$ for the scalar equation governing spatially constant Neumann solutions. With $b=c=1$, Abdelli and Haraux \cite{AH2019} identified the sharp short- and long-time energy orders for this class of solutions. For a general Neumann solution, let $\bar u(t)$ denote its spatial mean. The zero-mean component $u(t)-\bar u(t)$ carries the entire spatial gradient and has velocity $u_t(t)-\bar u'(t)$. For the linearly damped Neumann problem, a displacement--velocity cross term combined with the zero-mean Poincar\'e's inequality yields exponential decay of $u(t)-\bar u(t)$ in $H^1$ and of $u_t(t)-\bar u'(t)$ in $L^2$ \cite[Proposition~5.1]{H2006}.

Carpio \cite{C1992} studied energy decay estimates with constants depending on the initial energy. See also \cite[Theorem~2.1 and Remark~2.5]{HZ1988} for algebraic decay estimates for nonlinearly damped Dirichlet waves. Haraux's question for the purely damped wave \cite[Problem~8.20]{H2019} asks whether the energy of a single solution with fixed initial data attains the order $t^{-2/\alpha}$ as $t\to\infty$. In this work, the sharp orders describe the supremum over all admissible initial data at each observation time.

\subsection{Methods of proof}

\textup{(i)} Theorem~\ref{thm2.3} uses two constructions to answer
Open Problem~1. When $0\le\beta<\alpha$, we take a large initial
displacement and zero initial velocity. Convexity relates
the energy loss to the change in displacement. Combined with the
dissipation identity, this estimate controls the displacement on
an interval whose length grows with the initial amplitude.
Testing the equation against the initial profile with a time weight
establishes a lower bound for the time average of the squared velocity norm. Time translation
then yields unboundedness of the velocity at each fixed positive time.
When $\beta=\alpha$, we choose the initial velocity so that the
nonlinear restoring force and damping cancel along an exponential
profile. An error energy estimate quantifies the convergence of
the normalized displacement and velocity to the profile and its time
derivative, uniformly on each fixed finite time interval.

\textup{(ii)} For Open Problem~2, the Dirichlet lower bounds in
Theorem~\ref{thm2.5} come from comparison with a free eigenmode
having the same initial data, as in the free-wave decomposition in
\cite{LT2001}. The phase makes the norms
of the free displacement and velocity comparable to the amplitude
at the observation time. We choose the amplitude for each observation
time to control the comparison error. Under Neumann conditions, we
use the mean-zero decomposition employed by Haraux for linear damping
\cite[Proposition~5.1]{H2006}. For $0<\alpha<\alpha_c:=\beta/(\beta+2)$, we adapt
the energy-weighted cross term of
\cite[proofs of Theorems~3.3 and~3.4]{GGH2020} to estimate the gradient
and mean-zero velocity. Strong monotonicity controls the projected
damping, and a scalar comparison for the spatial mean velocity yields
the full-velocity upper bound in Theorem~\ref{thm2.6} in this
range. Spatially constant solutions, with time translation when
needed, provide the matching full-velocity lower bound in this range
and the long-time Neumann lower bounds for energy and displacement
in Theorem~\ref{thm2.7}.

\textup{(iii)} Two oscillatory constructions establish the short-time
gradient and velocity lower bounds in Theorems~\ref{thm2.7}
and~\ref{thm2.8}. In Lemma~\ref{lem3.2}, Weyl's law and
spectral projector bounds
\cite[Propositions~2.2--2.3]{FL2025} allow us to choose a free-wave packet
whose velocity is controlled in the space-time norm $L^{\alpha+2}$.
Interpolation of the free displacement controls the restoring-force
term in the error energy estimate. At each observation time, the
same initial data give lower bounds for the gradient and velocity
at that time and for the time-averaged squared velocity. The velocity
bounds have the sharp order for $0<\alpha\le\alpha_c$. The packet
also provides the long-time Neumann lower bounds for the gradient and
mean-zero velocity. Large, rapidly oscillating initial displacements
lead to a second short-time gradient lower bound and yield the
displacement lower bound when $\alpha\ge\alpha_c$. When
$\alpha>\alpha_c$, the change in displacement and time translation
establish the sharp velocity lower bounds. When $\alpha<\alpha_c$, a
scalar profile yields the displacement lower bound, with finite
propagation used to transfer the profile to an interior region in
the Dirichlet problem.

\textup{(iv)} For the short-time velocity upper bound when
$\alpha>\alpha_c$ in Theorem~\ref{thm2.8}, localized energy
estimates control the change in the restoring force between nearby
times. Time-difference energy estimates also appear in the
precompactness argument of
\cite[proof of Theorem~5.1]{ABH2013}. Here weighted
dissipation leads to an integrated velocity-increment estimate that
controls the differences between successive dyadic averages. A
pointwise increment estimate then compares the final average with
the velocity at the prescribed time, giving the same sharp order
for the squared velocity as for its time average.

\section{Main Results}\label{sec:main-results}

\subsection{Energy formulation}

Let $\Om\subset\R^N$ be a fixed smooth, bounded, connected domain. For
\eqref{eq1.1} assume
\begin{equation}\label{eq:assumptions}
 b,c>0,\quad \alpha>0,\quad \beta\ge0,\quad H^1(\Om)\hookrightarrow L^{2\beta+2}(\Om).
\end{equation}
The two homogeneous boundary conditions and their energy spaces are
\begin{equation*}
\begin{aligned}
 \textup{(D)}\quad &u(t)|_{\partial\Om}=0,\quad
 \lambda<\lambda_1(\Om),\quad V=H_0^1(\Om),\\
 \textup{(N)}\quad &\partial_\nu u(t)|_{\partial\Om}=0,\quad
 \lambda=0,\quad V=H^1(\Om).
\end{aligned}
\end{equation*}
Let $\mathcal X = V\times L^2(\Omega)$, $(u_0,u_1) = (u(0),u_t(0))$, and let $\mathcal B = -\Delta - \lambda$ subject to the selected boundary condition. Denoting by $\langle\cdot,\cdot\rangle$ the $L^2$ inner product, we set
\begin{equation}\label{eq2.1}
 a_{\mathcal B}(u,v)=\int_\Om
 \bigl(\nabla u(x)\cdot\nabla v(x)-\lambda u(x)v(x)\bigr)\dd x.
\end{equation}
We also use $\mathcal B$ for the variational operator $\mathcal B:V\to V'$ defined by
\[
 \pair{\mathcal B u}{\varphi}_{V',V}=a_{\mathcal B}(u,\varphi),\quad u,\varphi\in V.
\]

Define
\begin{equation}\label{eq:energy-parts}
 P(u)=\frac{b}{\beta+2}\norm{u}_{\beta+2}^{\beta+2},\quad \mathcal E_{\mathcal B}(u)(t)=\frac12\bigl(\norm{u_t(t)}_2^2+a_{\mathcal B}(u(t),u(t))\bigr).
\end{equation}
\begin{equation}\label{eq2.2}
 E(t)=\mathcal E_{\mathcal B}(u)(t)+P(u(t)).
\end{equation}
Let us write
\[
 p=\alpha+2,\quad p'=\frac{p}{p-1},\quad f(s)=b|s|^\beta s,\quad g(s)=c|s|^\alpha s,
\]
with $f(s)=bs$ when $\beta=0$.
We write \(F\lesssim G\) for \(F\le C G\) and \(F\sim G\) for \(c_*G\le F\le C G\), with constants \(C,c_*>0\) independent of time and initial data in the stated range. Constants may depend on the domain and equation parameters and may change from line to line. Dependence on a fixed time horizon is denoted by \(c_T,C_T\).

Under \textup{(D)}, Poincar\'e's inequality is
\begin{equation}\label{eq2.3}
 \norm{u}_2^2\le\lambda_1(\Om)^{-1}\norm{\nabla u}_2^2,
 \quad u\in H_0^1(\Om).
\end{equation}
By \eqref{eq2.1}, \eqref{eq2.3}, and
$\lambda<\lambda_1(\Om)$, we have
\begin{equation}\label{eq2.4}
 \left(1-\frac{\max\{\lambda,0\}}{\lambda_1(\Om)}\right)\norm{\nabla u}_2^2
 \le a_{\mathcal B}(u,u)
 \le \left(1+\frac{|\lambda|}{\lambda_1(\Om)}\right)\norm{\nabla u}_2^2,
 \quad u\in H_0^1(\Om),
\end{equation}
and therefore
\begin{equation}\label{eq2.5}
 a_{\mathcal B}(u,u)\sim\norm{u}_{H^1}^2,\quad u\in H_0^1(\Om).
\end{equation}
Under \textup{(N)}, we have
\begin{equation}\label{eq2.6}
 a_{\mathcal B}(u,u)=\norm{\nabla u}_2^2,
 \quad u\in H^1(\Om).
\end{equation}
Moreover, the mean-zero Poincar\'e's inequality takes the form
\begin{equation}\label{eq2.7}
\norm{u}_{H^1}^2\le C a_{\mathcal B}(u,u),
 \quad u\in H^1(\Om),\quad
 \int_\Om u\dd x=0.
\end{equation}
Let $\mathcal I$ denote the identity operator.
In either case,
\begin{equation}\label{eq2.8}
 a_{\mathcal B+\mathcal I}(u,u)=a_{\mathcal B}(u,u)+\norm{u}_2^2\sim\norm{u}_V^2,
 \quad u\in V.
\end{equation}
Substituting the definitions of $P$ and $\mathcal E_{\mathcal B}$ from \eqref{eq:energy-parts} into
\eqref{eq2.2} and using \eqref{eq2.4}
and \eqref{eq2.6}, we obtain
\begin{equation}\label{eq2.9}
 E(t)\sim
 \norm{u_t(t)}_2^2+\norm{\nabla u(t)}_2^2+\norm{u(t)}_{\beta+2}^{\beta+2}.
\end{equation}

For $\beta>0$, the mean value theorem yields
\begin{equation}\label{eq2.10}
 |f(x)-f(y)|\le C(|x|^\beta+|y|^\beta)|x-y|,
 \quad x,y\in\R.
\end{equation}
By H\"older's inequality and the assumed Sobolev embedding,
\begin{equation}\label{eq2.11}
\begin{aligned}
 \norm{f(u)-f(w)}_2
 &\le C\norm{|u|^\beta+|w|^\beta}_{(2\beta+2)/\beta}
                   \norm{u-w}_{2\beta+2}\\
 &\le C\bigl(\norm{u}_{2\beta+2}^\beta
            +\norm{w}_{2\beta+2}^\beta\bigr)
          \norm{u-w}_{2\beta+2}\\
 &\le C\bigl(\norm{u}_V^\beta+\norm{w}_V^\beta\bigr)\norm{u-w}_V.
\end{aligned}
\end{equation}
For $\beta=0$, $f(u)=bu$ is bounded linear from $V$ to
$L^2(\Om)$.
For $u\in C([0,T];V)\cap C^1([0,T];L^2(\Om))$, the potential satisfies
\[
\begin{aligned}
 \frac{P(u(t+h))-P(u(t))}{h}
 &=\frac1h\int_0^1\frac{\dd}{\dd\theta}
             P\bigl(u(t)+\theta[u(t+h)-u(t)]\bigr)\dd\theta\\
 &=\pair{\displaystyle\int_0^1
          f\bigl(u(t)+\theta[u(t+h)-u(t)]\bigr)\dd\theta}
        {\dfrac{u(t+h)-u(t)}{h}}.
\end{aligned}
\]
The two factors converge in $L^2(\Om)$ to $f(u(t))$ and
$u_t(t)$, respectively, by continuity of $f:V\to L^2(\Om)$
and differentiability of $u$ in $L^2(\Om)$. It follows that
\begin{equation}\label{eq2.12}
 \frac{\dd}{\dd t}P(u(t))=\pair{f(u(t))}{u_t(t)}.
\end{equation}

Set $\mathcal W=V\cap L^p(\Om)$ with the sum norm and $Q_T=(0,T)\times\Om$.
For the energy-solution framework, see \cite[Section~4.1]{GGH2020} and
\cite[Proposition~II.2.2.1 and Theorem~II.3.2.1]{H1987}.
\begin{proposition}[Global energy solutions]\label{prop2.1}
Assume \eqref{eq:assumptions} and either \textup{(D)} or \textup{(N)}.
For every $(u_0,u_1)\in\mathcal X$, there is a unique solution of
\eqref{eq1.1} in time distributions with values in $\mathcal W'$, with
initial data $(u(0),u_t(0))=(u_0,u_1)$ and regularity
\begin{equation}\label{eq2.14}
 u\in C([0,\infty);V)\cap C^1([0,\infty);L^2(\Om)),\quad u_t\in L^p(Q_T)\quad\text{for every }T>0.
\end{equation}
The solution satisfies the dissipation identity
\begin{equation}\label{eq2.15}
 E(t)+c\int_s^t\norm{u_t(\tau)}_p^p\dd\tau=E(s),
 \quad 0\le s\le t.
\end{equation}
For each $T>0$, the state $U=(u,u_t)$ in $C([0,T];\mathcal X)$
and the velocity $u_t$ in $L^p(Q_T)$ depend continuously on the
initial data in $\mathcal X$. There are global strong solutions
$u_n$ such that, for every $T>0$,
$U_n=(u_n,u_{n,t})\in W^{1,\infty}(0,T;\mathcal X)$ and
\begin{equation}\label{eq:strong-convergence}
 U_n \longrightarrow U\quad\text{in }C([0,T];\mathcal X),\quad u_{n,t} \longrightarrow u_t\quad\text{in }L^p(Q_T).
\end{equation}
\end{proposition}

By autonomy and uniqueness, for every $s\ge t>0$, any state attained
at time $s$ can also be attained at time $t$ by restarting the
solution at time $s-t$.

The proof of Proposition~\ref{prop2.1} is given in Appendix~\ref{app:energy-solutions}.

For $0<\alpha<\beta$, the assumed Sobolev embedding ensures
$V\hookrightarrow L^p(\Om)$, so $\mathcal W=V$ with equivalent norms.
The strong approximants $U_n\in W^{1,\infty}(0,T;\mathcal X)$ satisfy
\[
 u_n\in W^{1,\infty}(0,T;V),\quad
 u_{n,tt}\in L^\infty(0,T;L^2(\Om))\hookrightarrow L^1(0,T;V').
\]
Thus $u_n\in W^{2,1}(0,T;V')$ and satisfies the equation in $V'=\mathcal W'$
almost everywhere, hence in $L^1(0,T;V')$, as required by
\cite[Definition~2.1 and Section~4.1]{GGH2020}. By the strong convergence in
$C([0,T];\mathcal X)$ stated in \eqref{eq:strong-convergence} and the embedding
$V\hookrightarrow L^{\beta+2}(\Om)$, the uniform bounds
\eqref{eq1.5}--\eqref{eq1.7} pass to the energy solution at each
positive time under their respective hypotheses.

\begin{proposition}[Energy and cross-term identities]\label{prop2.2}
Let $I$ be a bounded interval. Assume
\[
\begin{gathered}
 z\in C(I;V)\cap C^1(I;L^2(\Om)),\quad
 z_t\in L^p(I\times\Om),\\
 F\in L^1(I;L^2(\Om)),\quad
 G\in L^{p'}(I\times\Om),
\end{gathered}
\]
and that $z_{tt}+\mathcal B z=F+G$ in the sense of
$\mathcal W'$-valued distributions on $I^\circ$, i.e., for every
$\varphi\in C_c^\infty(I^\circ;\mathcal W)$,
\begin{equation}\label{eq2.16}
\begin{aligned}
 &-\int_I\pair{z_t(t)}{\varphi_t(t)}\dd t
 +\int_I a_{\mathcal B}(z(t),\varphi(t))\dd t\\
 &\quad=\int_I\pair{F(t)}{\varphi(t)}\dd t
 +\int_{I\times\Om}G(t,x)\varphi(t,x)\dd x\dd t.
\end{aligned}
\end{equation}
Then $\mathcal E_{\mathcal B}(z)$ is locally absolutely
continuous and satisfies, for almost every $t\in I$,
\begin{equation}\label{eq2.17}
 \frac{\dd}{\dd t}\mathcal E_{\mathcal B}(z)(t)
 =\pair{F(t)}{z_t(t)}
 +\int_\Om G(t,x)z_t(t,x)\dd x.
\end{equation}
If $z\in L^p(I\times\Om)$, then
$t\mapsto\pair{z(t)}{z_t(t)}$ is locally absolutely
continuous and satisfies, for almost every $t\in I$,
\begin{equation}\label{eq2.18}
 \frac{\dd}{\dd t}\pair{z(t)}{z_t(t)}
 =\norm{z_t(t)}_2^2-a_{\mathcal B}(z(t),z(t))
 +\pair{F(t)}{z(t)}
 +\int_\Om G(t,x)z(t,x)\dd x.
\end{equation}
Under their respective assumptions, both identities hold
in integrated form for all $s,t\in I$ with $s\le t$.
\end{proposition}
Fix a compact subinterval $J\subset I$. The integrated form of
\eqref{eq2.17} on $J$ follows from \cite[Theorem~4.1]{S1966}
with $H=L^2(\Om)$, $W=L^p(\Om)$ and $Z=L^p(J\times\Om)$
in the notation of that reference.
For \eqref{eq2.18}, the additional assumption on $z$ and the fact
that $z_t\in L^p(I\times\Om)$ imply
$z\in W^{1,p}(I;L^p(\Om))\subset C(I;L^p(\Om))$.
Together with $z\in C(I;V)$, this yields $z\in C(I;\mathcal W)$.
The equation implies $z_{tt}\in L^1(J;\mathcal W')$.
On $J$, we now apply
\cite[Theorem~3.1]{S1966} to $(z,z_t)$ with the symmetric
operator interchanging the two components, taking
$V=L^2(\Om)\times L^2(\Om)$,
$W=L^2(\Om)\times\mathcal W'$ and
$Z=L^1(J;W)$ in the notation of that reference.
Indeed, $(z_t,z_{tt})\in Z$ and
$(z_t,z)\in Z'=L^\infty(J;L^2(\Om)\times\mathcal W)$.
The associated quadratic form is $2\pair{z(t)}{z_t(t)}$.
Dividing the resulting identity by two, we obtain, for $s,t\in J$ with $s\le t$,
\[
 \pair{z(t)}{z_t(t)}-\pair{z(s)}{z_t(s)}
 =\int_s^t\left(\norm{z_t(\tau)}_2^2+
   \pair{z_{tt}(\tau)}{z(\tau)}_{\mathcal W',\mathcal W}\right)\dd\tau.
\]
Substituting the equation for $z_{tt}$ yields the
integrated form of \eqref{eq2.18}.
Local absolute continuity and both differential identities
follow from the local integrability of the respective
right-hand sides.

\subsection{Statements of the main results}
\begin{theorem}[Failure of universal boundedness under Dirichlet
conditions]\label{thm2.3}
Assume \textup{(D)} and $0\le\beta\le\alpha$.
For each
$(u_0,u_1)\in\mathcal X$, let $u$ be the global energy solution of
\eqref{eq1.1}. Then, for every fixed $t>0$,
\begin{equation}\label{eq2.19}
 \sup_{(u_0,u_1)\in\mathcal X}\norm{u(t)}_2
 =\sup_{(u_0,u_1)\in\mathcal X}\norm{u_t(t)}_2
 =\sup_{(u_0,u_1)\in\mathcal X}\norm{\nabla u(t)}_2
 =+\infty.
\end{equation}

Furthermore, fix a nonzero real-valued
$\phi\in C_c^\infty(\Om)$. For $A\ge1$, let $u_A$ denote
the solution of \eqref{eq1.1} with the initial data specified
below. Then the following quantitative estimates hold.

\begin{enumerate}
\item If $\beta=\alpha$, set $\kappa=(b/c)^{1/(\alpha+1)}$
and take $(u_A(0),u_{A,t}(0))=(A\phi,-\kappa A\phi)$.
For every $T>0$, there exists $C_T>0$ such that,
for all $A\ge1$,
\begin{equation}\label{eq2.20}
 \sup_{0\le t\le T}
 \left(
 \norm{A^{-1}u_A(t)-e^{-\kappa t}\phi}_{H^1}
 +\norm{A^{-1}u_{A,t}(t)+\kappa e^{-\kappa t}\phi}_2
 \right)
 \le C_T A^{-\alpha/[2(\alpha+1)]}.
\end{equation}

\item If $0\le\beta<\alpha$, take
$(u_A(0),u_{A,t}(0))=(A\phi,0)$.
There exist constants $c_*,s_0>0$ such that, for every $A\ge1$,
\begin{equation}\label{eq2.21}
 \norm{\nabla u_A(t)}_2\ge c_*A,
 \quad 0\le t\le s_0A^{(\alpha-\beta)/(\alpha+1)}.
\end{equation}
Moreover, there exists a constant $s_1>0$
such that the estimates
\begin{align}
\norm{A^{-1}u_A(t)-\phi}_2
&\sim tA^{-(\alpha-\beta)/(\alpha+1)},
\label{f2}\\
\frac1t\int_t^{2t}\norm{u_{A,t}(s)}_2^2\dd s
&\sim A^{2(\beta+1)/(\alpha+1)}
\label{f1}
\end{align}
hold uniformly for all $A\ge1$ and $t$
satisfying
\begin{equation}\label{eq:time-window}
 s_1A^{-\alpha(\beta+1)/(\alpha+1)}
 \le t\le s_0A^{(\alpha-\beta)/(\alpha+1)}.
\end{equation}
\end{enumerate}
All constants may depend on $\phi$ but are independent of $A$.
\end{theorem}

\begin{remark}
Under \textup{(D)}, for each $t>0$, the image of
$\mathcal X$ at time $t$ is bounded in $\mathcal X$
if and only if $\beta>\alpha$.
The same criterion holds for
$\sup_{(u_0,u_1)\in\mathcal X}E(t)<\infty$.
Indeed, \eqref{eq1.5}, \eqref{eq2.3} and \eqref{eq2.9}
imply both bounds when $\beta>\alpha$, whereas
\eqref{eq2.19} and \eqref{eq2.9} rule them out
when $\beta\le\alpha$.
\end{remark}

For $0<\alpha<\beta$, using the exponents in \eqref{eq:gammas}, define
\begin{equation}\label{eq:rates}
\begin{gathered}
 r_1=\frac2\alpha,\quad
 r_2=\frac{(\alpha+1)(\beta+2)}{\beta-\alpha},\quad
 r_V=\frac{2(\beta+1)}{\beta-\alpha},\\
 r_N=\min\{r_1,r_2\}=\frac1{\gamma_N},\quad
 r_S=\max\{r_1,r_2\}=\frac1{\gamma_S},\quad
 \alpha_c=\frac{\beta}{\beta+2}.
\end{gathered}
\end{equation}
We obtain
\begin{align}
r_2<r_V<r_1 \quad &\text{if }0<\alpha<\alpha_c, \label{eq2.22}\\
r_1=r_2=r_V \quad &\text{if }\alpha=\alpha_c, \label{eq2.23}\\
r_1<r_V<r_2 \quad &\text{if }\alpha_c<\alpha<\beta. \label{eq:above-critical}
\end{align}

\begin{theorem}[Sharp long-time bounds under Dirichlet conditions]
\label{thm2.5}
Assume \textup{(D)} and $0<\alpha<\beta$. There exist constants
$C,c_*>0$, independent of the observation time and the initial data,
such that for every $t\ge1$,
\begin{equation}\label{eq2.24}
 \sup_{(u_0,u_1)\in\mathcal X}
 \bigl(\norm{u(t)}_2^2+\norm{u_t(t)}_2^2+\norm{\nabla u(t)}_2^2\bigr)
 \le Ct^{-r_1}.
\end{equation}
For each $t\ge1$, there exist initial data $(u_0,u_1)\in\mathcal X$, such that the corresponding solution
satisfies
\begin{equation}\label{eq2.25}
 \min\{\norm{u(t)}_2^2,\norm{u_t(t)}_2^2,\norm{\nabla u(t)}_2^2\}
 \ge c_*t^{-r_1}.
\end{equation}
\end{theorem}

\begin{theorem}[Sharp long-time bounds under Neumann conditions]
\label{thm2.6}
Assume \textup{(N)} and $0<\alpha<\beta$. For each solution $u$,
define its spatial mean by
\begin{equation}\label{eq2.26}
 \bar u(t)=\frac{1}{|\Om|}\int_\Om u(t,x)\dd x.
\end{equation}
There exist constants $C,c_*>0$, independent of the observation
time and the initial data, such that for every $t\ge1$,
\begin{equation}\label{eq2.27}
 \sup_{(u_0,u_1)\in\mathcal X}
 \bigl(\norm{u_t(t)-\bar u'(t)}_2^2+\norm{\nabla u(t)}_2^2\bigr)
 \le Ct^{-r_1}.
\end{equation}
For each $t\ge1$, there exist initial data $(u_0,u_1)\in\mathcal X$, such that the corresponding solution
satisfies
\begin{equation}\label{eq2.28}
 \min\bigl\{\norm{u_t(t)-\bar u'(t)}_2^2,\norm{\nabla u(t)}_2^2\bigr\}
 \ge c_*t^{-r_1}.
\end{equation}
Moreover, for every $t\ge1$, the full velocity satisfies
\begin{equation}\label{eq2.29}
 \sup_{(u_0,u_1)\in\mathcal X}\norm{u_t(t)}_2^2
 \sim t^{-\min\{r_1,r_V\}}.
\end{equation}
\end{theorem}

\begin{theorem}[Sharp energy, gradient, and displacement bounds]
\label{thm2.7}
Assume $0<\alpha<\beta$ and fix either \textup{(D)} or \textup{(N)}.
\begin{enumerate}[label=\textup{(\roman*)}]
\item For either boundary condition, as $t\downarrow0$,
\begin{align}
\sup_{(u_0,u_1)\in\mathcal X} E(t)
&\sim \sup_{(u_0,u_1)\in\mathcal X}\norm{\nabla u(t)}_2^2
\sim t^{-r_S},
\label{eq2.30}\\
\sup_{(u_0,u_1)\in\mathcal X}\norm{u(t)}_{\beta+2}
&\sim t^{-r_S/(\beta+2)}.
\label{eq2.31}
\end{align}

\item Under \textup{(D)}, as $t\to\infty$,
\begin{equation}\label{eq2.32}
 \sup_{(u_0,u_1)\in\mathcal X} E(t)
 \sim \sup_{(u_0,u_1)\in\mathcal X}\norm{\nabla u(t)}_2^2
 \sim t^{-r_1}.
\end{equation}

\item Under \textup{(N)}, as $t\to\infty$,
\begin{align}
\sup_{(u_0,u_1)\in\mathcal X} E(t)
&\sim t^{-r_N},
\label{eq2.33}\\
\sup_{(u_0,u_1)\in\mathcal X}\norm{\nabla u(t)}_2^2
&\sim t^{-r_1},
\label{eq2.34}\\
\sup_{(u_0,u_1)\in\mathcal X}\norm{u(t)}_{\beta+2}
&\sim t^{-r_N/(\beta+2)}.
\label{eq2.35}
\end{align}
\end{enumerate}
\end{theorem}

\begin{theorem}[Sharp short-time velocity bounds]\label{thm2.8}
Assume $0<\alpha<\beta$ and fix either \textup{(D)} or \textup{(N)}.
Under \textup{(D)}, take $\Pi=\mathcal I$.
Under \textup{(N)}, the conclusions hold
for each of the choices $\Pi=\mathcal I$ and $\Pi=\Pi_0$, where
$\Pi_0$ is the projection onto the mean-zero subspace given by
\begin{equation}\label{eq2.36}
 \Pi_0v=v-|\Omega|^{-1}\int_\Omega v\,\mathrm{d}x.
\end{equation}
For each admissible choice of $\Pi$, the following estimates hold.
\begin{enumerate}[label=\textup{(\roman*)}]
\item For $0<\alpha\le\alpha_c$, as $t\downarrow0$,
\begin{equation}\label{eq2.37}
 \sup_{(u_0,u_1)\in\mathcal X}\norm{\Pi u_t(t)}_2^2
 \sim \sup_{(u_0,u_1)\in\mathcal X}\frac1t\int_t^{2t}\norm{\Pi u_t(s)}_2^2\dd s
 \sim t^{-r_1}.
\end{equation}
\item For $\alpha_c<\alpha<\beta$, as $t\downarrow0$,
\begin{equation}\label{eq2.38}
 \sup_{(u_0,u_1)\in\mathcal X}\norm{\Pi u_t(t)}_2^2
 \sim \sup_{(u_0,u_1)\in\mathcal X}\frac1t\int_t^{2t}\norm{\Pi u_t(s)}_2^2\dd s
 \sim t^{-r_V}.
\end{equation}
\end{enumerate}
\end{theorem}

\begin{remark}[Short-time growth]
Since
\[
 \frac{r_S}{\beta+2}
 <\frac{\max\{r_1,r_V\}}{2}
 \leq\frac{r_S}{2},
\]
the supremum of the displacement norm grows strictly
more slowly than those of the velocity and gradient norms.
This confirms that the difference in short-time growth
rates observed in \cite[Remark~4.2]{GGH2020} is intrinsic.

Moreover, the suprema of the velocity and gradient norms
have the same growth order if and only if
$0<\alpha\leq\alpha_c$.
For $\alpha_c<\alpha<\beta$, the three suprema have
distinct growth orders, and
\[
 \sup_{(u_0,u_1)\in\mathcal X}\norm{\Pi u_t(t)}_2^2
 =o\!\left(\sup_{(u_0,u_1)\in\mathcal X} E(t)\right)
 \quad\text{as }t\downarrow0.
\]
\end{remark}

\begin{remark}[Long-time Neumann decay]
Under \textup{(N)}, the energy bound in \eqref{eq1.6}
is sharp for all $0<\alpha<\beta$.
The corresponding velocity and gradient bounds are sharp
precisely when $\alpha_c\le\alpha<\beta$.
In the range $0<\alpha<\alpha_c$, the optimality of the total
energy estimate does not imply the optimality of its individual kinetic
and gradient contributions. The suprema of the kinetic and gradient energies over all initial data decay at distinct rates, both faster than the supremum of the total energy.
For each $t\ge1$, spatially constant initial data can be chosen
so that $P(u(t))\ge c_*t^{-r_2}$, with $c_*$ independent of $t$.
Thus the potential term accounts for the sharpness of
\eqref{eq1.6} in this range, clarifying the role of the scalar
solutions discussed~in~\cite[Section~5]{GGH2020}.

Furthermore, since
\[
 \frac{r_N}{\beta+2}
 <\frac{\min\{r_1,r_V\}}{2}
 \le\frac{r_1}{2},
\]
the supremum of the displacement norm decays more slowly
than those of both velocity norms and the gradient norm,
as suggested in \cite[Remark~4.2]{GGH2020}.
\end{remark}

Table~\ref{tab:main-theorem-rates} summarizes the Dirichlet
boundedness criterion and the sharp rates for both boundary conditions. All suprema are taken over $(u_0,u_1)\in\mathcal X$.
An entry $t^{-r}$ means that the corresponding supremum
is comparable to $t^{-r}$.
A dash indicates that no bound is listed.
The column for $\Pi_0 u_t$ applies only under (N).
For short times, the two velocity columns also report the orders of
\[
 \sup_{(u_0,u_1)\in\mathcal X}\frac1t\int_t^{2t}\norm{\Pi u_t(s)}_2^2\dd s
\]
for $\Pi=\mathcal I$ and $\Pi=\Pi_0$, respectively.

\begin{table}[!htb]
\caption{Universal boundedness and sharp growth and decay rates}
\label{tab:main-theorem-rates}
\centering
\small
\setlength{\tabcolsep}{2pt}
\renewcommand{\arraystretch}{1.45}

\begin{tabular*}{\linewidth}{@{\extracolsep{\fill}}llcccccc@{}}
\hline
Boundary & Range & $E(t)$ & $\norm{u(t)}_q$
   & $\norm{\nabla u(t)}_2^2$
   & $\norm{u_t(t)}_2^2$
   & $\norm{\Pi_0 u_t(t)}_2^2$
   & Reference\\
\hline

\multicolumn{8}{@{}l}{
\emph{Boundedness at each fixed $t>0$}\quad ($q=2$)}\\

(D) & $0\le\beta\le\alpha$
    & $+\infty$ & $+\infty$ & $+\infty$ & $+\infty$ & ---
    &Thm.~\ref{thm2.3}\\

(D) & $0<\alpha<\beta$
    & \multicolumn{5}{c}{
The solution map has bounded image in $\mathcal X$.}
    & Eq.~\eqref{eq1.5}\\

\hline

\multicolumn{8}{@{}l}{
\emph{Short-time growth as $t\downarrow0$}
\quad ($q=\beta+2$)}\\

(D), (N) & $0<\alpha\le\alpha_c$
    & $t^{-r_1}$
    & $t^{-r_1/(\beta+2)}$
    & $t^{-r_1}$
    & $t^{-r_1}$
    & $t^{-r_1}$
    & Thms.~\ref{thm2.7}, \ref{thm2.8}\\

(D), (N) & $\alpha_c<\alpha<\beta$
    & $t^{-r_2}$
    & $t^{-r_2/(\beta+2)}$
    & $t^{-r_2}$
    & $t^{-r_V}$
    & $t^{-r_V}$
    & Thms.~\ref{thm2.7}, \ref{thm2.8}\\

\hline

\multicolumn{8}{@{}l}{
\emph{Long-time decay as $t\to\infty$}
\quad ($q=2$ under (D) and $q=\beta+2$ under (N))}\\

(D) & $0<\alpha<\beta$
    & $t^{-r_1}$
    & $t^{-r_1/2}$
    & $t^{-r_1}$
    & $t^{-r_1}$
    & ---
    & Thms.~\ref{thm2.5}, \ref{thm2.7}\\

(N) & $0<\alpha<\alpha_c$
    & $t^{-r_2}$
    & $t^{-r_2/(\beta+2)}$
    & $t^{-r_1}$
    & $t^{-r_V}$
    & $t^{-r_1}$
    & Thms.~\ref{thm2.6}, \ref{thm2.7}\\

(N) & $\alpha_c\le\alpha<\beta$
    & $t^{-r_1}$
    & $t^{-r_1/(\beta+2)}$
    & $t^{-r_1}$
    & $t^{-r_1}$
    & $t^{-r_1}$
    & Thms.~\ref{thm2.6}, \ref{thm2.7}\\

\hline
\end{tabular*}
\end{table}
\medskip

\section{Proof of the main results}\label{sec:proofs}

\subsection{Failure of universal boundedness under Dirichlet conditions}\label{sec:dirichlet-failure}

\begin{proof}[Proof of Theorem~\ref{thm2.3}]
\textit{Case 1. $\beta=\alpha$.}
For the data in \textup{(i)}, set $z(t)=A^{-1}e^{\kappa t}u_A(t)-\phi$.
Then $z(0)=z_t(0)=0$ and
\[
 A^{-1}u_{A,t}(t)=e^{-\kappa t}\bigl[z_t(t)-\kappa(z(t)+\phi)\bigr].
\]
Differentiating once more in the sense of distributions, we find
\[
 A^{-1}e^{\kappa t}u_{A,tt}(t)
 =z_{tt}(t)-2\kappa z_t(t)+\kappa^2(z(t)+\phi).
\]
Using $f(s)=-g(-\kappa s)$ and the homogeneity of $g$ in
\eqref{eq1.1}, we obtain in $\mathcal W'$-valued distributions
\begin{equation}\label{eq3.5}
\begin{aligned}
 z_{tt}(t)+\mathcal B z(t)
 &=2\kappa z_t(t)-\kappa^2(z(t)+\phi)-\mathcal B\phi\\
 &\quad-A^\alpha e^{-\alpha\kappa t}\bigl[f(z(t)+\phi)
   +g(z_t(t)-\kappa(z(t)+\phi))\bigr]\\
 &=2\kappa z_t(t)-\kappa^2z(t)-(\mathcal B+\kappa^2)\phi\\
 &\quad-A^\alpha e^{-\alpha\kappa t}
 \bigl[g(z_t(t)-\kappa(z(t)+\phi))-g(-\kappa(z(t)+\phi))\bigr].
\end{aligned}
\end{equation}
Fix $T>0$. Since $p=\beta+2$, \eqref{eq2.14} and
$V\hookrightarrow L^p(\Om)$ imply $z,z_t\in L^p(Q_T)$.
The linear terms on the right of \eqref{eq3.5} lie in
$C([0,T];L^2(\Om))$ and the nonlinear term lies in $L^{p'}(Q_T)$.

For $p=\alpha+2$, the strong monotonicity inequality in \cite{L2017} reads
\begin{equation}\label{eq3.6}
 [g(\xi)-g(\eta)](\xi-\eta)\ge c\,2^{2-p}|\xi-\eta|^p,
 \quad \xi,\eta\in\R.
\end{equation}
Define
\[
 Q(t)=\mathcal E_{\mathcal B}(z)(t)
+\frac12\kappa^2\norm{z(t)}_2^2.
\]
By \eqref{eq2.17}, $t\mapsto Q(t)$ is absolutely continuous.
Using \eqref{eq3.6} with $\xi-\eta=z_t(t)$, \eqref{eq2.4},
and H\"older's and Young's inequalities, we obtain a.e. on $(0,T)$
\[
\begin{aligned}
 Q'(t)
 &=2\kappa\norm{z_t(t)}_2^2-\pair{(\mathcal B+\kappa^2)\phi}{z_t(t)}\\
 &\quad-A^\alpha e^{-\alpha\kappa t}\int_\Om
  \Bigl[g\bigl(z_t(t,x)-\kappa(z(t,x)+\phi(x))\bigr)-g\bigl(-\kappa(z(t,x)+\phi(x))\bigr)\Bigr]z_t(t,x)\dd x\\
 &\le 2\kappa\norm{z_t(t)}_2^2
       +\bigl|\pair{(\mathcal B+\kappa^2)\phi}{z_t(t)}\bigr|
       -c\,2^{2-p}A^\alpha e^{-\alpha\kappa T}\norm{z_t(t)}_p^p\\
 &\le 4\kappa Q(t)+\norm{(\mathcal B+\kappa^2)\phi}_{p'}
       \norm{z_t(t)}_p-c_T A^\alpha\norm{z_t(t)}_p^p\\
 &=4\kappa Q(t)+
       \bigl(A^{-\alpha/p}\norm{(\mathcal B+\kappa^2)\phi}_{p'}\bigr)
       \bigl(A^{\alpha/p}\norm{z_t(t)}_p\bigr)
       -c_T A^\alpha\norm{z_t(t)}_p^p\\
 &\le 4\kappa Q(t)+C_T A^{-\alpha p'/p}
       \norm{(\mathcal B+\kappa^2)\phi}_{p'}^{p'}
       +\frac{c_T}{2}A^\alpha\norm{z_t(t)}_p^p
       -c_T A^\alpha\norm{z_t(t)}_p^p\\
 &\le 4\kappa Q(t)+C_T A^{-\alpha/(p-1)}.
\end{aligned}
\]
Since $Q(0)=0$, Gr\"onwall's inequality and \eqref{eq2.5} yield
\begin{equation}\label{eq:rescaled-error}
\begin{aligned}
 \sup_{0\le t\le T}\bigl(\norm{z(t)}_{H^1}+\norm{z_t(t)}_2\bigr)
 &\le C\sup_{0\le t\le T} Q(t)^{1/2}\\
 &\le C_T\left(A^{-\alpha/(p-1)}
       \int_0^T e^{4\kappa(T-s)}\dd s\right)^{1/2}
 \le C_T A^{-\alpha/[2(\alpha+1)]}.
\end{aligned}
\end{equation}
In terms of $z(t)$, the two errors are
\[
\begin{aligned}
 A^{-1}u_A(t)-e^{-\kappa t}\phi&=e^{-\kappa t}z(t),\\
 A^{-1}u_{A,t}(t)+\kappa e^{-\kappa t}\phi
   &=e^{-\kappa t}\bigl(z_t(t)-\kappa z(t)\bigr).
\end{aligned}
\]
Using \eqref{eq:rescaled-error} in these identities, we obtain \eqref{eq2.20}, which implies \eqref{eq2.19}
since $\phi\ne0$ and $\norm{\nabla\phi}_2>0$ by \eqref{eq2.3}.

\textit{Case 2. $0\le\beta<\alpha$.}
For the data in \textup{(ii)}, convexity of
$u\mapsto \frac12 a_{\mathcal B}(u,u)+P(u)$ at $A\phi$,
\eqref{eq2.15} and $A\ge1$ give, for $T>0$,
\begin{equation}\label{eq3.11}
\begin{aligned}
 c\norm{u_{A,t}}_{L^p(Q_T)}^p
 &=E(0)-E(T)\\
 &\le \frac12\bigl[a_{\mathcal B}(A\phi,A\phi)
    -a_{\mathcal B}(u_A(T),u_A(T))\bigr]+P(A\phi)-P(u_A(T))\\
 &=a_{\mathcal B}(A\phi,A\phi-u_A(T))
    -\frac12a_{\mathcal B}(A\phi-u_A(T),A\phi-u_A(T))\\
 &\quad+P(A\phi)-P(u_A(T))\\
 &\le a_{\mathcal B}(A\phi,A\phi-u_A(T))
       +\pair{f(A\phi)}{A\phi-u_A(T)}\\
 &= \pair{A\mathcal B\phi+A^{\beta+1}f(\phi)}{A\phi-u_A(T)}\\
 &\le\bigl(A\norm{\mathcal B\phi}_2
                 +A^{\beta+1}\norm{f(\phi)}_2\bigr)
                 \norm{u_A(T)-A\phi}_2\\
 &\le CA^{\beta+1}\norm{u_A(T)-A\phi}_2.
\end{aligned}
\end{equation}
For any energy solution, $u(t)-u(s)=\int_s^t u_t(\tau)\dd\tau$
in $L^2(\Om)$.
Since $u_t\in L^p(Q_T)$ for every $T>\max\{s,t\}$,
the integral belongs to $L^p(\Om)$, and so does $u(t)-u(s)$.
Thus H\"older's inequality and \eqref{eq2.15}
imply, for $0\le s\le t$,
\begin{equation}\label{eq3.12}
\begin{aligned}
 \norm{u(t)-u(s)}_2&\le C\norm{u(t)-u(s)}_p\\
  &\le C\int_s^t\norm{u_t(\tau)}_p\dd\tau\\
 &\le C(t-s)^{1-1/p}
     \left(\int_s^t\norm{u_t(\tau)}_p^p\dd\tau\right)^{1/p}\\
 &\le C(t-s)^{1-1/p}\bigl(E(s)-E(t)\bigr)^{1/p}.
\end{aligned}
\end{equation}
Combining \eqref{eq3.11} and \eqref{eq3.12} with $s=0$, we obtain
\begin{equation*}
\begin{aligned}
 \norm{u_{A,t}}_{L^p(Q_T)}^p
 &\le CA^{\beta+1}\norm{u_A(T)-A\phi}_2\\
 &\le CA^{\beta+1}T^{1-1/p}
       \norm{u_{A,t}}_{L^p(Q_T)}.
\end{aligned}
\end{equation*}
Dividing by the velocity norm when it is nonzero, we obtain
\[
 \norm{u_{A,t}}_{L^p(Q_T)}^{p-1}
 \le CA^{\beta+1}T^{1-1/p},
\]
which also holds when the norm vanishes. Therefore,
\begin{equation}\label{eq3.13}
\begin{aligned}
 \norm{u_{A,t}}_{L^p(Q_T)}
 &\le \bigl(CA^{\beta+1}T^{1-1/p}\bigr)^{1/(p-1)}\\
 &\le CA^{(\beta+1)/(\alpha+1)}T^{1/p},\\
 \sup_{0\le s\le T}\norm{A^{-1}u_A(s)-\phi}_p
 &\le A^{-1}\int_0^T\norm{u_{A,t}(s)}_p\dd s\\
 &\le A^{-1}T^{1-1/p}\norm{u_{A,t}}_{L^p(Q_T)}\\
 &\le CA^{-1+(\beta+1)/(\alpha+1)}
       T^{1-1/p+1/p}\\
 &=CT A^{-(\alpha-\beta)/(\alpha+1)}.
\end{aligned}
\end{equation}
For $T=s_0 A^{(\alpha-\beta)/(\alpha+1)}$ and $0<s_0\le1$
sufficiently small, \eqref{eq3.13} shows that
\[
\begin{aligned}
 \norm{u_A(s)}_2&\ge A\norm{\phi}_2-\norm{u_A(s)-A\phi}_2\\
 &\ge A\norm{\phi}_2-|\Om|^{1/2-1/p}A\norm{A^{-1}u_A(s)-\phi}_p\\
 &\ge A\norm{\phi}_2-CTA^{1-(\alpha-\beta)/(\alpha+1)}\\
&\ge A\norm{\phi}_2-Cs_0 A\ge\frac12 A\norm{\phi}_2
\end{aligned}
\]
on $[0,T]$.
Here $s_0$ is chosen independently of $A$ so that $Cs_0\le\norm{\phi}_2/2$.
Thus \eqref{eq2.3} yields \eqref{eq2.21}.
As $A\to\infty$, $T\to\infty$, so $\norm{u_A(t)}_2$ and
$\norm{\nabla u_A(t)}_2$ diverge for each fixed $t>0$.

Taking $T=2t$ in \eqref{eq3.13} yields the upper bound in
\eqref{f2} and, by H\"older's inequality,
\begin{equation}\label{eq:average-upper}
\begin{aligned}
 \frac1t\int_t^{2t}\norm{u_{A,t}(s)}_2^2\dd s
 &\le \frac{|\Om|^{1-2/p}}{t}\int_t^{2t}\norm{u_{A,t}(s)}_p^2\dd s\\
 &\le C\left(\frac1t\int_t^{2t}\norm{u_{A,t}(s)}_p^p\dd s\right)^{2/p}\\
 &\le Ct^{-2/p}\norm{u_{A,t}}_{L^p(Q_{2t})}^2
 \le CA^{2(\beta+1)/(\alpha+1)}.
\end{aligned}
\end{equation}
For $0<t\le s_0 A^{(\alpha-\beta)/(\alpha+1)}$,
\eqref{eq3.13} and $p>\beta+1$ imply
$\norm{A^{-1}u_A(s)-\phi}_{\beta+1}\le Cs_0$ on $[t,2t]$.
It follows from \eqref{eq2.10} and H\"older's inequality for $\beta>0$,
or by linearity for $\beta=0$ that
\[
\begin{aligned}
 &\norm{f(A^{-1}u_A(s))-f(\phi)}_1\\
 &\quad\le C\bigl(\norm{A^{-1}u_A(s)}_{\beta+1}^\beta
                  +\norm{\phi}_{\beta+1}^\beta\bigr)
            \norm{A^{-1}u_A(s)-\phi}_{\beta+1}\\
 &\quad\le C\bigl((\norm{\phi}_{\beta+1}+Cs_0)^\beta
                  +\norm{\phi}_{\beta+1}^\beta\bigr)s_0\le Cs_0.
\end{aligned}
\]
Using the boundedness of $\phi$
and $\mathcal B\phi$ and decreasing $s_0$ if necessary, we obtain
\begin{equation}\label{add1}
\begin{aligned}
 \frac{a_{\mathcal B}(u_A(s),\phi)+\pair{f(u_A(s))}{\phi}}{A^{\beta+1}}
 &= A^{-\beta}\pair{A^{-1}u_A(s)}{\mathcal B\phi}
       +\pair{f(A^{-1}u_A(s))}{\phi}\\
 &\ge A^{-\beta}a_{\mathcal B}(\phi,\phi)
      +\pair{f(\phi)}{\phi}\\
 &\quad-A^{-\beta}\norm{\mathcal B\phi}_\infty\norm{A^{-1}u_A(s)-\phi}_1\\
 &\quad-\norm{\phi}_\infty\norm{f(A^{-1}u_A(s))-f(\phi)}_1\\
 &\ge A^{-\beta}a_{\mathcal B}(\phi,\phi)
      +b\norm{\phi}_{\beta+2}^{\beta+2}-Cs_0\\
 &\ge \frac b2\norm{\phi}_{\beta+2}^{\beta+2}>0.
\end{aligned}
\end{equation}
Choose $0\le\eta\in C_c^\infty((1,2))$ with $\int_1^2\eta(s)\dd s=1$.
Testing \eqref{eq2.16} for $u_A$ with $\eta(s/t)\phi$,
dividing by $t$ and using \eqref{add1} and \eqref{eq3.13}, we find
\begin{equation}\label{eq:weighted-test}
\begin{aligned}
 c_* A^{\beta+1}&=\frac1t\int_t^{2t}
\eta(s/t)c_*A^{\beta+1}\,\mathrm{d}s\\
&\le \frac1t\int_t^{2t}\eta(s/t)\bigl[
 a_{\mathcal B}(u_A(s),\phi)+\pair{f(u_A(s))}{\phi}\bigr]\dd s\\
 &= \frac1{t^2}\int_t^{2t}\eta'(s/t)\pair{u_{A,t}(s)}{\phi}\dd s
 -\frac1t\int_t^{2t}\!\!\int_\Om\eta(s/t)g(u_{A,t}(s,x))\phi(x)\dd x\dd s\\
 &\le\frac{\norm{\eta'}_{L^\infty(1,2)}\norm{\phi}_{p'}}{t^2}
     \int_t^{2t}\norm{u_{A,t}(s)}_p\dd s\quad+\frac{c\norm{\eta}_{L^\infty(1,2)}\norm{\phi}_\infty}{t}
     \int_t^{2t}\norm{u_{A,t}(s)}_{p-1}^{p-1}\dd s\\
 &\le \frac{C}{t^2}\,t^{1-1/p}\norm{u_{A,t}}_{L^p(Q_{2t})}
   +\frac Ct\int_t^{2t}\norm{u_{A,t}(s)}_{p-1}^{p-1}\dd s\\
 &\le \frac Ct A^{(\beta+1)/(\alpha+1)}
 +\frac Ct\int_t^{2t}\norm{u_{A,t}(s)}_{p-1}^{p-1}\dd s.
\end{aligned}
\end{equation}
For $t\ge\frac12s_1 A^{-\alpha(\beta+1)/(\alpha+1)}$
with $s_1$ sufficiently large, the first term in the last line of \eqref{eq:weighted-test} is at most
$\frac12c_*A^{\beta+1}$.
Indeed,
\[
 \frac Ct A^{(\beta+1)/(\alpha+1)}
 \le\frac{2C}{s_1}A^{\alpha(\beta+1)/(\alpha+1)+(\beta+1)/(\alpha+1)}
 =\frac{2C}{s_1}A^{\beta+1}\le\frac{c_*}{2}A^{\beta+1}.
\]
After absorption, H\"older interpolation
between $L^1$ and $L^p$ in space and time, followed by
Cauchy--Schwarz, leads to
\begin{equation}\label{eq:velocity-interpolation}
\begin{aligned}
 c_* A^{(\beta+1)(p-1)}
 &\le\left(\frac1t\int_t^{2t}
           \norm{u_{A,t}(s)}_{p-1}^{p-1}\dd s\right)^{p-1}\\
 &=\left(\frac1t\int_t^{2t}\!\!\int_\Om
   |u_{A,t}(s,x)|^{1/(p-1)}
   \bigl(|u_{A,t}(s,x)|^p\bigr)^{(p-2)/(p-1)}\dd x\dd s\right)^{p-1}\\
 &\le \left(\frac1t\int_t^{2t}\norm{u_{A,t}(s)}_1\dd s\right)
      \left(\frac1t\int_t^{2t}\norm{u_{A,t}(s)}_p^p\dd s\right)^{p-2}\\
 &\le C\left(\frac1t\int_t^{2t}\norm{u_{A,t}(s)}_2^2\dd s\right)^{1/2}
       \left(\frac1t\int_t^{2t}\norm{u_{A,t}(s)}_p^p\dd s\right)^{p-2}.
\end{aligned}
\end{equation}
By \eqref{eq3.13}, the average in the last factor satisfies
\[
 \frac1t\int_t^{2t}\norm{u_{A,t}(s)}_p^p\dd s
 \le\frac1t\norm{u_{A,t}}_{L^p(Q_{2t})}^p
 \le C A^{p(\beta+1)/(p-1)}.
\]
Substituting this bound into \eqref{eq:velocity-interpolation} and dividing by the resulting power of $A$, we obtain
\[
 \left(\frac1t\int_t^{2t}\norm{u_{A,t}(s)}_2^2\dd s\right)^{1/2}
 \ge c_*\,\frac{A^{(\beta+1)(p-1)}}{A^{p(\beta+1)(p-2)/(p-1)}}.
\]
Since $(p-1)^2-p(p-2)=1$, squaring both sides yields
\begin{equation}\label{add2}
 \frac1t\int_t^{2t}\norm{u_{A,t}(s)}_2^2\dd s
 \ge c_* A^{2(\beta+1)[(p-1)-p(p-2)/(p-1)]}
 \ge c_* A^{2(\beta+1)/(\alpha+1)}
\end{equation}
for $\frac12s_1 A^{-\alpha(\beta+1)/(\alpha+1)}
\le t\le s_0 A^{(\alpha-\beta)/(\alpha+1)}$.
Together with \eqref{eq:average-upper}, this proves \eqref{f1}.

To prove the lower bound in \eqref{f2} of Theorem~\ref{thm2.3}\textup{(ii)},
take $t$ satisfying \eqref{eq:time-window} and apply \eqref{add2}
to the same solution at $t/2$.
By \eqref{eq3.11}, \eqref{eq2.15} and H\"older's inequality,
\[
\begin{aligned}
 \norm{A^{-1}u_A(t)-\phi}_2
 &\ge \frac{c_*}{A^{\beta+2}}\bigl(E(0)-E(t)\bigr)\\
 &\ge \frac{c_*}{A^{\beta+2}}
       \int_{t/2}^t\norm{u_{A,t}(s)}_p^p\dd s\\
 &\ge\frac{c_*}{A^{\beta+2}}
       \int_{t/2}^t\norm{u_{A,t}(s)}_2^p\dd s\\
 &\ge \frac{c_*t}{A^{\beta+2}}
       \left(\frac2t\int_{t/2}^t\norm{u_{A,t}(s)}_2^2\dd s\right)^{p/2}\\
 &\ge c_*t A^{p(\beta+1)/(\alpha+1)-(\beta+2)}
 \ge c_*t A^{-(\alpha-\beta)/(\alpha+1)}.
\end{aligned}
\]
This completes \eqref{f2}.

Finally, each fixed $t>0$ satisfies \eqref{eq:time-window} for all large $A$.
For each $s\in[t,2t]$, the solution with initial data
$(u_A(s-t),u_{A,t}(s-t))$ has velocity $u_{A,t}(s)$ at time $t$
by autonomy and uniqueness. Averaging and using \eqref{add2}, we conclude that
\[
 \sup_{(u_0,u_1)\in\mathcal X}\norm{u_t(t)}_2^2
 \ge \frac1t\int_t^{2t}\norm{u_{A,t}(s)}_2^2\dd s
 \ge c_* A^{2(\beta+1)/(\alpha+1)}\longrightarrow+\infty
 \quad\text{as }A\to\infty.
\]
This proves \eqref{eq2.19}.
\end{proof}

\subsection{Sharp long-time bounds under Dirichlet conditions}
In what follows, when $t$ is a fixed observation
time and $s$ denotes the evolution variable, the subscripts $t$ and
$tt$ denote the first and second derivatives with respect to $s$,
respectively.
\begin{lemma}[Free-wave comparison]\label{lem3.1}
Fix $t>0$ and assume either \textup{(D)} or \textup{(N)}.
Let $v\in C^\infty([0,t]\times\overline{\Om})$ solve
$v_{tt}+\mathcal B v=0$ with the corresponding boundary condition,
and let $u$ be the energy solution of \eqref{eq1.1} with the same
initial data. Set
\begin{equation}\label{eq:comparison-energy}
 z=u-v,\quad M_z(s)=\mathcal E_{\mathcal B}(z)(s)+P(z(s)),
 \quad 0\le s\le t.
\end{equation}
Then $M_z$ is absolutely continuous on $[0,t]$, $M_z(0)=0$,
and for almost every $s\in(0,t)$,
\begin{equation}\label{eq3.14}
 M_z'(s)\le C\left(\norm{v_t(s)}_p^p
 +\norm{f(u(s))-f(z(s))}_{p'}^{p'}\right).
\end{equation}
Under \textup{(D)}, we also have
\begin{equation}\label{eq3.15}
 \norm{z(t)}_{H^1}^2+\norm{z_t(t)}_2^2\le C M_z(t).
\end{equation}
\end{lemma}

\begin{proof}
Subtracting the equations, we obtain
\begin{equation}\label{eq3.16}
 z_{tt}(s)+\mathcal B z(s)=-f(u(s))-g(u_t(s)),\quad z(0)=z_t(0)=0.
\end{equation}
By \eqref{eq2.14}, the smoothness of $v$ and the continuity of
$f:V\to L^2(\Om)$, we have $z_t\in L^p(Q_t)$,
$f(u),f(z)\in C([0,t];L^2(\Om))$ and $g(u_t)\in L^{p'}(Q_t)$.
Thus \eqref{eq2.17} applied to \eqref{eq3.16} with $F(s)=-f(u(s)),~G(s)=-g(u_t(s))$ and the chain rule
\eqref{eq2.12} show that $s\mapsto M_z(s)$ is absolutely continuous and $M_z(0)=0$.
Since $(p-1)p'=p$, we have
\[
 \norm{g(v_t(s))}_{p'}
 =c\left(\int_\Om |v_t(s,x)|^{(p-1)p'}\dd x\right)^{1/p'}
 =c\norm{v_t(s)}_p^{p-1}.
\]
Since $z_t(s)=u_t(s)-v_t(s)$, \eqref{eq3.6} and H\"older's and Young's inequalities yield
for almost every $s\in(0,t)$
\[
\begin{aligned}
 M_z'(s)
 &=\frac{\dd}{\dd s}\mathcal E_{\mathcal B}(z)(s)
      +\pair{f(z(s))}{z_t(s)}\\
 &=-\int_\Om\bigl[f(u(s,x))-f(z(s,x))+g(u_t(s,x))\bigr]z_t(s,x)\dd x\\
 &=-\int_\Om [g(u_t(s,x))-g(v_t(s,x))]z_t(s,x)\dd x\\
   &\quad-\int_\Om [f(u(s,x))-f(z(s,x))+g(v_t(s,x))]z_t(s,x)\dd x\\
 &\le -c\,2^{2-p}\norm{z_t(s)}_p^p
   +\bigl(\norm{f(u(s))-f(z(s))}_{p'}+c\norm{v_t(s)}_p^{p-1}\bigr)\norm{z_t(s)}_p\\
 &\le -c\,2^{2-p}\norm{z_t(s)}_p^p
     +\frac12 c\,2^{2-p}\norm{z_t(s)}_p^p\quad+C\bigl(\norm{f(u(s))-f(z(s))}_{p'}
                +c\norm{v_t(s)}_p^{p-1}\bigr)^{p'}\\
 &\le -\frac12 c\,2^{2-p}\norm{z_t(s)}_p^p
  +C\left(\norm{f(u(s))-f(z(s))}_{p'}^{p'}
     +\norm{v_t(s)}_p^{(p-1)p'}\right).
\end{aligned}
\]
This yields \eqref{eq3.14}.

Under \textup{(D)}, by \eqref{eq2.5}
and the nonnegativity of $P(z(t))$, we have
\[
 \norm{z(t)}_{H^1}^2+\norm{z_t(t)}_2^2
 \le C\mathcal E_{\mathcal B}(z)(t)
 \le C M_z(t),
\]
which proves \eqref{eq3.15}.
\end{proof}

\begin{proof}[Proof of Theorem~\ref{thm2.5}]
The upper bound \eqref{eq2.24} follows from \eqref{eq1.7}
and Poincar\'e's inequality \eqref{eq2.3}.

For the lower bound, fix $t\ge1$ and let $\phi$ be a real first
Dirichlet eigenfunction of $-\Delta$ with $\norm{\phi}_2=1$.
Set $\omega=\sqrt{\lambda_1(\Om)-\lambda}>0$ and
$a=\eta t^{-1/\alpha}$, where $0<\eta\le1$ will be fixed below.
The free wave
\begin{equation}\label{eq3.17}
 v(s)=a\cos\bigl(\omega(s-t)+\pi/4\bigr)\phi
\end{equation}
satisfies
\begin{equation}\label{eq3.18}
 \norm{v(t)}_2=a|\cos(\pi/4)|\norm{\phi}_2=\frac{a}{\sqrt2},\quad
 \norm{v_t(t)}_2=a\omega|\sin(\pi/4)|\norm{\phi}_2=\frac{a\omega}{\sqrt2}.
\end{equation}
Using $a_{\mathcal B}(\phi,\phi)=\omega^2$ at $s=0$, we find
\[
 2\mathcal E_{\mathcal B}(v)(0)
 =a^2\omega^2\bigl[\sin^2(\pi/4-\omega t)+\cos^2(\pi/4-\omega t)\bigr]
 =a^2\omega^2.
\]

Let $u$ be the solution of \eqref{eq1.1} with the same initial
data as $v$, and set $z(s)=u(s)-v(s)$ as in Lemma~\ref{lem3.1}.
Since $a\le1$, \eqref{eq3.17} and \eqref{eq2.15} imply
\[
 E(s)\le E(0)=\frac12a^2\omega^2+P(v(0))\le C(a^2+a^{\beta+2})\le Ca^2
\]
for $0\le s\le t$.
Thus, by \eqref{eq2.5} and \eqref{eq3.17},
\begin{equation}\label{eq:mode-bounds}
 \norm{u(s)}_V+\norm{z(s)}_V+\norm{v_t(s)}_p\le 2\norm{u(s)}_V+\norm{v(s)}_V+\norm{v_t(s)}_p\le Ca.
\end{equation}
Since $p'<2$ and $u(s)-z(s)=v(s)$, \eqref{eq2.11} yields
\[
\begin{aligned}
 \norm{f(u(s))-f(z(s))}_{p'}
 &\le |\Om|^{1/p'-1/2}\norm{f(u(s))-f(z(s))}_2\\
 &\le C\bigl(\norm{u(s)}_V^\beta+\norm{z(s)}_V^\beta\bigr)
       \norm{v(s)}_V.
\end{aligned}
\]
Substituting the bounds on $u(s)$ and $z(s)$ from \eqref{eq:mode-bounds}, we obtain
\[
 \norm{f(u(s))-f(z(s))}_{p'}\le Ca^\beta\norm{v(s)}_V\le Ca^{\beta+1}.
\]
Integrating \eqref{eq3.14} and using \eqref{eq:mode-bounds}, $M_z(0)=0$, and
$(\beta+1)p'-p=p'(\beta-\alpha)>0$, we obtain
\begin{equation}\label{eq3.19}
\begin{aligned}
 M_z(t)
 &\le C\int_0^t\left(\norm{v_t(s)}_p^p+
     \norm{f(u(s))-f(z(s))}_{p'}^{p'}\right)\dd s\\
 &\le Ct\bigl(a^p+a^{(\beta+1)p'}\bigr)
 =Cta^p\bigl(1+a^{p'(\beta-\alpha)}\bigr)\\
 &
 \le Cta^p=C\eta^\alpha a^2.
\end{aligned}
\end{equation}
By \eqref{eq3.15} and \eqref{eq3.19},
\[
 \norm{z(t)}_2+\norm{z_t(t)}_2\le C\sqrt{M_z(t)}\le Ca\eta^{\alpha/2}.
\]
Fix $\eta>0$ sufficiently small, independently of $t$.
In particular, we may require
$C\eta^{\alpha/2}\le\min\{1,\omega\}/(2\sqrt{2})$.
Then \eqref{eq3.18} and the reverse triangle inequality give
\[
 \min\{\norm{u(t)}_2,\norm{u_t(t)}_2\}\ge \frac{a}{\sqrt{2}}\min\{1,\omega\}
   -Ca\eta^{\alpha/2}\ge c_*a.
\]
Since $a^2=\eta^2t^{-r_1}$, Poincar\'e's inequality
\eqref{eq2.3} now implies \eqref{eq2.25}.
\end{proof}

\subsection{Lower bounds from spectral packets}

The single-eigenmode argument used in the proof of
Theorem~\ref{thm2.5} relies on the smallness of the amplitude
to control the nonlinear restoring force. At short times,
however, the amplitude $a=\eta t^{-1/\alpha}$ becomes large.
We therefore construct a high-frequency free wave whose
displacement is small in $L^2(\Om)$ while the gradient and
velocity remain of order $a$ at the prescribed time.
A suitable choice of signs in the superposition of
eigenfunctions ensures that the space--time $L^p$ estimate
for the velocity is uniform in the frequency.

\begin{lemma}[Spectral-packet lower bounds]\label{lem3.2}
Assume $0<\alpha<\beta$ and either \textup{(D)} or \textup{(N)}.
Let $\Pi=\mathcal I$ under \textup{(D)} and $\Pi=\Pi_0$ under
\textup{(N)}, where $\Pi_0$ is defined in
\eqref{eq2.36}. There exists a constant $c_*>0$ such that for every $t>0$,
there exist initial data $(u_0,u_1)\in\mathcal X$, for which the corresponding
energy solution $u$ of \eqref{eq1.1} satisfies
simultaneously
\begin{equation}\label{eq3.20}
 \min\bigl\{\norm{\nabla u(t)}_2,\norm{\Pi u_t(t)}_2\bigr\}
 \ge c_*t^{-1/\alpha},
\end{equation}
\begin{equation}\label{eq3.21}
 \left(\frac1t\int_t^{2t}
 \norm{\Pi u_t(s)}_2^2\dd s\right)^{1/2}
 \ge c_*t^{-1/\alpha}.
\end{equation}
\end{lemma}
\begin{proof}
Fix $t>0$ and let $\#\in\{D,N\}$ denote the selected
boundary condition. Following the notation of Frank and
Larson \cite{FL2025}, let $-\Delta_\Omega^\#$ denote
the corresponding self-adjoint realization of $-\Delta$
in $L^2(\Omega)$. Let $(\phi_j)_{j\geq1}$ be an orthonormal basis of
$L^2(\Omega)$ consisting of real-valued eigenfunctions
satisfying
$-\Delta_\Omega^\#\phi_j =\lambda_j(-\Delta_\Omega^\#)\phi_j,~j\geq1,$
where the eigenvalues are listed in nondecreasing order
and repeated according to their multiplicities. Since $\mathcal B=-\Delta_\Omega^\#-\lambda$, we have
$\mathcal B\phi_j=\omega_j^2\phi_j,~\omega_j:=\sqrt{\lambda_j(-\Delta_\Omega^\#)-\lambda}.$
Under \textup{(D)}, $\omega_j>0$ for all $j\geq1$,
whereas under \textup{(N)}, $\omega_1=0$ and
$\omega_j>0$ for all $j\geq2$. For $K>0$, define the frequency band and its cardinality by
\begin{equation}\label{eq:band}
 J_K:=\{j\geq1:K\leq\omega_j<2K\},
 \quad n_K:=|J_K|.
\end{equation}

\textit{Step 1. Spectral band estimates.} Following \cite{FL2025}, define the eigenvalue counting function by
\[
N(\Lambda,-\Delta_\Omega^\#)
:=\#\{j\geq1:
\lambda_j(-\Delta_\Omega^\#)<\Lambda\},
\quad \Lambda\geq0.
\]
Since $\Omega$ is a smooth bounded domain, the Weyl asymptotic formula for both Dirichlet and Neumann Laplacians applies. In the notation of \cite[Eq.~(2)]{FL2025}, it reads
\begin{equation}\label{eq:weyl}
N(\Lambda,-\Delta_\Omega^\#)
=L_{0,d}^{\mathrm{sc}}|\Omega|\Lambda^{d/2}
+o(\Lambda^{d/2}),
\quad \Lambda\to\infty,
\end{equation}
where $d$ denotes the spatial dimension and
$L_{0,d}^{\mathrm{sc}} =\frac{1}{(4\pi)^{d/2}\Gamma(d/2+1)}.$
Recalling that
$\omega_j^2 =\lambda_j(-\Delta_\Omega^\#)-\lambda,$
we obtain, for sufficiently large $K$,
\begin{equation*}
\begin{aligned}
n_K
&=\#\{j\geq1:
K^2+\lambda
\leq\lambda_j(-\Delta_\Omega^\#)
<4K^2+\lambda\}\\
&=N(4K^2+\lambda,-\Delta_\Omega^\#)
-N(K^2+\lambda,-\Delta_\Omega^\#).
\end{aligned}
\end{equation*}
Applying Weyl's asymptotic formula \eqref{eq:weyl} to both counting functions determines the leading-order band cardinality
\begin{equation}\label{eq3.22}
\begin{aligned}
n_K
&=L_{0,d}^{\mathrm{sc}}|\Omega|
\bigl[(4K^2+\lambda)^{d/2}
-(K^2+\lambda)^{d/2}\bigr]
+o(K^d)\\
&=L_{0,d}^{\mathrm{sc}}|\Omega|
(2^d-1)K^d+o(K^d)\sim K^d
\quad\text{as }K\to\infty.
\end{aligned}
\end{equation}

We next establish a uniform pointwise bound for the
spectral function associated with $J_K$.
By the spectral decomposition of $-\Delta_\Omega^\#$
and the convention for $\gamma=0$ in
\cite[Section~2.1]{FL2025}, we have
\begin{equation}\label{eq:projector}
 (-\Delta_\Omega^\#-\Lambda)_-^0(x,x)
 =\mathbf{1}(-\Delta_\Omega^\#<\Lambda)(x,x)
 =\sum_{\lambda_j(-\Delta_\Omega^\#)<\Lambda}
 |\phi_j(x)|^2.
\end{equation}
Under \textup{(D)}, applying
\cite[Proposition~2.2]{FL2025} with $\gamma=0$,
we obtain
\begin{equation}\label{eq3.23}
 0\leq(-\Delta_\Omega^D-\Lambda)_-^0(x,x)
 \leq C_{0,d}\Lambda^{d/2},
 \quad \Lambda>0,\quad x\in\Omega.
\end{equation}
Under \textup{(N)}, since $\Omega$ is a smooth bounded
domain, it has the $H^1$ extension property.
Applying \cite[Proposition~2.3]{FL2025} with
$\gamma=0$ and $\lambda_0=1$, we obtain
\[
 0\leq
 (-\Delta_\Omega^N-\Lambda)_-^0(x,x)
 \leq C_{0,\Omega,1}\Lambda^{d/2}
 \max\{1,\Lambda^{-d/2}\},
 \quad \Lambda>0,\quad x\in\Omega.
\]
In particular, for $\Lambda\geq1$,
\begin{equation}\label{eq3.24}
0\leq
(-\Delta_\Omega^N-\Lambda)_-^0(x,x)
\leq C_{0,\Omega,1}\Lambda^{d/2}.
\end{equation}
For sufficiently large $K$, we have $4K^2+\lambda\geq1$.
Thus, by the definition of $J_K$ in \eqref{eq:band}, \eqref{eq:projector},
\eqref{eq3.23}, and \eqref{eq3.24},
\begin{equation}\label{eq:projector-band}
\begin{aligned}
 \sum_{j\in J_K}|\phi_j(x)|^2
 \leq
 \sum_{\lambda_j(-\Delta_\Omega^\#)<4K^2+\lambda}
 |\phi_j(x)|^2
 &=(-\Delta_\Omega^\#-(4K^2+\lambda))_-^0(x,x)\\
 &\leq C(4K^2+\lambda)^{d/2}
 \leq CK^d.
\end{aligned}
\end{equation}
Combining \eqref{eq:projector-band} with
\eqref{eq3.22}, we conclude that
there exist constants $K_0>0$ and $C>0$ such that
\begin{equation}\label{eq3.25}
 \frac1{n_K}\sum_{j\in J_K}|\phi_j(x)|^2
 \leq C,
 \quad x\in\Omega,\quad K\geq K_0.
\end{equation}

\textit{Step 2. Free-wave construction and choice of signs.}
Choose $K_0\geq1$ sufficiently large so that $n_K>0$ and
\eqref{eq3.25} holds for all $K\geq K_0$.
For $K\geq K_0$, $a>0$, and signs
$\varepsilon_j\in\{-1,1\}$, $j\in J_K$, define
\begin{equation}\label{eq3.26}
 v(s,x)=\frac{a}{\sqrt{n_K}}\sum_{j\in J_K}
       \frac{\varepsilon_j}{\omega_j}
       \cos\bigl(\omega_j(s-t)+\pi/4\bigr)\phi_j(x).
\end{equation}
Since $\mathcal B\phi_j=\omega_j^2\phi_j$, $v$ satisfies
the free wave equation with the corresponding homogeneous
boundary condition. Differentiating with respect to $s$,
we obtain
\begin{equation}\label{eq3.27}
 v_t(s,x)=-\frac{a}{\sqrt{n_K}}\sum_{j\in J_K}
        \varepsilon_j
        \sin\bigl(\omega_j(s-t)+\pi/4\bigr)\phi_j(x).
\end{equation}
By orthonormality and
$a_{\mathcal B}(\phi_j,\phi_k)=\omega_j^2\delta_{jk}$,
we have
\begin{equation}\label{eq:packet-energy}
 \norm{v_t(s)}_2^2+a_{\mathcal B}(v(s),v(s))
 =
 \frac{a^2}{n_K}
 \sum_{j\in J_K}
 \bigl[\sin^2\bigl(\omega_j(s-t)+\pi/4\bigr)
 +
 \cos^2\bigl(\omega_j(s-t)+\pi/4\bigr)\bigr]=a^2
\end{equation}
and
\begin{equation}\label{eq3.28}
 \norm{v(s)}_2^2
 =\frac{a^2}{n_K}\sum_{j\in J_K}
  \frac{\cos^2\bigl(\omega_j(s-t)+\pi/4\bigr)}
       {\omega_j^2}
 \leq \frac{a^2}{n_K}\sum_{j\in J_K}K^{-2}\leq\frac{a^2}{K^2}.
\end{equation}
Since $K\geq1$, \eqref{eq2.8}, \eqref{eq:packet-energy}, and \eqref{eq3.28} yield
\begin{equation}\label{eq3.29}
 \norm{v(s)}_V^2
 \leq C\bigl(a_{\mathcal B}(v(s),v(s))
             +\norm{v(s)}_2^2\bigr)
 \leq C(a^2+a^2/K^2)\leq Ca^2.
\end{equation}

To control the space--time $L^p$ norm of $v_t$ uniformly
in $K$, let $(\varepsilon_j)_{j\in J_K}$ be independent
Rademacher random variables. By Khintchine's inequality
\cite{H1981} and \eqref{eq3.25}, we have
\[
\begin{aligned}
 \mathbb E|v_t(s,x)|^p
 &\le C_p\left(
   \frac{a^2}{n_K}\sum_{j\in J_K}
   \sin^2\bigl(\omega_j(s-t)+\pi/4\bigr)
   |\phi_j(x)|^2
   \right)^{p/2}\\
 &\le C_pa^p\left(
   \frac1{n_K}\sum_{j\in J_K}|\phi_j(x)|^2
   \right)^{p/2}
 \le Ca^p.
\end{aligned}
\]
By Tonelli's theorem,
\[
 \mathbb E\int_0^{2t}\norm{v_t(s)}_p^p\dd s
 =\int_0^{2t}\int_\Om
   \mathbb E|v_t(s,x)|^p\dd x\dd s
 \le 2t|\Om|Ca^p\le Cta^p.
\]
The expectation is the mean over the $2^{n_K}$ sign choices,
so at least one choice makes the integral no larger than this mean.
Therefore, for each $K\ge K_0$, we may fix a deterministic
choice of signs, possibly depending on $t$, such that
\begin{equation}\label{eq3.30}
 \int_0^{2t}\norm{v_t(s)}_p^p\dd s
 \le Cta^p,
\end{equation}
where $C$ is independent of $K$, $t$, and $a$.

\textit{Step 3. Uniform control of the comparison error.}
Set $q=(\beta+1)p'\in(2,2\beta+2)$ and choose $\theta\in(0,1)$
such that $1/q=\theta/2+(1-\theta)/(2\beta+2)$.
The interpolation exponent is
\[
 \theta=\frac{1/q-1/(2\beta+2)}{1/2-1/(2\beta+2)}
 =\frac{2/p'-1}{\beta}=\frac{\alpha}{p\beta}>0.
\]
By \eqref{eq3.28}, \eqref{eq3.29}, and Sobolev embedding,
\begin{equation}\label{eq3.31}
 \norm{v(s)}_q
 \le \norm{v(s)}_2^\theta
      \norm{v(s)}_{2\beta+2}^{1-\theta}
 \le C(a/K)^\theta a^{1-\theta}\le CaK^{-\theta},\quad 0\le s\le 2t.
\end{equation}
Let $u$ be the energy solution of \eqref{eq1.1} with initial data
$(v(0),v_t(0))$ and set $z(s)=u(s)-v(s)$. By \eqref{eq:packet-energy}, \eqref{eq3.29}, and Sobolev
embedding,
\[
 E(0)=a^2/2+P(v(0))\le a^2/2+C\norm{v(0)}_V^{\beta+2}\le C(a^2+a^{\beta+2}).
\]
Thus \eqref{eq2.9} and \eqref{eq2.15} yield
\begin{equation}\label{eq3.32}
 \norm{\nabla u(s)}_2^2+\norm{u(s)}_{\beta+2}^{\beta+2}
 \le CE(s)\le CE(0)\le C(a^2+a^{\beta+2}).
\end{equation}
Since $\norm{u(s)}_2\le C\norm{u(s)}_{\beta+2}$, it follows
from \eqref{eq3.29} and \eqref{eq3.32} that
\begin{equation}\label{eq3.33}
\begin{aligned}
 \norm{u(s)}_V+\norm{z(s)}_V
 &\le 2\norm{u(s)}_V+\norm{v(s)}_V\\
 &\le C\bigl(\norm{\nabla u(s)}_2+\norm{u(s)}_{\beta+2}+a\bigr)\\
 &\le C\bigl((a^2+a^{\beta+2})^{1/2}
          +(a^2+a^{\beta+2})^{1/(\beta+2)}+a\bigr)\\
 &
 \le C_a,\quad 0\le s\le 2t.
\end{aligned}
\end{equation}
Here and below, for fixed $a$, the constants $C_a$ are uniform
in $t$ and $K$.

Since $u(s)-z(s)=v(s)$, \eqref{eq2.10} and H\"older's inequality with
$1/p'=\beta/q+1/q$ lead to
\begin{equation}\label{eq:packet-force}
 \norm{f(u(s))-f(z(s))}_{p'}
 \le C\bigl(\norm{u(s)}_q^\beta
       +\norm{z(s)}_q^\beta\bigr)\norm{v(s)}_q
 \le C_a K^{-\theta},
\end{equation}
where the last bound follows from \eqref{eq3.31}, \eqref{eq3.33},
and $V\hookrightarrow L^q(\Om)$.
Applying Lemma~\ref{lem3.1} on $[0,2t]$, we integrate
\eqref{eq3.14} from $0$ to $s$ and use $M_z(0)=0$,
\eqref{eq3.30}, and \eqref{eq:packet-force} to obtain
\begin{equation}\label{eq3.34}
\begin{aligned}
 \sup_{0\le s\le 2t}M_z(s)
 &\le C\int_0^{2t}\left(\norm{v_t(s)}_p^p
       +\norm{f(u(s))-f(z(s))}_{p'}^{p'}\right)\dd s\\
 &\le Cta^p+C\int_0^{2t}(C_a K^{-\theta})^{p'}\dd s
 \le Cta^p+C_a tK^{-\theta p'},
\end{aligned}
\end{equation}
where $C$ is independent of $a$, $t$, and $K$.
Given $\delta>0$, choose $\eta\in(0,1]$ independently of $t$
so that $C\eta^\alpha\le\delta/2$, and set $a=\eta t^{-1/\alpha}$.
Then $Cta^p=C\eta^\alpha a^2\le\delta a^2/2$.
With $t$ and $a$ fixed, take $K\ge K_0$ large enough that
$C_a tK^{-\theta p'}\le\delta a^2/2$.
Thus \eqref{eq3.34} yields
\begin{equation}\label{eq3.35}
 \sup_{0\le s\le 2t}M_z(s)\le\delta a^2.
\end{equation}

\textit{Step 4. Fixed-time lower bounds.}
At $s=t$, all phases in \eqref{eq3.26} and \eqref{eq3.27}
equal $\pi/4$. By orthonormality, it follows that
\begin{equation}\label{eq3.36}
 \norm{v_t(t)}_2^2=a_{\mathcal B}(v(t),v(t))=\frac{a^2}{n_K}\sum_{j\in J_K}\frac12=\frac{a^2}{2}.
\end{equation}
Testing the Neumann eigenvalue equation against $1$ yields
\[
 \omega_j^2\pair{\phi_j}{1}
 =a_{\mathcal B}(\phi_j,1)=\int_\Om\nabla\phi_j\cdot\nabla 1\dd x=0.
\]
Under \textup{(N)}, each $\phi_j$ with $j\in J_K$ is orthogonal
to constants since $\omega_j\ge K>0$. Thus $\Pi v_t(s)=v_t(s)$
for all $s\in[0,2t]$ under either boundary condition.
For both boundary conditions,
\[
 \frac{a^2}{2}=a_{\mathcal B}(v(t),v(t))
 \le\left(1+\frac{|\lambda|}{\lambda_1(\Om)}\right)\norm{\nabla v(t)}_2^2,
\]
where $\lambda=0$ under \textup{(N)}.
By \eqref{eq2.4}, \eqref{eq2.6}, and \eqref{eq3.36},
\begin{equation}\label{eq3.37}
 \norm{\nabla v(t)}_2\ge c_0a,\quad
 \norm{\Pi v_t(t)}_2=\frac{a}{\sqrt{2}}.
\end{equation}
Since $P(z(s))\ge0$ and $\Pi$ is an orthogonal projection,
the definition of $M_z(s)$ in \eqref{eq:comparison-energy} and \eqref{eq3.35} imply
\begin{equation}\label{eq3.38}
\begin{aligned}
 \norm{\nabla z(s)}_2+\norm{\Pi z_t(s)}_2
 &\le C\left(a_{\mathcal B}(z(s),z(s))+\norm{z_t(s)}_2^2\right)^{1/2}\\
 &\le C\sqrt{M_z(s)}\le C\sqrt{\delta}\,a,
 \quad 0\le s\le 2t.
\end{aligned}
\end{equation}
Applying the reverse triangle inequality to $u(t)=v(t)+z(t)$ and using
\eqref{eq3.37} and \eqref{eq3.38}, we obtain
\begin{equation}\label{eq:packet-fixed}
\begin{aligned}
 &\min\bigl\{\norm{\nabla u(t)}_2,\norm{\Pi u_t(t)}_2\bigr\}\\
 &\quad\ge\min\bigl\{
 \norm{\nabla v(t)}_2-\norm{\nabla z(t)}_2,\,
 \norm{\Pi v_t(t)}_2-\norm{\Pi z_t(t)}_2\bigr\}\\
 &\quad\ge \left(\min\left\{c_0,\frac1{\sqrt{2}}\right\}
            -C\sqrt{\delta}\right)a,
\end{aligned}
\end{equation}
where $c_0,C>0$ are independent of $a$, $t$, $K$, and $\delta$.

\textit{Step 5. Time-averaged velocity lower bound.}
Since $\Pi v_t(s)=v_t(s)$, orthonormality and direct integration
of the squared mode coefficients in \eqref{eq3.27} give
\begin{equation}\label{eq3.39}
\begin{aligned}
 \frac1t\int_t^{2t}\norm{\Pi v_t(s)}_2^2\dd s
 &=\frac{a^2}{tn_K}\sum_{j\in J_K}\int_t^{2t}
 \sin^2\bigl(\omega_j(s-t)+\pi/4\bigr)\dd s\\
 &=\frac{a^2}{2tn_K}\sum_{j\in J_K}\int_0^t
 \bigl(1+\sin(2\omega_j\tau)\bigr)\dd\tau\\
 &=\frac{a^2}{2tn_K}\sum_{j\in J_K}
 \left(t+\frac{1-\cos(2\omega_jt)}{2\omega_j}\right)\\
 &=\frac{a^2}{2}+\frac{a^2}{2n_K}\sum_{j\in J_K}
   \frac{\sin^2(\omega_j t)}{\omega_j t}
 \ge \frac{a^2}{2}.
\end{aligned}
\end{equation}
By the reverse triangle inequality in $L^2((t,2t);L^2(\Om))$,
\eqref{eq3.38}, and \eqref{eq3.39},
\begin{equation}\label{eq:packet-average}
\begin{aligned}
 &\left(\frac1t\int_t^{2t}\norm{\Pi u_t(s)}_2^2\dd s\right)^{1/2}\\
 &\quad\ge \left(\frac1t\int_t^{2t}\norm{\Pi v_t(s)}_2^2\dd s\right)^{1/2}
 -\left(\frac1t\int_t^{2t}\norm{\Pi z_t(s)}_2^2\dd s\right)^{1/2}\\
 &\quad\ge\frac{a}{\sqrt2}
 -\left(\frac1t\int_t^{2t}C^2\delta a^2\dd s\right)^{1/2}\\
 &\quad\ge \left(\frac1{\sqrt2}-C\sqrt{\delta}\right)a.
\end{aligned}
\end{equation}
Choose $\delta>0$ independently of $t$ so that
$C\sqrt{\delta}\le\frac12\min\{c_0,1/\sqrt2\}$.
Since $a=\eta t^{-1/\alpha}$ with $\eta>0$ independent of $t$,
\eqref{eq:packet-fixed} and \eqref{eq:packet-average} yield \eqref{eq3.20} and \eqref{eq3.21}
for the same initial data.
\end{proof}

\subsection{Sharp long-time bounds under Neumann conditions}

\begin{proof}[Proof of Theorem~\ref{thm2.6}]
\textit{Step 1. The mean-zero projection and preliminary bounds.}
With $\bar u(t)$ and $\Pi=\Pi_0$ as in \eqref{eq2.26} and
\eqref{eq2.36}, set $w(t)=\Pi u(t)=u(t)-\bar u(t)$. Then $w(t)$ has zero
spatial mean and $\nabla w(t)=\nabla u(t)$. By \eqref{eq2.14},
$\bar u(\cdot)\in C^1([0,\infty))$ and
\begin{equation}\label{eq3.40}
 w_t(t)=\Pi u_t(t)=u_t(t)-\frac1{|\Om|}\int_\Om u_t(t,x)\dd x=u_t(t)-\bar u'(t).
\end{equation}
By orthogonality,
\begin{equation}\label{eq3.41}
 \norm{u_t(t)}_2^2=\norm{w_t(t)+\bar u'(t)}_2^2=\norm{w_t(t)}_2^2+|\Om||\bar u'(t)|^2.
\end{equation}

If $\alpha_c\le\alpha<\beta$, then $r_N=r_1$, and
\eqref{eq2.27} follows from \eqref{eq1.6} and \eqref{eq3.41}.
It remains to prove \eqref{eq2.27} for $0<\alpha<\alpha_c$,
where $r_N=r_2<r_1$. For $t\ge1$, \eqref{eq1.6} and
H\"older's inequality yield
\begin{equation}\label{eq3.42}
\begin{aligned}
 &\norm{\nabla u(t)}_2+\norm{u_t(t)}_2\le\sqrt{2}\bigl(\norm{\nabla u(t)}_2^2+\norm{u_t(t)}_2^2\bigr)^{1/2}\le Ct^{-r_2/2},\\
 &\norm{u(t)}_2\le |\Om|^{1/2-1/(\beta+2)}\norm{u(t)}_{\beta+2}
 \le C\norm{u(t)}_{\beta+2}\le Ct^{-r_2/(\beta+2)}.
\end{aligned}
\end{equation}
Since $r_2/(\beta+2)<r_2/2$, we obtain
\begin{equation}\label{eq3.43}
 \iota(t):=\norm{u(t)}_{H^1}^\beta\le C\bigl(t^{-r_2/2}+t^{-r_2/(\beta+2)}\bigr)^\beta\le Ct^{-\sigma},
\end{equation}
where
\begin{equation}\label{eq:iota-power}
 \sigma=\frac{\beta r_2}{\beta+2}=\frac{\beta(\alpha+1)}{\beta-\alpha}
 =1+\frac{\alpha(\beta+1)}{\beta-\alpha}>1.
\end{equation}
Finally, \eqref{eq3.41} and \eqref{eq3.42} yield
\begin{equation}\label{eq3.44}
 |\bar u'(t)|\le |\Om|^{-1/2}\norm{u_t(t)}_2\le Ct^{-r_2/2},
 \quad t\ge1.
\end{equation}

\textit{Step 2. Energy estimates for the mean-zero part.}
Fix $T>0$. Since
\[
 \norm{\Pi h}_r\le\norm{h}_r+|\Om|^{1/r-1}\bigl|\int_\Om h(x)\dd x\bigr|\le2\norm{h}_r
\]
for $1\le r\le\infty$
and $\nabla\Pi h=\nabla h$ for $h\in V$, $\Pi$ is bounded on $V$ and $\mathcal W$.
By \eqref{eq2.14}, \eqref{eq3.40}, and $V\hookrightarrow L^p(\Om)$,
\[
 w\in C([0,T];V)\cap C^1([0,T];L^2(\Om)),\quad w,w_t\in L^p(Q_T).
\]
Define
\begin{equation}\label{eq:mean-energy}
\begin{aligned}
 \mathcal H(t)
 &=\frac12\bigl(\norm{\Pi u_t}_2^2+\norm{\nabla u}_2^2\bigr)
 =\frac12\bigl(\norm{w_t(t)}_2^2+\norm{\nabla w(t)}_2^2\bigr),\\
 \mathcal J(t)
 &=\pair{\Pi u}{\Pi u_t}
 =\pair{w(t)}{w_t(t)}.
\end{aligned}
\end{equation}
By \eqref{eq2.7} and the Sobolev embedding,
\begin{equation}\label{eq3.45}
 \norm{w(t)}_{H^1}+\norm{w(t)}_r
 \le C\norm{\nabla w(t)}_2\le C\mathcal H(t)^{1/2},\quad 2\le r\le\beta+2.
\end{equation}
It follows that
\begin{equation}\label{eq3.46}
 |\mathcal J(t)|\le\norm{w(t)}_2\norm{w_t(t)}_2\le C\norm{\nabla w(t)}_2\norm{w_t(t)}_2\le C\mathcal H(t).
\end{equation}
For almost every $t>0$, define
\[
 \mathcal G(t)=\int_\Om [g(u_t(t,x))-g(\bar u'(t))]w_t(t,x)\dd x.
\]
Since $w_t(t)=u_t(t)-\bar u'(t)$ has zero mean, \eqref{eq3.6} and
H\"older's inequality imply
\begin{equation}\label{eq3.47}
\begin{aligned}
 c\,2^{2-p}\norm{w_t(t)}_p^p\le\mathcal G(t)
 &=\int_\Om g(u_t(t,x))w_t(t,x)\dd x\\
 &\le c\norm{u_t(t)}_p^{p-1}\norm{w_t(t)}_p\le 2c\norm{u_t(t)}_p^p.
\end{aligned}
\end{equation}
In particular, $\mathcal G(\cdot)\in L^1(0,T)$ and
$\norm{w_t(t)}_2\le C\norm{w_t(t)}_p\le C\mathcal G(t)^{1/p}$.

For $\psi\in C_c^\infty((0,T);\mathcal W)$, we have
$(\Pi\psi)_t(t)=\Pi\psi_t(t)$ and
$a_{\mathcal B}(u(t),\Pi\psi(t))=a_{\mathcal B}(w(t),\psi(t))$.
In particular, the time derivative term satisfies
\[
 \int_0^T\pair{u_t(t)}{(\Pi\psi)_t(t)}\dd t
 =\int_0^T\pair{\Pi u_t(t)}{\psi_t(t)}\dd t
 =\int_0^T\pair{w_t(t)}{\psi_t(t)}\dd t.
\]
Testing \eqref{eq1.1} with $\Pi\psi(t)$ and using
$\int_\Om h(x)(\Pi\psi)(t,x)\dd x=\int_\Om(\Pi h)(x)\psi(t,x)\dd x$
for $h\in L^{p'}(\Om)$, we obtain
\[
 w_{tt}(t)+\mathcal B w(t)=-\Pi f(u(t))-\Pi g(u_t(t))
 \quad\text{in }\mathcal D'((0,T);\mathcal W').
\]
By \eqref{eq2.11} and \eqref{eq2.14},
$\Pi f(u)\in C([0,T];L^2(\Om))$ and $\Pi g(u_t)\in L^{p'}(Q_T)$.
Since $w(t)$ and $w_t(t)$ both have zero spatial
mean, adding a spatial constant to either nonlinear term leaves its
pairing with either function unchanged. In these pairings we may
therefore replace $\Pi f(u(t))$ by $f(u(t))-f(\bar u(t))$ and
$\Pi g(u_t(t))$ by $g(u_t(t))-g(\bar u'(t))$.
By Proposition~\ref{prop2.2} and \eqref{eq2.6}, $t\mapsto\mathcal H(t)$ and
$t\mapsto\mathcal J(t)$ are locally absolutely continuous and satisfy, for almost every $t>0$,
\begin{align}
\mathcal H'(t)
&=-\mathcal G(t)-\pair{f(u(t))-f(\bar u(t))}{w_t(t)},
\label{eq3.49}\\
\mathcal J'(t)
&=\norm{w_t(t)}_2^2-\norm{\nabla w(t)}_2^2-\pair{f(u(t))-f(\bar u(t))}{w(t)}
\nonumber\\
&\quad-\int_\Om\bigl[g(u_t(t,x))-g(\bar u'(t))\bigr]w(t,x)\dd x.
\label{eq3.50}
\end{align}

Since $\norm{\bar u(t)}_{H^1}\allowbreak=|\Om|^{1/2}|\bar u(t)|\le\norm{u(t)}_2\le\norm{u(t)}_{H^1}$, \eqref{eq2.11}
and \eqref{eq3.45} yield
\begin{equation}\label{eq:mean-force}
\begin{aligned}
 \norm{f(u(t))-f(\bar u(t))}_2&\le C\bigl(\norm{u(t)}_{H^1}^\beta+\norm{\bar u(t)}_{H^1}^\beta\bigr)\norm{w(t)}_{H^1}\\
 &\le C\iota(t)\norm{w(t)}_{H^1}
 \le C\iota(t)\mathcal H(t)^{1/2}.
\end{aligned}
\end{equation}
Substituting \eqref{eq:mean-force} into \eqref{eq3.49}, we obtain
\begin{equation}\label{eq3.51}
 \mathcal H'(t)\le-\mathcal G(t)+\norm{f(u(t))-f(\bar u(t))}_2\norm{w_t(t)}_2\le-\mathcal G(t)+C\iota(t)\mathcal H(t).
\end{equation}

To estimate \eqref{eq3.50}, set $q=2/(1-\alpha)$.
Since $\alpha<\alpha_c=\beta/(\beta+2)$, we have $2<q<\beta+2$,
so $\norm{w(t)}_q\le C\mathcal H(t)^{1/2}$ by \eqref{eq3.45}.
Indeed, $1/q=(1-\alpha)/2>1/(\beta+2)$ and
$\alpha/2+1/2+1/q=1$.
For $t\ge1$, \eqref{eq3.42} and \eqref{eq3.44} show that
$\norm{u_t(t)}_2+|\bar u'(t)|\le C$.
Thus the mean value theorem and H\"older's inequality with exponents
$2/\alpha$, $2$, and $q$ yield
\[
\begin{aligned}
  &\left|\int_\Om[g(u_t(t,x))-g(\bar u'(t))]w(t,x)\dd x\right|\\
 &\quad\le C\int_\Om \bigl(|u_t(t,x)|^\alpha+|\bar u'(t)|^\alpha\bigr)|w_t(t,x)|\,|w(t,x)|\dd x\\
 &\quad\le C\bigl(\norm{u_t(t)}_2^\alpha+|\bar u'(t)|^\alpha\bigr)
          \norm{w_t(t)}_2\norm{w(t)}_q\\
          &\quad\le C\norm{w_t(t)}_2\mathcal H(t)^{1/2}.
\end{aligned}
\]
Since $\pair{f(u(t))-f(\bar u(t))}{w(t)}\ge0$ by monotonicity and
$\norm{w_t(t)}_2^2-\norm{\nabla w(t)}_2^2=-2\mathcal H(t)+2\norm{w_t(t)}_2^2$,
\eqref{eq3.47} and Young's inequality give, for almost every $t\ge1$,
\begin{equation}\label{eq3.52}
\begin{aligned}
 \mathcal J'(t)
 &\le-2\mathcal H(t)+2\norm{w_t(t)}_2^2+C\norm{w_t(t)}_2\mathcal H(t)^{1/2}\\
 &\le-2\mathcal H(t)+C\mathcal G(t)^{2/p}
 +C\mathcal G(t)^{1/p}\mathcal H(t)^{1/2}\\
 &\le-\mathcal H(t)+C\mathcal G(t)^{2/p}.
\end{aligned}
\end{equation}

\textit{Step 3. Sharp decay of the gradient and mean-zero velocity.}
By \eqref{eq3.41} and \eqref{eq3.42}, the energy in \eqref{eq:mean-energy} satisfies $\mathcal H(t)\le\mathcal H_*$
for $t\ge1$, with $\mathcal H_*>0$ independent of the initial data.
Fix $T>1$. The upper bound at $T$ is immediate if $\mathcal H(T)=0$.
Otherwise, \eqref{eq3.51} and Gr\"onwall's inequality imply that
$\mathcal H(t)
\ge\mathcal H(T)\exp\bigl(-C\int_t^T\iota(s)\dd s\bigr)>0$ on $[1,T]$.

Set $k=\alpha/2=(p-2)/2$. Following the proof of
\cite[Theorem~3.3]{GGH2020}, define on $[1,T]$
\begin{equation}\label{eq:mean-lyapunov}
 \mathcal L(t)=\mathcal H(t)+\varepsilon\mathcal H(t)^k\mathcal J(t).
\end{equation}
To control both the perturbation and the coefficient of $\mathcal H'(t)$, we estimate
\[
 \frac{|\mathcal L(t)-\mathcal H(t)|}{\mathcal H(t)}
 +\varepsilon k\mathcal H(t)^{k-1}|\mathcal J(t)|
 =(1+k)\varepsilon\mathcal H(t)^{k-1}|\mathcal J(t)|
 \le C\varepsilon\mathcal H_*^k.
\]
By \eqref{eq3.46} and $\mathcal H(t)\le\mathcal H_*$, for all sufficiently
small $\varepsilon>0$ independent of $T$ and the initial data,
\begin{equation}\label{eq3.53}
\begin{gathered}
 \frac12\mathcal H(t)\le\mathcal L(t)\le\frac32\mathcal H(t),\\
 \frac12\le 1-C\varepsilon\mathcal H(t)^k
 \le 1+\varepsilon k\mathcal H(t)^{k-1}\mathcal J(t)
 \le 1+C\varepsilon\mathcal H(t)^k\le\frac32.
\end{gathered}
\end{equation}
Since $\mathcal H(t)$ is bounded away from zero on $[1,T]$,
$t\mapsto\mathcal L(t)$ is absolutely continuous there.
Differentiating \eqref{eq:mean-lyapunov} and using \eqref{eq3.51},
\eqref{eq3.52}, and \eqref{eq3.53}, we obtain, for almost every $t\in(1,T)$,
\[
\begin{aligned}
 \mathcal L'(t)
 &=\bigl(1+\varepsilon k\mathcal H(t)^{k-1}\mathcal J(t)\bigr)\mathcal H'(t)
   +\varepsilon\mathcal H(t)^k\mathcal J'(t)\\
 &\le -\frac12\mathcal G(t)+C\iota(t)\mathcal H(t)
      -\varepsilon\mathcal H(t)^{1+k}
      +C\varepsilon\mathcal H(t)^k\mathcal G(t)^{2/p}\\
 &\le -\frac12\mathcal G(t)+C\iota(t)\mathcal H(t)-\varepsilon\mathcal H(t)^{1+k} +\frac14\mathcal G(t)+C\varepsilon^{p/(p-2)}\mathcal H(t)^{kp/(p-2)}\\
 &= -\frac14\mathcal G(t)+C\iota(t)\mathcal H(t)
      -\bigl(\varepsilon-C\varepsilon^{p/(p-2)}\bigr)\mathcal H(t)^{1+k}.
\end{aligned}
\]
The estimate in the penultimate line follows from Young's inequality with exponents
$p/2$ and $p/(p-2)$.
The last equality uses $kp/(p-2)=p/2=1+k$.
Choosing $\varepsilon$ so small that $C\varepsilon^{p/(p-2)}\le\varepsilon/2$
and using \eqref{eq3.53}, we obtain
\begin{equation}\label{eq3.54}
 \mathcal L'(t)\le-\frac{\varepsilon}{2}\mathcal H(t)^{1+k}+C\iota(t)\mathcal H(t)\le -c_*\mathcal L(t)^{1+k}+C\iota(t)\mathcal L(t).
\end{equation}

With $C$ as in \eqref{eq3.54}, set
$\varrho(t)=\exp\bigl(kC\int_1^t\iota(s)\dd s\bigr)$.
Then $\varrho'(t)=kC\iota(t)\varrho(t)$, and since $\sigma>1$ by \eqref{eq:iota-power},
\[
 0\le\int_1^t\iota(s)\dd s
 \le C\int_1^t s^{-\sigma}\dd s
 = C\frac{1-t^{1-\sigma}}{\sigma-1}\le\frac{C}{\sigma-1}.
\]
By \eqref{eq3.43}, $1\le\varrho(t)\le C_0$ uniformly in $T$ and the
initial data. Multiplying \eqref{eq3.54} by $-k\varrho(t)\mathcal L(t)^{-k-1}$, we find
\[
 \frac{\dd}{\dd t}\bigl(\varrho(t)\mathcal L(t)^{-k}\bigr)
 =k\varrho(t)\mathcal L(t)^{-k-1}\bigl(C\iota(t)\mathcal L(t)-\mathcal L'(t)\bigr)
 \ge kc_*\varrho(t)\ge kc_*.
\]
Integrating over $[1,T]$ and using \eqref{eq3.53}, we obtain
\[
\begin{aligned}
 C_0\mathcal L(T)^{-k}\ge\varrho(T)\mathcal L(T)^{-k}
 &\ge \mathcal L(1)^{-k}+kc_*(T-1)\\
 &\ge \bigl(\frac32\mathcal H_*\bigr)^{-k}+kc_*(T-1)
 \ge c_1T.
\end{aligned}
\]
Thus $\mathcal H(T)\le 2\mathcal L(T)\le CT^{-1/k}$.
Since $1/k=r_1$ and $\mathcal H(1)\le\mathcal H_*$, this proves
\eqref{eq2.27} by \eqref{eq3.40}, \eqref{eq:mean-energy}, and $\nabla w(t)=\nabla u(t)$.

For the full range $0<\alpha<\beta$, the simultaneous lower bounds
\eqref{eq2.28} follow by squaring \eqref{eq3.20} in
Lemma~\ref{lem3.2} under \textup{(N)} and using \eqref{eq3.40}.

\textit{Step 4. Upper bound for the full velocity.}
If $\alpha_c\le\alpha<\beta$, then $r_N=r_1=\min\{r_1,r_V\}$,
so the upper bound in \eqref{eq2.29} follows from \eqref{eq1.6}.
Suppose $0<\alpha<\alpha_c$ and set $y(t)=\bar u'(t)$.
By \eqref{eq:rates} and \eqref{eq2.22},
\begin{equation}\label{eq:mean-exponents}
 \nu:=\frac{r_V}{2}=\frac{\beta+1}{\beta-\alpha}<\frac1\alpha,
 \quad \frac{(\beta+1)r_2}{\beta+2}=(\alpha+1)\nu.
\end{equation}

For $T>0$, test \eqref{eq1.1} in the weak formulation \eqref{eq2.16}
with $\eta(t)\cdot1$, where $\eta\in C_c^\infty((0,T))$.
Since $a_{\mathcal B}(u(t),1)=0$ under \textup{(N)} and $u_t(t)=y(t)+w_t(t)$,
\begin{equation}\label{eq3.56}
 y'(t)=-\frac1{|\Om|}\int_\Om [f(u(t,x))+g(y(t)+w_t(t,x))]\dd x
 \quad\text{in }\mathcal D'(0,T).
\end{equation}
By \eqref{eq2.11} and \eqref{eq2.14}, the right-hand side belongs
to $L^{p'}(0,T)$, so $y(\cdot)\in W^{1,p'}(0,T)$.
For $y,z\in\R$ with $y\ne0$, strong monotonicity implies
\[
 \operatorname{sgn}(y)\bigl[g(y+z)-g(z)\bigr]
 =\frac{[g(y+z)-g(z)]y}{|y|}
 \ge c\,2^{2-p}|y|^{p-1}.
\]

Applying \eqref{eq3.6} with $\xi=y+z$ and $\eta=z$, we see that for
$y,z\in\R$ and $c_0=c\,2^{2-p}$,
\begin{equation}\label{eq:damping-sign}
 \operatorname{sgn}(y)g(y+z)
 \ge c_0|y|^{\alpha+1}+\operatorname{sgn}(y)g(z)
 \ge c_0|y|^{\alpha+1}-c|z|^{\alpha+1},
\end{equation}
where $\operatorname{sgn}(0)=0$.
Multiplying \eqref{eq3.56} by $\operatorname{sgn}(y(t))$ and using
\eqref{eq:damping-sign}, H\"older's inequality ($\alpha+1<2$), \eqref{eq1.6}, and \eqref{eq2.27},
we obtain, for almost every $t\ge1$,
\begin{equation}\label{eq3.57}
\begin{aligned}
 \frac{\dd}{\dd t}|y(t)| + c_0|y(t)|^{\alpha+1}
 &\le\frac1{|\Om|}\int_\Om\bigl(b|u(t,x)|^{\beta+1}+c|w_t(t,x)|^{\alpha+1}\bigr)\dd x\\
 &\le C\bigl(\norm{u(t)}_{\beta+2}^{\beta+1}
              +\norm{w_t(t)}_2^{\alpha+1}\bigr)\\
 &\le C\bigl(t^{-(\beta+1)r_2/(\beta+2)}
               +t^{-(\alpha+1)r_1/2}\bigr)\\
 &\le C\bigl(t^{-(\alpha+1)\nu}
              +t^{-(\alpha+1)/\alpha}\bigr)
 \le C_1t^{-(\alpha+1)\nu}.
\end{aligned}
\end{equation}

By \eqref{eq3.44}, we can choose $K>0$ independently of the initial
data so that $K\ge |y(1)|$ and $c_0K^{\alpha+1}-\nu K\ge C_1$.
Set $\Xi(t)=Kt^{-\nu}$. Since $\alpha\nu<1$ by \eqref{eq:mean-exponents},
\begin{equation}\label{eq3.58}
\begin{aligned}
 \Xi'(t)+c_0\Xi(t)^{\alpha+1}
 &=-\nu Kt^{-\nu-1}+c_0 K^{\alpha+1}t^{-(\alpha+1)\nu}\\
 &=\bigl(c_0K^{\alpha+1}-\nu Kt^{\alpha\nu-1}\bigr)t^{-(\alpha+1)\nu}\\
 &\ge C_1t^{-(\alpha+1)\nu},\quad t\ge1.
\end{aligned}
\end{equation}
By \eqref{eq3.57} and \eqref{eq3.58}, the locally absolutely continuous
function $(|y(t)|-\Xi(t))_+$ has nonpositive derivative almost everywhere.
More precisely, by the chain rule,
\[
 \frac{\dd}{\dd t}(|y(t)|-\Xi(t))_+
 \le c_0\mathbf 1_{\{|y(t)|>\Xi(t)\}}
       \bigl(\Xi(t)^{\alpha+1}-|y(t)|^{\alpha+1}\bigr)\le0
 \quad\text{a.e.}
\]
Since it vanishes at $t=1$, we obtain
\begin{equation}\label{eq3.59}
 |\bar u'(t)|=|y(t)|\le\Xi(t)=Kt^{-\nu},\quad t\ge1.
\end{equation}
Finally, \eqref{eq3.41}, \eqref{eq2.27}, and \eqref{eq3.59} yield
\[
 \norm{u_t(t)}_2^2=\norm{w_t(t)}_2^2+|\Om|\,|\bar u'(t)|^2\le C\bigl(t^{-r_1}+t^{-2\nu}\bigr)
 \le Ct^{-r_V},\quad t\ge1,
\]
which proves the upper bound in \eqref{eq2.29}.

\textit{Step 5. Matching lower bound for the full velocity.}
If $\alpha_c<\alpha<\beta$, then $\min\{r_1,r_V\}=r_1$ by \eqref{eq:above-critical},
so the lower bound in \eqref{eq2.29} follows from
\eqref{eq2.28} and \eqref{eq3.41}.

For $0<\alpha<\beta$ and fixed $t>0$, set
\[
 d=\frac{\alpha+1}{\beta-\alpha}=\frac{r_2}{\beta+2},
 \quad A=\delta t^{-d},\quad \delta>0.
\]
Consider the spatially constant Neumann solution $u(s,x)=m(s)$, where
\begin{equation}\label{eq:constant-ivp}
 m''(s)+f(m(s))+g(m'(s))=0,\quad m(0)=A,\quad m'(0)=0.
\end{equation}
The scalar energy identity ensures global existence and implies
\[
 c\int_0^t|m'(s)|^p\dd s=\frac{b A^{\beta+2}}{\beta+2}-\frac{b|m(t)|^{\beta+2}}{\beta+2}-\frac12|m'(t)|^2\le \frac{b A^{\beta+2}}{\beta+2}.
\]
By H\"older's inequality and $d(\beta-\alpha)=p-1$,
\[
\begin{aligned}
 \sup_{0\le s\le t}|m(s)-A|&\le\int_0^t|m'(s)|\dd s\le t^{1-1/p}\biggl(\int_0^t|m'(s)|^p\dd s\biggr)^{1/p}\\
 &\le Ct^{1-1/p}A^{(\beta+2)/p}=CA\bigl(t^{p-1}A^{\beta-\alpha}\bigr)^{1/p}
 =CA\delta^{(\beta-\alpha)/p}.
\end{aligned}
\]
Fix $\delta>0$ so small that $C\delta^{(\beta-\alpha)/p}\le1/2$,
independently of $t$. Then
\begin{equation}\label{eq3.61}
 m(s)\ge A-|m(s)-A|\ge A\bigl(1-C\delta^{(\beta-\alpha)/p}\bigr)\ge A/2,\quad 0\le s\le t.
\end{equation}

Now let $0<\alpha\le\alpha_c$ and $t\ge1$.
Choose $c_*>0$ so small that
$c_*+c\,c_*^{\alpha+1}\le b(\delta/2)^{\beta+1}$.
The restriction on $\alpha$ ensures that
\[
 d+2-d(\beta+1)=2-\beta d
 =\frac{\beta-\alpha(\beta+2)}{\beta-\alpha}\ge0.
\]
Since $d(\beta+1)=(\alpha+1)(d+1)\le d+2$,
we have, for $0\le s\le t$,
\[
\begin{aligned}
 \frac{\dd}{\dd s}\bigl(c_*s t^{-d-2}\bigr)+g(c_*s t^{-d-2})
 &=c_*t^{-d-2}+c\,c_*^{\alpha+1}s^{\alpha+1}t^{-(d+2)(\alpha+1)}\\
 &\le c_*t^{-d-2}+c\,c_*^{\alpha+1}t^{-(d+1)(\alpha+1)}\\
 &\le (c_*+c\,c_*^{\alpha+1})t^{-d(\beta+1)}\\
 &\le b(A/2)^{\beta+1}\le f(m(s))\\
 &=-m''(s)+g(-m'(s)),
\end{aligned}
\]
where we used \eqref{eq3.61} and the oddness of $g$.
Testing this inequality with
$(c_*s t^{-d-2}+m'(s))_+$, we find
\[
\begin{aligned}
 &\frac12\frac{\dd}{\dd s}\bigl[(c_*s t^{-d-2}+m'(s))_+\bigr]^2\\
 &\quad\le (c_*s t^{-d-2}+m'(s))_+
         \bigl[g(-m'(s))-g(c_*s t^{-d-2})\bigr]\le0.
\end{aligned}
\]
Since $m'(0)=0$ and $g$ is increasing, comparison shows that
$-m'(s)\ge c_*s t^{-d-2}$ on $[0,t]$. Taking $s=t$, we obtain
\[
 \norm{u_t(t)}_2^2=|\Om|\,|m'(t)|^2
 \ge|\Om|c_*^2t^{-2(d+1)}=|\Om|c_*^2t^{-r_V}.
\]
Since $r_V\le r_1$, this proves the lower bound in \eqref{eq2.29}.
\end{proof}

\subsection{Sharp energy, gradient, and displacement bounds}\label{sec:energy-gradient-proof}
The spectral-packet construction in Lemma~\ref{lem3.2}
provides sharp lower bounds for the gradient and velocity
in the relevant parameter ranges, but does not directly
control the displacement from below. To obtain the required
displacement bounds, we first study a scalar equation with
suitably chosen initial velocity. Under Neumann conditions,
the resulting spatially constant solutions are admissible.
Under Dirichlet conditions, finite propagation allows us
to transfer the scalar lower bound to an interior region
for short times.

\begin{lemma}[Scalar displacement bound]\label{lem:scalar-displacement}
Assume $0<\alpha<\beta$, fix $\lambda\in\R$, and set
$d_1=r_1/(\beta+2)$.
For each $t>0$, the solution of
\begin{equation}\label{eq:scalar-ivp}
 m''(s)-\lambda m(s)+f(m(s))+g(m'(s))=0,\quad
 m(0)=0,\quad m'(0)=\sqrt{2}\,t^{-1/\alpha}
\end{equation}
exists for all $s\ge0$. There are constants $\delta>0$ and
$t_1\in(0,1]$, independent of $t$, such that
\begin{equation}\label{eq:scalar-max}
 \max_{t\le s\le2t}|m(s)|\ge\delta t^{-d_1}
\end{equation}
whenever either \textup{(i)} $\lambda=0$, $\alpha_c<\alpha<\beta$
and $t\ge1$, or \textup{(ii)} $0<\alpha<\alpha_c$ and $0<t\le t_1$.
\end{lemma}

\begin{proof}
Since $\beta>0$, there exists a constant $C_\lambda\ge 0$, with $C_\lambda=0$ when $\lambda=0$, such that
\begin{equation}\label{241}
0\le U_\lambda(z)=\frac b{\beta+2}|z|^{\beta+2}
 -\frac{\lambda}{2}z^2+C_\lambda
 \le C|z|^{\beta+2}+2C_\lambda,\quad z\in\R.
\end{equation}
Indeed, Young's inequality allows us to choose $C_\lambda$ so that
\begin{equation}\label{eq:potential-young}
 \frac{|\lambda|}{2}z^2\le\frac{b}{2(\beta+2)}|z|^{\beta+2}+C_\lambda,
 \quad
 U_\lambda(z)\ge\frac{b}{2(\beta+2)}|z|^{\beta+2}.
\end{equation}
The energy $e(s)=\frac12|m'(s)|^2+U_\lambda(m(s))$ is coercive and
satisfies
\[
 e'(s)=-m'(s)g(m'(s))=-c|m'(s)|^{\alpha+2}\le0,
\]
so the solution is global.
While $e(s)>0$, we have
\[
 \frac{\dd}{\dd s}\bigl(e(s)^{-\alpha/2}\bigr)
=\frac{\alpha c}{2}\frac{|m'(s)|^{\alpha+2}}{e(s)^{1+\alpha/2}}
\le\frac{\alpha c}{2}\frac{(2e(s))^{1+\alpha/2}}{e(s)^{1+\alpha/2}}\le\alpha c\,2^{\alpha/2}.
\]
Integration excludes a first zero and yields
\[
 e(s)\ge\bigl(e(0)^{-\alpha/2}+Cs\bigr)^{-2/\alpha},\quad s\ge0.
\]
By \eqref{eq:scalar-ivp}, $e(0)=t^{-r_1}+C_\lambda$, so $e(0)^{-\alpha/2}\le (t^{-r_1})^{-\alpha/2}=t$
and thus
\begin{equation}\label{eq3.69}
 e(s)\ge(t+2Ct)^{-2/\alpha}\ge c_*t^{-r_1},\quad t\le s\le2t.
\end{equation}

Choose $s_t\in[t,2t]$ maximizing $|m(s)|$. In both cases,
$t^{1/\alpha-1-d_1}=t^{\alpha_c/\alpha-1}\le1$.
By the mean value theorem, there exists $s\in(t,2t)$ such that
\begin{equation}\label{eq3.70}
 t^{1/\alpha}|m'(s)|=t^{1/\alpha-1}|m(2t)-m(t)|\le 2t^{1/\alpha-1-d_1}t^{d_1}|m(s_t)|
 \le 2t^{d_1}|m(s_t)|.
\end{equation}
At this $s$, \eqref{241}, \eqref{eq3.69}, \eqref{eq3.70}, and the bound on
$U_\lambda$ imply
\[
\begin{aligned}
 c_*\le t^{r_1}e(s)
 &=\frac12\bigl(t^{1/\alpha}|m'(s)|\bigr)^2+t^{r_1}U_\lambda(m(s))\\
 &\le 2\bigl(t^{d_1}|m(s_t)|\bigr)^2+Ct^{r_1}|m(s)|^{\beta+2}+2C_\lambda t^{r_1}\\
 &\le 2\bigl(t^{d_1}|m(s_t)|\bigr)^2
       +Ct^{r_1}|m(s_t)|^{\beta+2}+2C_\lambda t^{r_1}\\
 &= 2\bigl(t^{d_1}|m(s_t)|\bigr)^2
 +C\bigl(t^{d_1}|m(s_t)|\bigr)^{\beta+2}+2C_\lambda t^{r_1}.
\end{aligned}
\]
The last term vanishes in case \textup{(i)}. In case \textup{(ii)},
choose $t_1\in(0,1]$ so that $2C_\lambda t_1^{r_1}\le c_*/2$.
After subtracting this term we have
\[
 \frac{c_*}{2}\le 2\bigl(t^{d_1}|m(s_t)|\bigr)^2
       +C\bigl(t^{d_1}|m(s_t)|\bigr)^{\beta+2},
\]
so we may choose $\delta>0$ with $2\delta^2+C\delta^{\beta+2}<c_*/2$.
In either case, $t^{d_1}|m(s_t)|\ge\delta$ for some $\delta>0$
independent of $t$.
\end{proof}

\begin{lemma}[Local finite propagation]\label{lem:local-propagation}
Assume \textup{(D)} and $0<\alpha<\beta$. Let $B(x_0,2\rho)\Subset\Om$,
$0<t\le\rho/2$, and set $B_s=B(x_0,2\rho-s)$ for $0\le s\le2t$.
Let $m\in C^2([0,2t])$ solve
\[
 m''(s)-\lambda m(s)+f(m(s))+g(m'(s))=0.
\]
If an energy solution $u$ of \eqref{eq1.1} satisfies
$(u(0,x),u_t(0,x))=(m(0),m'(0))$ for almost every $x\in B_0$,
then, for every $s\in[0,2t]$, $u(s,x)=m(s)$ for almost every $x\in B_s$.
\end{lemma}

\begin{proof}
Define $w(s,x)=u(s,x)-m(s)$ and
\[
 F(s,x)=f(u(s,x))-f(m(s)),\quad
 G(s,x)=g(u_t(s,x))-g(m'(s)),
\]
\[
 \mathcal S(s,x)=\frac12\bigl(|w_t(s,x)|^2+|\nabla w(s,x)|^2+|w(s,x)|^2\bigr).
\]
Then $w_{tt}(s,x)-\Delta w(s,x)=\lambda w(s,x)-F(s,x)-G(s,x)$ in $\mathcal D'((0,2t)\times\Om)$.
For $0<\varepsilon<\rho/2$, define
\begin{equation}\label{eq:cone-cutoff}
 \zeta_\varepsilon(s,x)
 =\vartheta\bigl((2\rho-s-|x-x_0|)/\varepsilon\bigr),
\end{equation}
where $\vartheta\in C^\infty(\mathbb R)$ is nondecreasing, $\vartheta(s)=0$ for $s\le 0$, and $\vartheta(s)=1$ for $s\ge 1$. Since $2t\le\rho$, the cutoff is
constant near $x_0$, smooth, and compactly supported in $\Om$.

First consider a strong solution as in Proposition~\ref{prop2.1},
without assuming that the initial data agree on $B_0$.
For almost every $s$, $w_t(s)\in H^1(\Om)$, so
$\zeta_\varepsilon(s) w_t(s)\in H_0^1(\Om)\cap L^p(\Om)$.
The localized energy is absolutely continuous by the strong solution
regularity. Testing the difference equation with $\zeta_\varepsilon(s) w_t(s)$
and using the product rule yields, for almost every $s\in(0,2t)$,
\begin{equation}\label{eq3.72}
\begin{aligned}
 &\frac{\dd}{\dd s}\int_\Om\zeta_\varepsilon(s,x) \mathcal S(s,x)\dd x\\
 &\quad=\int_\Om \partial_s\zeta_\varepsilon(s,x)\mathcal S(s,x)\dd x+\int_\Om\zeta_\varepsilon(s,x)\bigl(w_{tt}(s,x)w_t(s,x)\\
 &\qquad
      +\nabla w(s,x)\cdot\nabla w_t(s,x)+w(s,x)w_t(s,x)\bigr)\dd x\\
 &\quad=\int_\Om\bigl(\partial_s\zeta_\varepsilon(s,x)\mathcal S(s,x)-w_t(s,x)\nabla\zeta_\varepsilon(s,x)\cdot\nabla w(s,x)\bigr)\dd x\\
 &\qquad+\int_\Om\zeta_\varepsilon(s,x)
       \bigl((\lambda+1)w(s,x)-F(s,x)-G(s,x)\bigr)w_t(s,x)\dd x.
\end{aligned}
\end{equation}
For the cutoff terms, it follows from $\partial_s\zeta_\varepsilon(s,x)=-|\nabla\zeta_\varepsilon(s,x)|$ and
$\mathcal S(s,x)\ge |w_t(s,x)|\allowbreak|\nabla w(s,x)|$ that
\[
\begin{aligned}
 &\partial_s\zeta_\varepsilon(s,x)\mathcal S(s,x)
 -w_t(s,x)\nabla\zeta_\varepsilon(s,x)\cdot\nabla w(s,x)\\
 &\quad\le -\frac{|\nabla\zeta_\varepsilon(s,x)|}{2}
 \bigl((|w_t(s,x)|-|\nabla w(s,x)|)^2+|w(s,x)|^2\bigr).
\end{aligned}
\]
Thus, the first integral is nonpositive. Also, $G(s,x) w_t(s,x)\ge0$ by monotonicity.
As $\varepsilon\downarrow0$, the cutoff $\zeta_\varepsilon(s,\cdot)$ in \eqref{eq:cone-cutoff} converges
to the indicator of $B_s$. Integrating \eqref{eq3.72} from $0$ to $s$
and applying dominated convergence to the remaining terms, we deduce
\begin{equation}\label{eq3.73}
 \int_{B_s}\mathcal S(s,x)\dd x
 \le\int_{B_0}\mathcal S(0,x)\dd x
 +\int_0^s\int_{B_\sigma}
 \bigl|\bigl((\lambda+1)w(\sigma,x)-F(\sigma,x)\bigr)w_t(\sigma,x)\bigr|\dd x\dd\sigma.
\end{equation}

The strong approximation \eqref{eq:strong-convergence} in Proposition~\ref{prop2.1} and \eqref{eq2.11}
ensure convergence of $\mathcal S$ in $C([0,2t];L^1(\Om))$ and of $w$, $w_t$,
and $F$ in $C([0,2t];L^2(\Om))$. Thus \eqref{eq3.73} holds for the
given energy solution. Since $w(0)=w_t(0)=0$ on $B_0$, we also have
$\nabla w(0)=0$ there, so the initial integral vanishes.

The embeddings $H^1(B_\sigma)\hookrightarrow L^{2\beta+2}(B_\sigma)$
are uniform in $\sigma$ by scaling, since the radii lie in $[\rho,2\rho]$.
As $u(\sigma)$ and $m(\sigma)$ are bounded in $H^1(\Om)$ on $[0,2t]$,
the argument of \eqref{eq2.11} on $B_\sigma$ gives
\begin{equation}\label{eq3.74}
\begin{aligned}
 \norm{F(\sigma)}_{L^2(B_\sigma)}
 &\le C\bigl(\norm{u(\sigma)}_{L^{2\beta+2}(B_\sigma)}^\beta
         +\norm{m(\sigma)}_{L^{2\beta+2}(B_\sigma)}^\beta\bigr)\norm{w(\sigma)}_{L^{2\beta+2}(B_\sigma)}\\
 &\le C_{t,\rho,u,m}\norm{w(\sigma)}_{H^1(B_\sigma)},
 \quad 0\le\sigma\le2t.
\end{aligned}
\end{equation}
By Cauchy--Schwarz, \eqref{eq3.73} and \eqref{eq3.74} yield
\[
\begin{aligned}
 \int_{B_s}\mathcal S(s,x)\dd x
 &\le\int_0^s
     \bigl(|\lambda+1|\norm{w(\sigma)}_{L^2(B_\sigma)}
       +\norm{F(\sigma)}_{L^2(B_\sigma)}\bigr)
        \norm{w_t(\sigma)}_{L^2(B_\sigma)}\dd\sigma\\
 &\le C_{t,\rho,u,m}\int_0^s\norm{w(\sigma)}_{H^1(B_\sigma)}
                 \norm{w_t(\sigma)}_{L^2(B_\sigma)}\dd\sigma\\
 &\le C_{t,\rho,u,m}\int_0^s\int_{B_\sigma}\mathcal S(\sigma,x)\dd x\dd\sigma.
\end{aligned}
\]
The left-hand side is continuous in $s$ since
$\mathcal S\in C([0,2t];L^1(\Om))$ and the radius varies continuously.
By Gr\"onwall's inequality it vanishes for every $s\in[0,2t]$.
It follows that $w(s,x)=0$ for almost every $x\in B_s$.
\end{proof}

\begin{proof}[Proof of Theorem~\ref{thm2.7}]
\textit{Step 1. Sharp short-time bounds for the energy and gradient.}
By \eqref{eq1.5} on $(0,2)$ and \eqref{eq2.9},
\begin{equation}\label{eq:short-gradient-upper}
 \sup_{(u_0,u_1)\in\mathcal X} E(t)
 +\sup_{(u_0,u_1)\in\mathcal X}\norm{\nabla u(t)}_2^2
 \le C(t^{-1/\gamma_S}+1)\le Ct^{-r_S},\quad 0<t\le1.
\end{equation}
By \eqref{eq3.20} in Lemma~\ref{lem3.2},
\begin{equation}\label{eq:short-gradient-r1}
 \sup_{(u_0,u_1)\in\mathcal X}\norm{\nabla u(t)}_2^2\ge c_*t^{-r_1}.
\end{equation}
Since $r_S=\max\{r_1,r_2\}$ and
\[
 \sup_{(u_0,u_1)\in\mathcal X}\norm{\nabla u(t)}_2^2
 \le C\sup_{(u_0,u_1)\in\mathcal X} E(t),
\]
it remains to prove that, for small $t>0$,
\[
 \sup_{(u_0,u_1)\in\mathcal X}\norm{\nabla u(t)}_2^2\ge c_*t^{-r_2}.
\]

Fix a nonzero real-valued $\chi\in C_c^\infty(\Om)$ and define, for $K\ge1$,
\begin{equation}\label{eq3.62}
 \phi_K(x)=K^{-1}\partial_{x_1}\bigl(\chi(x)\sin(Kx_1)\bigr)
 =\chi(x)\cos(Kx_1)+K^{-1}(\partial_{x_1}\chi)(x)\sin(Kx_1).
\end{equation}
Then $\phi_K\in C_c^\infty(\Om)$, $\int_\Om\phi_K(x)\dd x\allowbreak=K^{-1}\int_\Om\partial_{x_1}\bigl(\chi(x)\sin(Kx_1)\bigr)\dd x=0$, and
\begin{align}
 \norm{\phi_K}_{\beta+2}&\le\norm{\chi}_{\beta+2}+K^{-1}\norm{\partial_{x_1}\chi}_{\beta+2}\le C,\label{eq3.63}\\
 \norm{\nabla\phi_K}_2&\le K\norm{\chi}_2+2\norm{\nabla\chi}_2+K^{-1}\norm{\nabla\partial_{x_1}\chi}_2\le CK,\label{eq3.64}
\end{align}
where $C$ is independent of $K$.
The error in the squared norm can be estimated by
\[
\begin{aligned}
 &\left|\norm{\phi_K}_2^2-\norm{\chi(x)\cos(Kx_1)}_2^2\right|\\
 &\quad\le\bigl(\norm{\phi_K}_2+\norm{\chi}_2\bigr)
         \norm{\phi_K(x)-\chi(x)\cos(Kx_1)}_2
 \le \frac{C}{K}.
\end{aligned}
\]
Since $\norm{\phi_K(x)-\chi(x)\cos(Kx_1)}_2\le C/K$, integration by parts
in $x_1$ yields
\[
\begin{aligned}
 \left|\norm{\phi_K}_2^2-\frac12\norm{\chi}_2^2\right|
 &\le\left|\int_\Om\chi(x)^2
     \left(\cos^2(Kx_1)-\frac12\right)\dd x\right|+\frac CK\\
 &\le \frac12\left|\int_\Om\chi(x)^2\cos(2Kx_1)\dd x\right|+\frac{C}{K}\\
 &\le\frac1{4K}\int_\Om\bigl|\partial_{x_1}\bigl(\chi(x)^2\bigr)\bigr|\dd x+\frac CK
 \le\frac{C}{K}.
\end{aligned}
\]
Thus, for some $K_0\ge1$,
\begin{equation}\label{eq3.65}
 \frac14\norm{\chi}_2^2\le\norm{\phi_K}_2^2
 \le\frac34\norm{\chi}_2^2,\quad K\ge K_0.
\end{equation}

Set $d=r_2/(\beta+2)=(\alpha+1)/(\beta-\alpha)$ and take
\begin{equation}\label{eq:osc-scales}
 A=\delta t^{-d},\quad K=A^{\beta/2},
\end{equation}
where $\delta>0$ will be fixed independently of $t$.
For $K\ge K_0$, consider the initial data
\begin{equation}\label{eq3.66}
 (u(0),u_t(0))=(A\phi_K,0).
\end{equation}
Since $A^2K^2=A^{\beta+2}$, \eqref{eq2.9}, \eqref{eq3.63}, and
\eqref{eq3.64} imply
\[
\begin{aligned}
 E(0)&\le C\bigl(A^2\norm{\nabla\phi_K}_2^2+A^{\beta+2}\norm{\phi_K}_{\beta+2}^{\beta+2}\bigr)\\
 &\le C(A^2K^2+A^{\beta+2})\le CA^{\beta+2}.
\end{aligned}
\]
Applying \eqref{eq3.12} with $s=0$ and using $d(\beta-\alpha)=p-1$, we obtain
\begin{equation}\label{eq:osc-displacement}
\begin{aligned}
 \norm{u(t)-A\phi_K}_2
 &\le Ct^{1-1/p}\bigl(E(0)-E(t)\bigr)^{1/p}\le Ct^{1-1/p}E(0)^{1/p}\\
 &\le Ct^{1-1/p}A^{(\beta+2)/p}=CA\bigl(t^{p-1}A^{\beta-\alpha}\bigr)^{1/p}
 =CA\delta^{(\beta-\alpha)/p}.
\end{aligned}
\end{equation}
Fix $\delta>0$ so that $C\delta^{(\beta-\alpha)/p}\le\norm{\chi}_2/4$.
Then choose $t_0\in(0,1]$ so that $K\ge K_0$ for $0<t\le t_0$.
For such $t$, \eqref{eq3.65}, \eqref{eq:osc-displacement}, and Cauchy--Schwarz yield
\begin{equation}\label{eq3.67}
\begin{aligned}
 \pair{u(t)}{\phi_K}
 &=A\norm{\phi_K}_2^2+\pair{u(t)-A\phi_K}{\phi_K}\\
 &\ge\bigl(A\norm{\phi_K}_2-\norm{u(t)-A\phi_K}_2\bigr)\norm{\phi_K}_2\\
 &\ge A\bigl(\norm{\phi_K}_2-\frac14\norm{\chi}_2\bigr)\norm{\phi_K}_2\ge\frac{A}{2}\norm{\phi_K}_2^2\ge c_*A.
\end{aligned}
\end{equation}
Using the derivative representation in \eqref{eq3.62} and integrating
by parts, we obtain
\begin{equation}\label{eq:osc-test}
\begin{aligned}
 |\pair{u(t)}{\phi_K}|
 &=K^{-1}\left|\int_\Om u(t,x)\partial_{x_1}\bigl(\chi(x)\sin(Kx_1)\bigr)\dd x\right|\\
 &=K^{-1}\left|\int_\Om\partial_{x_1}u(t,x)\chi(x)\sin(Kx_1)\dd x\right|\\
 &\le K^{-1}\norm{\chi}_2\norm{\nabla u(t)}_2.
\end{aligned}
\end{equation}
Combining \eqref{eq:osc-test} with \eqref{eq3.67}, we obtain
\[
\begin{aligned}
 \sup_{(u_0,u_1)\in\mathcal X}\norm{\nabla u(t)}_2^2
 &\ge\norm{\nabla u(t)}_2^2
 \ge\frac{K^2}{\norm{\chi}_2^2}|\pair{u(t)}{\phi_K}|^2\\
 &\ge c_*A^2K^2=c_*A^{\beta+2}\\
 &=c_*\delta^{\beta+2}t^{-d(\beta+2)}
 =c_*\delta^{\beta+2}t^{-r_2},\quad 0<t\le t_0.
\end{aligned}
\]
Together with \eqref{eq:short-gradient-upper}, the $t^{-r_1}$ lower bound in \eqref{eq:short-gradient-r1}, and \eqref{eq2.9}, this proves
\eqref{eq2.30}.

\textit{Step 2. Long-time bounds under \textup{(D)} and the gradient bound under \textup{(N)}.}
Under \textup{(D)}, \eqref{eq2.24} and the Sobolev embedding give
\[
 P(u(t))\le C\norm{\nabla u(t)}_2^{\beta+2}\le Ct^{-(\beta+2)/\alpha}\le Ct^{-r_1}
\]
for $t\ge1$.
In particular, for every such solution,
\[
 E(t)\le C\bigl(\norm{u_t(t)}_2^2+\norm{\nabla u(t)}_2^2+P(u(t))\bigr)
 \le C\bigl(t^{-r_1}+t^{-(\beta+2)/\alpha}\bigr)\le Ct^{-r_1}.
\]
Thus \eqref{eq2.32} follows from \eqref{eq2.9} and \eqref{eq2.25} in Theorem~\ref{thm2.5}.
Under \textup{(N)}, \eqref{eq2.34} follows from \eqref{eq2.27}
and \eqref{eq2.28} in Theorem~\ref{thm2.6}.

\textit{Step 3. Sharp long-time displacement and energy bounds
under \textup{(N)}.}
Fix $t\ge1$. For any solution of $m''(s)+f(m(s))+g(m'(s))=0$
on $[0,\infty)$ and any $s_t\ge t$, the function
$u(s,x)=m(s+s_t-t)$ is a spatially constant Neumann solution
of \eqref{eq1.1}.
Thus, by \eqref{eq2.9} and \eqref{eq1.6},
\begin{equation}\label{eq:shifted-solution}
\begin{aligned}
 |\Om|\,|m(s_t)|^{\beta+2}=\norm{u(t)}_{\beta+2}^{\beta+2}
 &\le \sup_{(u_0,u_1)\in\mathcal X}\norm{u(t)}_{\beta+2}^{\beta+2}\\
 &\le C \sup_{(u_0,u_1)\in\mathcal X} E(t)\le Ct^{-r_N}.
\end{aligned}
\end{equation}
It suffices to choose $m$ and $s_t$ so that
$|m(s_t)|\ge c_*t^{-r_N/(\beta+2)}$.

If $0<\alpha\le\alpha_c$, then $r_N=r_2$.
Take $s_t=t$ and apply \eqref{eq3.61} to the solution of \eqref{eq:constant-ivp} with
$A=\delta t^{-r_2/(\beta+2)}$ to obtain $m(t)\ge A/2=(\delta/2)t^{-r_N/(\beta+2)}$.
If $\alpha_c<\alpha<\beta$, then $r_N=r_1$, and
\eqref{eq:scalar-max} in Lemma~\ref{lem:scalar-displacement}\textup{(i)} with $\lambda=0$
provides the required bound for some $s_t\in[t,2t]$.
For either choice, \eqref{eq:shifted-solution} yields
\[
 c_*t^{-r_N}\le|\Om|\,|m(s_t)|^{\beta+2}
 \le\sup_{(u_0,u_1)\in\mathcal X}\norm{u(t)}_{\beta+2}^{\beta+2}
 \le C\sup_{(u_0,u_1)\in\mathcal X}E(t).
\]
This proves \eqref{eq2.35} and \eqref{eq2.33}.

\textit{Step 4. Sharp short-time displacement bounds.}
The upper bound in \eqref{eq2.31} follows from \eqref{eq1.5}.

If $\alpha_c\le\alpha<\beta$, then $r_S=r_2=(\beta+2)d$.
For $0<t\le t_0$, take the data \eqref{eq3.66} with the parameters in \eqref{eq:osc-scales}.
By \eqref{eq3.67}, \eqref{eq3.65}, Cauchy--Schwarz,
and H\"older's inequality,
\[
 c_*t^{-d}\le\pair{u(t)}{\phi_K}\le\norm{u(t)}_2\norm{\phi_K}_2
 \le C\norm{u(t)}_2\le C\norm{u(t)}_{\beta+2}.
\]

If $0<\alpha<\alpha_c$, then $r_S=r_1$.
Fix $B(x_0,2\rho)\Subset\Om$ and let
$0<t\le\min\{t_1,\rho/2\}$.
By \eqref{eq:scalar-max}, the scalar solution $m$ of Lemma~\ref{lem:scalar-displacement}\textup{(ii)}
with $\lambda$ as in \eqref{eq1.1} satisfies
$|m(s_t)|\ge\delta t^{-r_S/(\beta+2)}$ for some $s_t\in[t,2t]$.
Let $u$ be the energy solution with zero initial displacement and
constant initial velocity $m'(0)$ from \eqref{eq:scalar-ivp}, admissible under either boundary
condition since $\mathcal X=V\times L^2(\Om)$.
Under \textup{(N)}, $u(s,x)=m(s)$ on $\Om$.
Under \textup{(D)}, since $s_t\le2t\le\rho$,
Lemma~\ref{lem:local-propagation} shows that $u(s_t,x)=m(s_t)$
for almost every $x\in B(x_0,\rho)$.
Since $2\rho-s_t\ge\rho$, integration over the fixed ball yields
\[
 \norm{u(s_t)}_{\beta+2}^{\beta+2}
 \ge\int_{B(x_0,\rho)}|u(s_t,x)|^{\beta+2}\dd x
 =|B(x_0,\rho)|\,|m(s_t)|^{\beta+2}.
\]
In either case, restarting $u$ at $s_t-t\ge0$ yields
\[
\begin{aligned}
 \sup_{(u_0,u_1)\in\mathcal X}\norm{u(t)}_{\beta+2}
 &\ge\norm{u(s_t)}_{\beta+2}\ge |B(x_0,\rho)|^{1/(\beta+2)}|m(s_t)|\\
 &\ge c_*|m(s_t)|\ge c_*t^{-r_S/(\beta+2)}.
\end{aligned}
\]
This proves \eqref{eq2.31}.
\end{proof}

\subsection{Short-time velocity bounds}\label{sec:short-velocity}
For $\alpha_c<\alpha<\beta$, the universal energy bound
only yields $\norm{u_t(t)}_2^2\le Ct^{-r_2}$, whereas the
dissipation identity provides the sharper order $t^{-r_V}$
for the time-averaged squared velocity.
To recover this order at a prescribed time, we first
establish a localized universal energy estimate, which
allows us to control time differences of the nonlinear
restoring force by local interpolation.
Weighted energy estimates then yield two bounds for
velocity increments. The integrated bound, with exponent
$k>1$, ensures the summability of differences between
successive dyadic averages, while the pointwise bound
controls the difference between the final average and
$u_t(t)$.

\begin{lemma}[Localized universal energy bound]\label{lem3.3}
Assume $\alpha_c<\alpha<\beta$ and either \textup{(D)} or \textup{(N)}.
Set $d=(\alpha+1)/(\beta-\alpha)$ and $\gamma=1/((\beta+2)d)$.
For $x_0\in\overline{\Om}$ and $0<\rho\le1$, let
\begin{equation}\label{eq3.75}
 \omega(x)=\exp\!\left(-\sqrt{1+|x-x_0|^2/\rho^2}\right),
 \quad
 \dd\mu(x)=\frac{\omega(x)\dd x}{\int_\Om\omega(y)\dd y}.
\end{equation}
Every energy solution of \eqref{eq1.1} satisfies
\begin{equation}\label{eq3.76}
 1+\norm{u_t(t)}_{L^2(\mu)}^2+\norm{\nabla u(t)}_{L^2(\mu)}^2
 +\norm{u(t)}_{L^{\beta+2}(\mu)}^{\beta+2}
 \le C\bigl(t^{-1/\gamma}+\rho^{-2(\beta+2)/\beta}\bigr),
 \quad t>0,
\end{equation}
where $C$ is independent of $x_0$, $\rho$, $t$, and the initial data.
\end{lemma}

\begin{proof}
We first prove \eqref{eq3.76} uniformly for the strong approximants
$u_n$ of Proposition~\ref{prop2.1}, omitting the index $n$.

\textit{Step 1. Weighted energy identities.}
Define $P_\lambda(a)=\frac{b}{\beta+2}|a|^{\beta+2}
-\frac{\lambda}{2}a^2+K$. Since $\beta>0$, we may fix $K>0$
large enough that
\begin{equation}\label{eq3.77}
 1+\frac{b}{2(\beta+2)}|a|^{\beta+2}
 \le P_\lambda(a)\le C(1+|a|^{\beta+2}),\quad a\in\R.
\end{equation}
With $U_\lambda$ and $C_\lambda$ as in the proof of Lemma~\ref{lem:scalar-displacement},
we have $P_\lambda(a)=U_\lambda(a)+K-C_\lambda$. By \eqref{241} and \eqref{eq:potential-young}, $K=1+C_\lambda$ suffices.
Define
\begin{equation}\label{eq:weighted-functionals}
\begin{aligned}
\mathcal R(t)&=\int_\Omega\left(\frac12|u_t|^2+\frac12|\nabla u|^2
                    +P_\lambda(u)\right)\dd\mu,\\
\mathcal C(t)&=\int_\Omega uu_t\dd\mu,\quad
 \mathcal V(t)=\norm{u_t(t)}_{L^p(\mu)}.
\end{aligned}
\end{equation}
Since $\mu(\Om)=1$, \eqref{eq3.77} implies $\mathcal R(t)\ge1$ and,
uniformly in $x_0$ and $\rho$,
\begin{equation}\label{eq3.78}
 \mathcal R(t)\sim 1+\norm{u_t(t)}_{L^2(\mu)}^2+\norm{\nabla u(t)}_{L^2(\mu)}^2
          +\norm{u(t)}_{L^{\beta+2}(\mu)}^{\beta+2}.
\end{equation}

Fix $T>0$. Since $u_t\in L^\infty(0,T;V)$ and multiplication by
$\omega$ preserves $V$, both $\omega u_t$ and $\omega u$ are
admissible tests. For fixed $x_0,\rho$, the density of $\mu$ is
bounded, so the product rule and the argument of \eqref{eq2.12}
show that $\mathcal R(\cdot),\mathcal C(\cdot)\in AC([0,T])$.
Testing \eqref{eq1.1} with $\omega u_t$ and $\omega u$, respectively,
and dividing by $\int_\Om\omega(x)\dd x$, we obtain for almost every $t>0$
\begin{align}
\mathcal R'(t)
&=\int_\Om
\bigl(u_t u_{tt}+\nabla u\cdot\nabla u_t+P_\lambda'(u)u_t\bigr)\dd\mu
\nonumber\\
&=-c\int_\Om |u_t|^p\dd\mu
 +\int_\Om\nabla u\cdot\bigl(\nabla u_t-\omega^{-1}\nabla(\omega u_t)\bigr)\dd\mu
 \nonumber\\
&=-c\mathcal V(t)^p
-\int_\Om u_t\,\nabla u\cdot\nabla\log\omega(x)\dd\mu,
\label{eq3.79}\\
\mathcal C'(t)
&=\int_\Om\bigl(|u_t|^2+u u_{tt}\bigr)\dd\mu
\nonumber\\
&=\int_\Om\bigl(|u_t|^2-|\nabla u|^2+\lambda u^2
-b|u|^{\beta+2}\bigr)\dd\mu
\nonumber\\
&\quad-c\int_\Om |u_t|^\alpha u_t u\dd\mu
-\int_\Om u\,\nabla u\cdot\nabla\log\omega(x)\dd\mu.
\label{eq3.80}
\end{align}
Here we used $\nabla\omega(x)=\omega(x)\nabla\log\omega(x)$.

\textit{Step 2. Estimates for the weighted identities.}
Estimates involving $\mathcal V(t)$ or time derivatives hold
for almost every $t>0$.
Since $\mu(\Om)=1$ and $2<p<\beta+2$,
\begin{equation}\label{eq3.81}
 \norm{u_t(t)}_{L^2(\mu)}\le\mathcal V(t),\quad
 \norm{u(t)}_{L^2(\mu)}\le\norm{u(t)}_{L^p(\mu)}
 \le\norm{u(t)}_{L^{\beta+2}(\mu)}.
\end{equation}
By Cauchy--Schwarz and \eqref{eq3.78},
\begin{equation}\label{eq3.82}
 |\mathcal C(t)|
 \le\norm{u(t)}_{L^2(\mu)}\norm{u_t(t)}_{L^2(\mu)}
 \le C\mathcal R(t)^{1/2+1/(\beta+2)}.
\end{equation}

By \eqref{eq3.75},
\begin{equation}\label{eq:weight-grad}
 \norm{\nabla\log\omega(\cdot)}_{L^\infty(\Om)}=\sup_{x\in\Om}\;\frac{|x-x_0|}{\rho\sqrt{\rho^2+|x-x_0|^2}}\le\rho^{-1}.
\end{equation}
Using \eqref{eq:weight-grad}
and Young's inequality in \eqref{eq3.79}, we obtain
\begin{equation}\label{eq3.83}
\begin{aligned}
 \mathcal R'(t)&\le-c\mathcal V(t)^p
 +\rho^{-1}\norm{u_t(t)}_{L^2(\mu)}\norm{\nabla u(t)}_{L^2(\mu)}\\
 &\le-c\mathcal V(t)^p+C\rho^{-1}\mathcal V(t)\mathcal R(t)^{1/2}\\
 &\le-c\mathcal V(t)^p+\frac c4\mathcal V(t)^p
 +C\bigl(\rho^{-1}\mathcal R(t)^{1/2}\bigr)^{p'}\\
 &\le-\frac{3c}{4}\mathcal V(t)^p+C\rho^{-p'}\mathcal R(t)^{p'/2}.
\end{aligned}
\end{equation}

By the definition of $\mathcal R(t)$ in \eqref{eq:weighted-functionals}, the first integral in
\eqref{eq3.80} equals
\[
 -2\mathcal R(t)+2\norm{u_t(t)}_{L^2(\mu)}^2+2K
 -\frac{b\beta}{\beta+2}\norm{u(t)}_{L^{\beta+2}(\mu)}^{\beta+2}.
\]
For the damping term, $(\alpha+1)p'=p$, so
\[
 \norm{|u_t(t)|^\alpha u_t(t)}_{L^{p'}(\mu)}
 =\left(\int_\Om |u_t(t)|^p\dd\mu\right)^{1/p'}
 =\mathcal V(t)^{p-1}.
\]
Applying H\"older's inequality and Cauchy--Schwarz to the remaining
integrals, respectively, and using \eqref{eq3.78}, \eqref{eq3.81}, and \eqref{eq:weight-grad},
we obtain
\begin{equation}\label{eq3.84}
\begin{aligned}
 \mathcal C'(t)
 &\le -2\mathcal R(t)+2K+2\norm{u_t(t)}_{L^2(\mu)}^2
       +c\mathcal V(t)^{p-1}\norm{u(t)}_{L^p(\mu)}\\
 &\quad+\rho^{-1}\norm{u(t)}_{L^2(\mu)}\norm{\nabla u(t)}_{L^2(\mu)}\\
 &\le -2\mathcal R(t)+2K+2\mathcal V(t)^2
 +C\mathcal V(t)^{p-1}\mathcal R(t)^{1/(\beta+2)}\\
 &\quad+C\rho^{-1}\mathcal R(t)^{1/2+1/(\beta+2)}.
\end{aligned}
\end{equation}

\textit{Step 3. Modified energy and absorption of the velocity terms.}
Following \cite[Section~3.1]{GGH2020}, set
\begin{equation}\label{eq:weighted-lyapunov}
 \Phi(t)=\mathcal R(t)+\varepsilon \mathcal R(t)^\gamma\mathcal C(t)
\end{equation}
for $\varepsilon>0$.
Since $\gamma=(\beta-\alpha)/((p-1)(\beta+2))$ and $\alpha>\alpha_c$,
\begin{equation}\label{eq3.85}
 \gamma<\frac12-\frac1{\beta+2}=\frac{\alpha_c}{2}<\frac{p-2}{2},
 \quad p\left(\gamma+\frac1{\beta+2}\right)=\frac{p(\beta+1)}{(p-1)(\beta+2)}=1+\gamma.
\end{equation}
Indeed,
\[
 \frac{\alpha_c}{2}-\gamma
 =\frac{\beta(\alpha+1)-2(\beta-\alpha)}{2(\alpha+1)(\beta+2)}
 =\frac{\alpha-\alpha_c}{2(\alpha+1)}>0.
\]
It follows from \eqref{eq3.82} and $\mathcal R(t)\ge1$ that
\[
 \mathcal R(t)^{\gamma-1}|\mathcal C(t)|
\le C\mathcal R(t)^{\gamma-1+1/2+1/(\beta+2)}
\le C\mathcal R(t)^{\gamma-\alpha_c/2}\le C.
\]
Hence, for all sufficiently small $\varepsilon>0$,
\begin{equation}\label{eq3.86}
 \frac12 \mathcal R(t)\le\Phi(t)\le\frac32 \mathcal R(t),\quad
 \frac12\le1+\varepsilon\gamma \mathcal R(t)^{\gamma-1}\mathcal C(t)\le\frac32.
\end{equation}
The exponent needed below satisfies
\[
 1+\gamma-\frac{\gamma p}{p-2}
 =\frac{p-2-2\gamma}{p-2}>0.
\]

Since $\gamma p/(p-2)\le1+\gamma$, Young's inequality with
conjugate pairs $(p/(p-2),p/2)$ and $(p,p')$, together with
\eqref{eq3.85} and $\mathcal R(t)\ge1$, yields
\begin{equation}\label{eq:weighted-young}
\begin{aligned}
 &2\mathcal R(t)^\gamma\mathcal V(t)^2
 +C\mathcal R(t)^{\gamma+1/(\beta+2)}\mathcal V(t)^{p-1}\\
 &\quad\le \frac12 \mathcal R(t)^{\gamma p/(p-2)}
 +\frac12 \mathcal R(t)^{p(\gamma+1/(\beta+2))}+C\mathcal V(t)^p\\
 &\quad\le \mathcal R(t)^{1+\gamma}+C\mathcal V(t)^p.
\end{aligned}
\end{equation}
By Step~1, $\Phi(\cdot)$ is locally absolutely continuous.
Differentiating \eqref{eq:weighted-lyapunov} and using \eqref{eq:weighted-young}, \eqref{eq3.83}, \eqref{eq3.84},
and \eqref{eq3.86}, we obtain almost everywhere
\begin{equation}\label{eq3.87}
\begin{aligned}
 \Phi'(t)&=(1+\varepsilon\gamma \mathcal R(t)^{\gamma-1}\mathcal C(t))\mathcal R'(t)
       +\varepsilon \mathcal R(t)^\gamma\mathcal C'(t)\\
 &\le-\frac12\cdot\frac{3c}{4}\mathcal V(t)^p
 +\frac32 C\rho^{-p'}\mathcal R(t)^{p'/2}
 +\varepsilon\mathcal R(t)^\gamma\mathcal C'(t)\\
 &\le-\frac{3c}{8}\mathcal V(t)^p+C\rho^{-p'}\mathcal R(t)^{p'/2}
       -2\varepsilon \mathcal R(t)^{1+\gamma}+2K\varepsilon \mathcal R(t)^\gamma\\
 &\quad+\varepsilon\bigl[\mathcal R(t)^{1+\gamma}+C\mathcal V(t)^p\bigr]
       +C\varepsilon\rho^{-1}\mathcal R(t)^{\gamma+1/2+1/(\beta+2)}\\
 &\le-\bigl(\frac{3c}{8}-C\varepsilon\bigr)\mathcal V(t)^p
       -\varepsilon \mathcal R(t)^{1+\gamma}+C\varepsilon \mathcal R(t)^\gamma\\
 &\quad+C\rho^{-p'}\mathcal R(t)^{p'/2}
       +C\varepsilon\rho^{-1}\mathcal R(t)^{\gamma+1/2+1/(\beta+2)}.
\end{aligned}
\end{equation}
Fix $0<\varepsilon\le1$ small enough that \eqref{eq3.86} holds
and $C\varepsilon\le3c/8$ in \eqref{eq3.87}. Then
\begin{equation}\label{eq3.88}
 \Phi'(t)\le-c_*\mathcal R(t)^{1+\gamma}+C\mathcal R(t)^\gamma+C\rho^{-p'}\mathcal R(t)^{p'/2}
       +C\rho^{-1}\mathcal R(t)^{\gamma+1/2+1/(\beta+2)}.
\end{equation}

\textit{Step 4. Energy threshold and uniform bound.}
By \eqref{eq3.85},
\begin{equation}\label{eq3.89}
 1+\gamma-\frac{p'}2
 =\frac{p(\beta+1)}{(p-1)(\beta+2)}-\frac{p'}2
 =p'\left(\frac12-\frac1{\beta+2}\right)
 =\frac{p'\alpha_c}{2}.
\end{equation}
Dividing \eqref{eq3.88} by $\mathcal R(t)^{1+\gamma}$ and using
\eqref{eq3.89}, we obtain
\begin{equation}\label{eq3.90}
\begin{aligned}
 \frac{\Phi'(t)}{\mathcal R(t)^{1+\gamma}}
 &\le -c_*+C\left[\mathcal R(t)^{-1}+\rho^{-p'}\mathcal R(t)^{p'/2-1-\gamma}
                   +\rho^{-1}\mathcal R(t)^{-1/2+1/(\beta+2)}\right]\\
 &= -c_*+
 C\left[\mathcal R(t)^{-1}+\bigl(\rho^{-1}\mathcal R(t)^{-\alpha_c/2}\bigr)^{p'}
             +\rho^{-1}\mathcal R(t)^{-\alpha_c/2}\right].
\end{aligned}
\end{equation}
Whenever $\Phi(t)>A\rho^{-2/\alpha_c}$, \eqref{eq3.86} and $\rho\le1$ imply
\[
 \mathcal R(t)^{-1}\le 3/(2\Phi(t))\le 3\rho^{2/\alpha_c}/(2A)\le 3/(2A),\quad
\rho^{-1}\mathcal R(t)^{-\alpha_c/2}\le(3/(2A))^{\alpha_c/2}.
\]
Choosing $A$ sufficiently large, we deduce from
\eqref{eq3.90} that
\[
 \frac{\Phi'(t)}{\mathcal R(t)^{1+\gamma}}
 \le -c_*+C\left[
 \frac{3}{2A}
 +\left(\frac{3}{2A}\right)^{p'\alpha_c/2}
 +\left(\frac{3}{2A}\right)^{\alpha_c/2}
 \right]
 \le -\frac{c_*}{2}.
\]
By \eqref{eq3.86}, $\mathcal R(t)\ge (2/3)\Phi(t)$.
Denoting the smaller constant $\frac{c_*}{2}(2/3)^{1+\gamma}$
again by $c_*$, we obtain
\begin{equation}\label{eq3.91}
 \Phi'(t)\le-c_*\Phi(t)^{1+\gamma}
 \quad\text{a.e. on }\{t\colon\,\Phi(t)>A\rho^{-2/\alpha_c}\}.
\end{equation}

By absolute continuity and the chain rule,
$(\Phi(t)-A\rho^{-2/\alpha_c})_+$ is nonincreasing.
In fact, almost everywhere,
\[
 \frac{\dd}{\dd t}\bigl(\Phi(t)-A\rho^{-2/\alpha_c}\bigr)_+
 =\mathbf 1_{\{\Phi(t)>A\rho^{-2/\alpha_c}\}}\Phi'(t)\le0.
\]
If $\Phi(t)>A\rho^{-2/\alpha_c}$, then $\Phi(s)\ge\Phi(t)$
for $0\le s\le t$. It follows from \eqref{eq3.91} that
\[
 \Phi(t)^{-\gamma}
=\Phi(0)^{-\gamma}
-\gamma\int_0^t\Phi(s)^{-\gamma-1}\Phi'(s)\dd s
\ge\Phi(0)^{-\gamma}+\gamma c_*t.
\]
Therefore, for every $t>0$,
\[
 \Phi(t)\le\max\{A\rho^{-2/\alpha_c},(\gamma c_*t)^{-1/\gamma}\}
 \leq A\rho^{-2/\alpha_c}
+(\gamma c_*)^{-1/\gamma}t^{-1/\gamma}
\leq C\left(
t^{-1/\gamma}+\rho^{-2/\alpha_c}
\right).
\]
Since $2/\alpha_c=2(\beta+2)/\beta$, \eqref{eq3.78} and \eqref{eq3.86}
imply \eqref{eq3.76} uniformly for the strong approximants.

Finally, fix $x_0,\rho$ and $t>0$. Since the density of $\mu$ is
bounded for this fixed weight and $V\hookrightarrow L^{\beta+2}(\Om)$,
the convergence in $\mathcal X$ given by \eqref{eq:strong-convergence} in Proposition~\ref{prop2.1}
allows passage to the limit in \eqref{eq3.76} with the same constant.
\end{proof}

\begin{lemma}[Weighted time differences]\label{lem3.4}
Assume $\alpha_c<\alpha<\beta$ and either \textup{(D)} or \textup{(N)}.
There exist $t_0,C>0$ and $k\in(1,2)$ such that the velocity
$v=u_t$ of every energy solution of \eqref{eq1.1} satisfies
\begin{equation}\label{eq3.92}
 \norm{v(t)-v(t-h)}_2^2
 \le C\bigl[t^{-r_V}+t^{-r_2}(h/\tau)^k\bigr],
\end{equation}
\begin{equation}\label{eq3.93}
 \int_{t-\tau/2}^{t-h}\norm{v(s+h)-v(s)}_2^p\dd s
 \le C\bigl[t^{-r_V}+t^{-r_2}(h/\tau)^k\bigr]
\end{equation}
for $0<t\le t_0$, $\tau=t/8$, and $0<h\le\tau/8$.
\end{lemma}

\begin{proof}
\textit{Step 1. Time differences and preliminary bounds.}
Fix $0<t\le t_0$ with $t_0$ sufficiently small and set $\tau=t/8$.
Since $r_S=r_2$ and $t-\tau=7t/8$, \eqref{eq2.15} and
\eqref{eq2.30} give
\begin{equation}\label{eq3.94}
\begin{aligned}
 \sup_{s\in[t-\tau,t]}E(s)
 +\int_{t-\tau}^t\norm{v(s)}_p^p\dd s
 &=E(t-\tau)+\frac{E(t-\tau)-E(t)}{c}\\
 &\le CE(t-\tau)\le C(7t/8)^{-r_2}\le Ct^{-r_2}.
\end{aligned}
\end{equation}

Fix $0<h\le\tau/8$, set $I_h=[t-\tau,t-h]$, and write
\begin{equation}\label{eq:difference-definitions}
\begin{aligned}
 z(s)&=u(s+h)-u(s), & z_t(s)&=v(s+h)-v(s),\\
 F_h(s)&=f(u(s+h))-f(u(s)), & G_h(s)&=g(v(s+h))-g(v(s)).
\end{aligned}
\end{equation}
Taking time differences in \eqref{eq1.1} yields
$z_{tt}(s)+\mathcal B z(s)=-F_h(s)-G_h(s)$ in $\mathcal D'(I_h^\circ;\mathcal W')$.
By \eqref{eq2.14}, for every $s\in I_h$,
\begin{equation}\label{eq:time-difference}
 z(s)=\int_s^{s+h}v(\sigma)\dd\sigma=\int_0^h v(s+\xi)\dd\xi
 \quad\text{in }L^2(\Om).
\end{equation}
The integral also belongs to $L^p(\Om)$ by \eqref{eq3.94}.
Since $I_h+\xi\subset[t-\tau,t]$ for $0\le\xi\le h$,
Minkowski's inequality, the triangle inequality, and
\eqref{eq3.94} lead to
\begin{equation}\label{eq3.95}
\begin{aligned}
 \norm{z}_{L^p(I_h\times\Om)}
 &\le \int_0^h\left(\int_{I_h+\xi}\norm{v(s)}_p^p\dd s\right)^{1/p}\dd\xi\\
 &\le h\left(\int_{t-\tau}^t\norm{v(s)}_p^p\dd s\right)^{1/p}\le Ch t^{-r_2/p},\\
 \norm{z_t}_{L^p(I_h\times\Om)}
 &\le \left(\int_{I_h+h}\norm{v(s)}_p^p\dd s\right)^{1/p}+\left(\int_{I_h}\norm{v(s)}_p^p\dd s\right)^{1/p}\\
 &\le 2\left(\int_{t-\tau}^t\norm{v(s)}_p^p\dd s\right)^{1/p}\le Ct^{-r_2/p}.
\end{aligned}
\end{equation}

Since $p>2$, $r_V=2(r_2+1)/p$, and $\tau=t/8$,
H\"older's inequality and \eqref{eq3.94} yield
\begin{equation}\label{eq:local-velocity}
\begin{aligned}
 \int_{t-\tau}^t\norm{v(s)}_2^2\dd s
 &\le(\tau|\Om|)^{1-2/p}\left(\int_{t-\tau}^t\norm{v(s)}_p^p\dd s\right)^{2/p}\\
 &\le C\tau^{1-2/p}t^{-2r_2/p}=C8^{2/p}\tau t^{-2(r_2+1)/p}\le C\tau t^{-r_V}.
\end{aligned}
\end{equation}
The same translation argument in $L^2$ yields
\begin{equation}\label{eq3.96}
\begin{aligned}
 \norm{z}_{L^2(I_h\times\Om)}
 &\le h\left(\int_{t-\tau}^t\norm{v(s)}_2^2\dd s\right)^{1/2}\le Ch(\tau t^{-r_V})^{1/2},\\
 \norm{z_t}_{L^2(I_h\times\Om)}
 &\le 2\left(\int_{t-\tau}^t\norm{v(s)}_2^2\dd s\right)^{1/2}\le C(\tau t^{-r_V})^{1/2}.
\end{aligned}
\end{equation}
Finally, by \eqref{eq:time-difference}, \eqref{eq:local-velocity}, and Cauchy--Schwarz, for every $s\in I_h$,
\begin{equation}\label{eq3.97}
\begin{aligned}
 \norm{z(s)}_2^2
 &\le \left(\int_s^{s+h}\norm{v(\sigma)}_2\dd\sigma\right)^2
 \le h\int_s^{s+h}\norm{v(\sigma)}_2^2\dd\sigma\\
 &\le h\int_{t-\tau}^t\norm{v(\sigma)}_2^2\dd\sigma
 \le Ch\tau t^{-r_V}\le C\tau^2t^{-r_V}.
\end{aligned}
\end{equation}

\textit{Step 2. Difference energy and the time cutoff.}
Define
\begin{equation}\label{eq:difference-energy}
\begin{aligned}
 \mathcal Q(s)&=\frac12\bigl(\norm{z_t(s)}_2^2+a_{\mathcal B}(z(s),z(s))
                       +\norm{z(s)}_2^2\bigr),\\
 \mathcal K(s)&=\pair{z(s)}{z_t(s)},\quad
 \mathcal Z_h(s)=\int_\Om G_h(s,x)z_t(s,x)\dd x.
\end{aligned}
\end{equation}
By \eqref{eq2.8} and \eqref{eq3.6},
\begin{equation}\label{eq:Q-control}
 \norm{z(s)}_{H^1}^2+\norm{z_t(s)}_2^2\le C\mathcal Q(s)\quad
      \text{on }I_h,
\end{equation}
\begin{equation}\label{eq:Z-control}
 \mathcal Z_h(s)\ge c\,2^{2-p}\int_\Om |v(s+h,x)-v(s,x)|^p\dd x
 \ge c_*\norm{z_t(s)}_p^p\quad
 \text{a.e. on }I_h.
\end{equation}
By \eqref{eq2.14} and \eqref{eq3.95}, $z$ has the regularity
required in Proposition~\ref{prop2.2}. Moreover,
$F_h\in C(I_h;L^2(\Om))$ and $G_h\in L^{p'}(I_h\times\Om)$
by \eqref{eq2.11} and \eqref{eq3.94}, respectively.
Thus $\mathcal Q(\cdot),\mathcal K(\cdot)\in AC(I_h)$, and \eqref{eq2.17} implies
\begin{equation}\label{eq3.98}
\begin{aligned}
 \mathcal Q'(s)+\mathcal Z_h(s)
 &=-\pair{F_h(s)}{z_t(s)}-\int_\Om G_h(s,x)z_t(s,x)\dd x\\
 &\quad+\pair{z(s)}{z_t(s)}+\mathcal Z_h(s)\\
 &=-\pair{F_h(s)}{z_t(s)}+\mathcal K(s)
 \quad\text{a.e. on }I_h.
\end{aligned}
\end{equation}
By the cross-term identity, for a.e. $s\in I_h$,
\[
 a_{\mathcal B}(z(s),z(s))
 =\norm{z_t(s)}_2^2-\mathcal K'(s)-\pair{F_h(s)}{z(s)}
 -\int_\Om G_h(s,x)z(s,x)\dd x.
\]
Since $\pair{F_h(s)}{z(s)}\ge0$ by monotonicity of $f$,
\eqref{eq2.18} and the definition of $\mathcal Q(s)$ in \eqref{eq:difference-energy} yield
\begin{equation}\label{eq3.99}
\begin{aligned}
 \mathcal Q(s)
 &=\norm{z_t(s)}_2^2+\frac12\norm{z(s)}_2^2-\frac12\mathcal K'(s)\\
 &\quad-\frac12\pair{F_h(s)}{z(s)}-\frac12\int_\Om G_h(s,x)z(s,x)\dd x\\
 &\le \norm{z_t(s)}_2^2+\frac12\norm{z(s)}_2^2\\
 &\quad-\frac12\mathcal K'(s)-\frac12\int_\Om G_h(s,x)z(s,x)\dd x
 \quad\text{a.e. on }I_h.
\end{aligned}
\end{equation}

Set $a=t-\tau$ and $\eta(s)=\chi_0\big((s-a)/\tau\big)^2$, where
$\chi_0\in C^\infty(\mathbb R)$ is nondecreasing, with
$\chi_0(r)=0$ for $r\le 1/4$ and $\chi_0(r)=1$ for $r\ge 1/2$.
Then $\eta(s)=0$ near $a$ and $\eta(s)=1$ for $s\in[t-\tau/2,t-h]$.
Moreover, $\eta$ satisfies
\begin{equation}\label{eq:cutoff}
\begin{aligned}
 0\le\eta'(s)
 &=\frac2\tau\chi_0\bigl((s-a)/\tau\bigr)\chi_0'\bigl((s-a)/\tau\bigr)
 \le C\tau^{-1}\sqrt{\eta(s)},\\
 |\eta''(s)|
 &=\frac2{\tau^2}\left|\chi_0'\bigl((s-a)/\tau\bigr)^2+\chi_0\bigl((s-a)/\tau\bigr)\chi_0''\bigl((s-a)/\tau\bigr)\right|
 \le C\tau^{-2}.
\end{aligned}
\end{equation}
Since $\eta'(a)=0$,
\[
 -\int_a^\sigma\eta'(s)\mathcal K'(s)\dd s
 =-\eta'(\sigma)\mathcal K(\sigma)
   +\int_a^\sigma\eta''(s)\mathcal K(s)\dd s.
\]
Multiplying \eqref{eq3.99} by $\eta'(s)$ and integrating by parts
gives, for every $\sigma\in I_h$,
\begin{equation}\label{eq3.100}
\begin{aligned}
 &\int_a^\sigma\eta'(s)\mathcal Q(s)\dd s\\
 &\quad\le \int_a^\sigma\eta'(s)
   \bigl(\norm{z_t(s)}_2^2+\frac12\norm{z(s)}_2^2\bigr)\dd s
   +\frac12\int_a^\sigma\eta''(s)\mathcal K(s)\dd s\\
 &\qquad-\frac12\eta'(\sigma)\mathcal K(\sigma)
   -\frac12\int_a^\sigma\int_\Om\eta'(s)G_h(s,x)z(s,x)\dd x\dd s.
\end{aligned}
\end{equation}

By \eqref{eq3.96}, \eqref{eq:cutoff}, Cauchy--Schwarz, and $h\le\tau\le1$,
\begin{align}
\int_a^\sigma\eta'(s)
  \bigl(\norm{z_t(s)}_2^2+\frac12\norm{z(s)}_2^2\bigr)\dd s
&\le C\tau^{-1}\bigl(\norm{z_t}_{L^2(I_h\times\Om)}^2+\norm{z}_{L^2(I_h\times\Om)}^2\bigr)
\nonumber\\
&\le C\tau^{-1}(1+h^2)\tau t^{-r_V}\le Ct^{-r_V},
\label{eq3.101}\\
\left|\int_a^\sigma\eta''(s)\mathcal K(s)\dd s\right|
&\le C\tau^{-2}\norm{z}_{L^2(I_h\times\Om)}\norm{z_t}_{L^2(I_h\times\Om)}
\nonumber\\
&\le C(h/\tau)t^{-r_V}\le Ct^{-r_V}.
\label{eq3.102}
\end{align}
By \eqref{eq3.97}, \eqref{eq:Q-control}, and Young's inequality,
\begin{equation}\label{eq3.103}
\begin{aligned}
 |\eta'(\sigma)\mathcal K(\sigma)|
 &\le C\tau^{-1}\sqrt{\eta(\sigma)}\norm{z(\sigma)}_2\norm{z_t(\sigma)}_2\\
 &\le C\tau^{-1}(h\tau)^{1/2}
       \sqrt{\eta(\sigma)\mathcal Q(\sigma)}\,t^{-r_V/2}\\
 &=C(h/\tau)^{1/2}
       \sqrt{\eta(\sigma)\mathcal Q(\sigma)}\,t^{-r_V/2}\\
 &\le C\sqrt{\eta(\sigma)\mathcal Q(\sigma)}\,t^{-r_V/2}
 \le \frac12\eta(\sigma)\mathcal Q(\sigma)+Ct^{-r_V}.
\end{aligned}
\end{equation}
By the mean value theorem and the monotonicity of $g$,
which implies $|G_h(s,x)||z_t(s,x)|=G_h(s,x)z_t(s,x)$,
\begin{equation}\label{eq3.104}
\begin{aligned}
 |G_h(s,x)|^2
 &=|G_h(s,x)|\,|g(v(s+h,x))-g(v(s,x))|\\
 &\le c(\alpha+1)\bigl(|v(s+h,x)|+|v(s,x)|\bigr)^\alpha
       |G_h(s,x)|\,|z_t(s,x)|\\
 &\le C\bigl(|v(s+h,x)|+|v(s,x)|\bigr)^\alpha G_h(s,x)z_t(s,x)
 \quad\text{a.e. on }I_h\times\Om.
\end{aligned}
\end{equation}
The bound on $\eta'(s)$ in \eqref{eq:cutoff}, \eqref{eq3.104}, and Young's inequality yield
\[
\begin{aligned}
 &|\eta'(s)G_h(s,x)z(s,x)|\\
 &\quad\le C\tau^{-1}\sqrt{\eta(s)G_h(s,x)z_t(s,x)}\bigl(|v(s+h,x)|+|v(s,x)|\bigr)^{\alpha/2}|z(s,x)|\\
 &\quad\le\frac12\eta(s) G_h(s,x)z_t(s,x)
  +C\tau^{-2}\bigl(|v(s+h,x)|+|v(s,x)|\bigr)^\alpha|z(s,x)|^2.
\end{aligned}
\]
Since $\alpha+2=p$, integration and H\"older's inequality
with \eqref{eq3.94} and \eqref{eq3.95} imply
\begin{equation}\label{eq3.105}
\begin{aligned}
 &\int_a^\sigma\int_\Om|\eta'(s)G_h(s,x)z(s,x)|\dd x\dd s\\
 &\quad\le \frac12\int_a^\sigma\eta(s)\mathcal Z_h(s)\dd s\\
 &\qquad+C\tau^{-2}\left(\int_a^\sigma\int_\Om (|v(s+h,x)|+|v(s,x)|)^p\dd x\dd s\right)^{\alpha/p}\norm{z}_{L^p(I_h\times\Om)}^2\\
 &\quad\le \frac12\int_a^\sigma\eta(s)\mathcal Z_h(s)\dd s
    +C\tau^{-2}t^{-\alpha r_2/p}(ht^{-r_2/p})^2\\
 &\quad=\frac12\int_a^\sigma\eta(s)\mathcal Z_h(s)\dd s
    +Ct^{-r_2}(h/\tau)^2.
\end{aligned}
\end{equation}
Substituting \eqref{eq3.101}, \eqref{eq3.102}, \eqref{eq3.103}, and \eqref{eq3.105} into \eqref{eq3.100}, we obtain
for every $\sigma\in I_h$
\begin{equation}\label{eq3.106}
 \int_a^\sigma\eta'(s)\mathcal Q(s)\dd s
 \le\frac14\eta(\sigma)\mathcal Q(\sigma)
   +\frac14\int_a^\sigma\eta(s)\mathcal Z_h(s)\dd s+C\bigl[t^{-r_V}+t^{-r_2}(h/\tau)^2\bigr].
\end{equation}

\textit{Step 3. Local interpolation for the restoring-force difference.}
Set $d=r_2/(\beta+2)$ and choose $\rho=t^{\beta d/2}$
to balance the two terms in \eqref{eq3.76}. Then
\begin{equation}\label{eq:local-scale}
 \rho^{-2(\beta+2)/\beta}
 =t^{-(\beta+2)d}=t^{-r_2},
 \quad
 \rho t^{-r_2/2}
 =t^{\beta d/2-(\beta+2)d/2}=t^{-d}.
\end{equation}

Let $\{x_i\}$ be a maximal $\rho$-separated subset of $\overline{\Om}$.
For $t_0$ sufficiently small, choose patches satisfying
\begin{equation}\label{eq:patches}
 \Om\cap B(x_i,\rho)\subseteq D_i\subseteq\Om\cap B(x_i,C\rho).
\end{equation}
Take $D_i=B(x_i,\rho)$ if $\operatorname{dist}(x_i,\partial\Om)\ge2\rho$.
Otherwise, in a boundary chart centered at a nearest boundary point,
take the inverse image of a half-cube of side $A\rho$ with its flat
face centered at the origin. Smoothness and compactness of $\partial\Om$
allow a fixed $A$ and uniform bi-Lipschitz bounds after rescaling.
By maximality the patches cover $\Om$, and disjointness of the balls
$B(x_i,\rho/2)$ ensures bounded overlap and $\sum_i\rho^N\le C$.

For $1\le q<\infty$, write
$\norm{w}_{q,i}=\rho^{-N/q}\norm{w}_{L^q(D_i)}$.
By the uniform bi-Lipschitz bounds on the rescaled
patches and the bounded overlap of the covering,
\begin{equation}\label{eq:local-norms}
 \rho^{-N}|D_i|\sim1,\quad
 \sum_i\rho^N\norm{w}_{q,i}^q
 =\sum_i\int_{D_i}|w(x)|^q\dd x
 =\int_\Om\sum_i\mathbf 1_{D_i}(x)|w(x)|^q\dd x
 \sim\norm{w}_q^q.
\end{equation}
With $x_0=x_i$ in \eqref{eq3.75}, \eqref{eq:patches} implies
$\omega(x)\ge c_*$ on $D_i$ and scaling yields
\[
 \int_\Om\omega(x)\dd x
 =\rho^N\int_{(\Om-x_i)/\rho}
 e^{-\sqrt{1+|y|^2}}\dd y
 \le\rho^N\int_{\R^N}
 e^{-\sqrt{1+|y|^2}}\dd y
 \le C\rho^N.
\]
Thus,
$\frac{\mathrm d\mu}{\mathrm{d}x}(x) =\frac{\omega(x)}{\int_\Om\omega(y)\dd y} \ge c_*\rho^{-N},~x\in D_i,$
which implies
\[
 \norm{w}_{q,i}^q
 =\rho^{-N}\int_{D_i}|w(x)|^q\dd x
 \le C\int_{D_i}|w(x)|^q\dd\mu(x)
 \le C\norm{w}_{L^q(\mu)}^q.
\]
Since $1/\gamma=r_2$ in Lemma~\ref{lem3.3} and $s\sim t$
on $[t-\tau,t]$, \eqref{eq3.76} and \eqref{eq:local-scale} yield
\begin{equation}\label{eq3.107}
\begin{aligned}
 &\norm{u(s)}_{\beta+2,i}+\rho\norm{\nabla u(s)}_{2,i}\\
 &\quad\le C\left(\norm{u(s)}_{L^{\beta+2}(\mu)}+\rho\norm{\nabla u(s)}_{L^2(\mu)}\right)\\
 &\quad\le C\left(t^{-r_2/(\beta+2)}+\rho t^{-r_2/2}\right)\le Ct^{-d},\quad t-\tau\le s\le t.
\end{aligned}
\end{equation}
For $q=2\beta+2$, \eqref{eq1.4} and the Sobolev inequality
on the rescaled patches give, uniformly in $i$ and $\rho$,
\begin{equation}\label{eq:local-sobolev}
 \norm{w}_{q,i}\le C\bigl(\norm{w}_{2,i}
              +\rho\norm{\nabla w}_{2,i}\bigr),
 \quad w\in H^1(D_i).
\end{equation}
Indeed, the change of variables $x=x_i+\rho y$ gives
\[
\begin{aligned}
 \norm{w(x_i+\rho\,\cdot)}_{L^q((D_i-x_i)/\rho)}
 &=\norm{w}_{q,i},\\
 \norm{\nabla_y[w(x_i+\rho y)]}_{L^2((D_i-x_i)/\rho)}
 &=\rho\norm{\nabla w}_{2,i}.
\end{aligned}
\]
For the rescaled measure on $D_i$,
\[
 \norm{u(s)}_{2,i}
 \le\bigl(\rho^{-N}|D_i|\bigr)^{1/2-1/(\beta+2)}
      \norm{u(s)}_{\beta+2,i}
 \le C\norm{u(s)}_{\beta+2,i}.
\]
H\"older's inequality, \eqref{eq3.107}, and \eqref{eq:local-sobolev} then imply
\begin{equation}\label{eq3.108}
 \norm{u(s)}_{q,i}\le C\bigl(\norm{u(s)}_{\beta+2,i}+\rho\norm{\nabla u(s)}_{2,i}\bigr)\le Ct^{-d},\quad t-\tau\le s\le t.
\end{equation}

Fix $\alpha/p<\theta_0<\min\{1,\alpha/2\}$.
Since $q=2\beta+2$ and $2<p<q$, we have
\begin{equation}\label{eq3.109}
 \frac{\beta}{q}+\frac{\theta_0}{p}
 +\frac{1-\theta_0}{q}
 =\frac12+\theta_0\left(\frac1p-\frac1q\right)
 <\frac12+\frac{\theta_0}{p}
 <\frac12+\frac{\alpha}{2p}
 =\frac1{p'}.
\end{equation}
For $s\in I_h$, write
$|z(s,x)|=|z(s,x)|^{\theta_0}|z(s,x)|^{1-\theta_0}$.
Since $\rho^{-N}|D_i|\sim1$ by \eqref{eq:local-norms}, H\"older's inequality
with respect to $\rho^{-N}\dd x$ on $D_i$,
\eqref{eq2.10}, and \eqref{eq3.109}, together with
\eqref{eq3.108} at $s$ and $s+h$ and the rescaled
Sobolev inequality \eqref{eq:local-sobolev}, yield
\[
\begin{aligned}
 \norm{F_h(s)}_{p',i}
 &\le C\bigl(\norm{u(s+h)}_{q,i}^\beta+\norm{u(s)}_{q,i}^\beta\bigr)
   \norm{z(s)}_{p,i}^{\theta_0}\norm{z(s)}_{q,i}^{1-\theta_0}\\
 &\qquad\times\bigl(\rho^{-N}|D_i|\bigr)^{
  1/p'-\beta/q-\theta_0/p-(1-\theta_0)/q}\\
 &\le C\bigl(\norm{u(s+h)}_{q,i}^\beta
             +\norm{u(s)}_{q,i}^\beta\bigr)
       \norm{z(s)}_{p,i}^{\theta_0}
       \norm{z(s)}_{q,i}^{1-\theta_0}\\
 &\le Ct^{-\beta d}
       \norm{z(s)}_{p,i}^{\theta_0}
       \norm{z(s)}_{q,i}^{1-\theta_0}\\
 &\le Ct^{-\beta d}\norm{z(s)}_{p,i}^{\theta_0}
       \bigl(\norm{z(s)}_{2,i}
       +\rho\norm{\nabla z(s)}_{2,i}\bigr)^{1-\theta_0}.
\end{aligned}
\]
Since
\[
 \frac1{p'}-\frac{\theta_0}{p}-\frac{1-\theta_0}{2}
 =\frac{\alpha(1+\theta_0)}{2p}>0\Longrightarrow
\frac{\theta_0p'}{p}
+\frac{(1-\theta_0)p'}{2}
+\frac{\alpha(1+\theta_0)p'}{2p}
=1,
\]
H\"older's inequality with weights $\rho^N$,
the triangle inequality, the norm equivalence in \eqref{eq:local-norms}, and
$\sum_i\rho^N\le C$ imply
\[
\begin{aligned}
 \norm{F_h(s)}_{p'}
 &\le C\left(\sum_i\rho^N
       \norm{F_h(s)}_{p',i}^{p'}\right)^{1/p'}\\
 &\le Ct^{-\beta d}
 \biggl(\sum_i\rho^N
 \norm{z(s)}_{p,i}^{\theta_0p'}
 \bigl(\norm{z(s)}_{2,i}
 +\rho\norm{\nabla z(s)}_{2,i}\bigr)^{(1-\theta_0)p'}
 \biggr)^{1/p'}\\
 &\le Ct^{-\beta d}
 \left(\sum_i\rho^N\norm{z(s)}_{p,i}^p\right)^{\theta_0/p}
 \left(\sum_i\rho^N\right)^{\alpha(1+\theta_0)/(2p)}\\
 &\quad\times
 \left(\sum_i\rho^N
 \bigl(\norm{z(s)}_{2,i}
 +\rho\norm{\nabla z(s)}_{2,i}\bigr)^2
 \right)^{(1-\theta_0)/2}\\
 &\le Ct^{-\beta d}\norm{z(s)}_p^{\theta_0}
 \biggl[\left(\sum_i\rho^N\norm{z(s)}_{2,i}^2\right)^{1/2}
 +\rho\left(\sum_i\rho^N\norm{\nabla z(s)}_{2,i}^2\right)^{1/2}
 \biggr]^{1-\theta_0}\\
 &\le Ct^{-\beta d}\norm{z(s)}_p^{\theta_0}
 \bigl(\norm{z(s)}_2
 +\rho\norm{\nabla z(s)}_2\bigr)^{1-\theta_0}.
\end{aligned}
\]
Using $\norm{z(s)}_2\le C\norm{z(s)}_p$,
$\norm{\nabla z(s)}_2\le C\mathcal Q(s)^{1/2}$ by \eqref{eq:Q-control},
and $\rho=t^{\beta d/2}$, we obtain
\begin{equation}\label{eq3.110}
\begin{aligned}
 \norm{F_h(s)}_{p'}
 &\le Ct^{-\beta d}\norm{z(s)}_p^{\theta_0}
   \bigl(\norm{z(s)}_p+\rho\mathcal Q(s)^{1/2}\bigr)^{1-\theta_0}\\
 &\le Ct^{-\beta d}\left(\norm{z(s)}_p+\rho^{1-\theta_0}\norm{z(s)}_p^{\theta_0}\mathcal Q(s)^{(1-\theta_0)/2}\right)\\
 &\le Ct^{-\beta d}\norm{z(s)}_p
 +Ct^{-\beta d(1+\theta_0)/2}\norm{z(s)}_p^{\theta_0}
      \mathcal Q(s)^{(1-\theta_0)/2}.
\end{aligned}
\end{equation}
With $\Theta=\{\theta_0,1\}$ and
$\mu_\theta=\beta(1+\theta)/(2(\beta+2))$,
\eqref{eq3.110} becomes
\begin{equation}\label{eq3.111}
 \norm{F_h(s)}_{p'}\le C\sum_{\theta\in\Theta}
 t^{-r_2\mu_\theta}\norm{z(s)}_p^\theta
 \mathcal Q(s)^{(1-\theta)/2},\quad s\in I_h,
\end{equation}
where the factor involving $\mathcal Q(s)$ is omitted for $\theta=1$.

\textit{Step 4. Absorption in the weighted energy inequality.}
For $\theta\in\Theta$, set $e_\theta=1-(1-\theta)p'/2$,
so that $0<e_{\theta_0}<e_1=1$.
We omit factors with zero exponent.
By H\"older's and Young's inequalities, the lower bound for
$\mathcal Z_h(s)$ in \eqref{eq:Z-control}, and \eqref{eq3.111},
we obtain for a.e. $s\in I_h$
\begin{equation}\label{eq3.112}
\begin{aligned}
 |\pair{F_h(s)}{z_t(s)}|
 &\le\norm{F_h(s)}_{p'}\norm{z_t(s)}_p\\
 &\le\frac{c\,2^{2-p}}{4}\norm{z_t(s)}_p^p
      +C\norm{F_h(s)}_{p'}^{p'}\\
 &\le \frac14\mathcal Z_h(s)+C\norm{F_h(s)}_{p'}^{p'}\\
 &\le \frac14\mathcal Z_h(s)
  +C\left(\sum_{\theta\in\Theta}t^{-r_2\mu_\theta}
       \norm{z(s)}_p^\theta\mathcal Q(s)^{(1-\theta)/2}\right)^{p'}\\
 &\le \frac14\mathcal Z_h(s)
  +C\sum_{\theta\in\Theta}t^{-r_2\mu_\theta p'}
       \norm{z(s)}_p^{\theta p'}\mathcal Q(s)^{1-e_\theta}.
\end{aligned}
\end{equation}
Since $0\le\eta(s)\le1$,
\[
 \eta(s)\mathcal Q(s)^{1-e_\theta}
=\eta(s)^{e_\theta}\bigl(\eta(s)\mathcal Q(s)\bigr)^{1-e_\theta}
\le\bigl(\sup_{\xi\in I_h}(\eta(\xi)\mathcal Q(\xi))\bigr)^{1-e_\theta}.
\]
As $\theta p'<p$ and $|I_h|\le\tau$, H\"older's inequality and \eqref{eq3.95} give, for every $\sigma\in I_h$,
\begin{equation}\label{eq3.113}
\begin{aligned}
 &\int_a^\sigma\eta(s)\norm{z(s)}_p^{\theta p'}\mathcal Q(s)^{1-e_\theta}\dd s\\
 &\quad\le \bigl(\sup_{\xi\in I_h}(\eta(\xi)\mathcal Q(\xi))\bigr)^{1-e_\theta}\int_a^\sigma\norm{z(s)}_p^{\theta p'}\dd s\\
 &\quad\le\bigl(\sup_{\xi\in I_h}(\eta(\xi)\mathcal Q(\xi))\bigr)^{1-e_\theta}
    (\sigma-a)^{1-\theta p'/p}\left(\int_a^\sigma\norm{z(s)}_p^p\dd s\right)^{\theta p'/p}\\
 &\quad\le \bigl(\sup_{\xi\in I_h}(\eta(\xi)\mathcal Q(\xi))\bigr)^{1-e_\theta}
       \tau^{1-\theta p'/p}\norm{z}_{L^p(I_h\times\Om)}^{\theta p'}\\
 &\quad\le C\bigl(\sup_{\xi\in I_h}(\eta(\xi)\mathcal Q(\xi))\bigr)^{1-e_\theta}
       \tau^{1-\theta p'/p}h^{\theta p'}t^{-r_2\theta p'/p}.
\end{aligned}
\end{equation}

Integrating \eqref{eq3.98} against $\eta(s)$ and using $\eta(a)=0$, we find
\begin{equation}\label{eq:weighted-balance}
\begin{aligned}
 &\eta(\sigma)\mathcal Q(\sigma)+\int_a^\sigma\eta(s)\mathcal Z_h(s)\dd s\\
 &\quad=\int_a^\sigma\bigl(\eta'(s)\mathcal Q(s)+
   \eta(s)\bigl[\mathcal Q'(s)+\mathcal Z_h(s)\bigr]\bigr)\dd s\\
 &\quad=\int_a^\sigma\bigl(\eta'(s)\mathcal Q(s)-\eta(s)\pair{F_h(s)}{z_t(s)}
                      +\eta(s)\mathcal K(s)\bigr)\dd s.
\end{aligned}
\end{equation}
By Cauchy--Schwarz and \eqref{eq3.96},
\[
\begin{aligned}
 \int_a^\sigma\eta(s)|\mathcal K(s)|\dd s
 &\le\int_a^\sigma\norm{z(s)}_2\norm{z_t(s)}_2\dd s\\
 &\le\left(\int_a^\sigma\norm{z(s)}_2^2\dd s\right)^{1/2}
        \left(\int_a^\sigma\norm{z_t(s)}_2^2\dd s\right)^{1/2}\\
 &\le \norm{z}_{L^2(I_h\times\Om)}\norm{z_t}_{L^2(I_h\times\Om)}\\
 &\le Ch\tau t^{-r_V}\le Ct^{-r_V}.
\end{aligned}
\]
Applying \eqref{eq3.106}, \eqref{eq3.112}, and \eqref{eq3.113} to \eqref{eq:weighted-balance},
absorbing the energy and dissipation terms, and taking the supremum
over $\sigma\in I_h$, we obtain
\begin{equation}\label{eq3.114}
\begin{aligned}
 &\sup_{\sigma\in I_h}\left[
   \eta(\sigma)\mathcal Q(\sigma)+\int_a^\sigma\eta(s)\mathcal Z_h(s)\dd s
 \right]\\
 &\quad\le 2\sup_{\sigma\in I_h}\left[\frac34\eta(\sigma)\mathcal Q(\sigma)+\frac12\int_a^\sigma\eta(s)\mathcal Z_h(s)\dd s\right]\\
 &\quad\le 2\sup_{\sigma\in I_h}\biggl[
     \int_a^\sigma\eta'(s)\mathcal Q(s)\dd s
     -\frac14\eta(\sigma)\mathcal Q(\sigma)
     -\frac12\int_a^\sigma\eta(s)\mathcal Z_h(s)\dd s\\
 &\qquad+\int_a^\sigma\eta(s)\bigl(
      |\pair{F_h(s)}{z_t(s)}|+|\mathcal K(s)|\bigr)\dd s\biggr]\\
 &\quad\le C\biggl[t^{-r_V}+t^{-r_2}(h/\tau)^2+\sum_{\theta\in\Theta}
 h^{\theta p'}\tau^{1-\theta p'/p}t^{-r_2(\mu_\theta p'+\theta p'/p)}
 \bigl(\sup_{\xi\in I_h}(\eta(\xi)\mathcal Q(\xi))\bigr)^{1-e_\theta}\biggr].
\end{aligned}
\end{equation}
Only the term with $\theta=\theta_0$ involves $\sup_{\xi\in I_h}(\eta(\xi)\mathcal Q(\xi))$.
Applying Young's inequality with exponents $1/(1-e_{\theta_0})$
and $1/e_{\theta_0}$ to this term, we absorb
$\frac12\sup_{\xi\in I_h}(\eta(\xi)\mathcal Q(\xi))$ into the left-hand side
of \eqref{eq3.114}, since $\mathcal Z_h(s)\ge0$.
More explicitly,
\[
\begin{aligned}
 &C h^{\theta_0p'}\tau^{1-\theta_0p'/p}
 t^{-r_2(\mu_{\theta_0}p'+\theta_0p'/p)}
 \bigl(\sup_{\xi\in I_h}(\eta(\xi)\mathcal Q(\xi))\bigr)^{1-e_{\theta_0}}\\
 &\quad\le\frac12\sup_{\xi\in I_h}(\eta(\xi)\mathcal Q(\xi))
 +C\left(h^{\theta_0p'}\tau^{1-\theta_0p'/p}
 t^{-r_2(\mu_{\theta_0}p'+\theta_0p'/p)}\right)^{1/e_{\theta_0}}.
\end{aligned}
\]
Evaluating the expression under the supremum on the left-hand
side of \eqref{eq3.114} at $\sigma=t-h$
and using $\eta(s)=1$ on $[t-\tau/2,t-h]$, we obtain
\begin{equation}\label{eq3.115}
\begin{aligned}
 &\mathcal Q(t-h)+\int_{t-\tau/2}^{t-h}\mathcal Z_h(s)\dd s\\
 &\quad\le\eta(t-h)\mathcal Q(t-h)+\int_a^{t-h}\eta(s)\mathcal Z_h(s)\dd s\\
 &\quad\le C\biggl[t^{-r_V}+t^{-r_2}(h/\tau)^2+\sum_{\theta\in\Theta}
 \left(h^{\theta p'}\tau^{1-\theta p'/p}
 t^{-r_2(\mu_\theta p'+\theta p'/p)}\right)^{1/e_\theta}\biggr].
\end{aligned}
\end{equation}

\textit{Step 5. Time-scale balance and velocity increments.}
Using $p=\alpha+2$, we can write
\begin{equation}\label{eq:increment-exponents}
 e_\theta=\frac{2(p-1)-p(1-\theta)}{2(p-1)}
 =\frac{\alpha+p\theta}{2(p-1)},\qquad
 r_2\mu_\theta=\frac{\beta d(1+\theta)}2.
\end{equation}
For $\theta\in\Theta$, \eqref{eq:increment-exponents} and the definitions
of $\mu_\theta$ and $e_\theta$ imply
\begin{equation}\label{eq:balance-exponents}
\begin{aligned}
 \mu_\theta p'+\frac{\theta p'}p-e_\theta
 =\frac{p\mu_\theta+\theta}{p-1}-\frac{\alpha+p\theta}{2(p-1)}
 &=\frac{p\beta(1+\theta)+(\beta+2)(2\theta-\alpha-p\theta)}
              {2(p-1)(\beta+2)}\\
 &=\frac{(1+\theta)\bigl(p\beta-\alpha(\beta+2)\bigr)}{2(p-1)(\beta+2)}\\
 &=\frac{(1+\theta)(\beta-\alpha)}{(p-1)(\beta+2)}
 =\frac{1+\theta}{r_2}.
\end{aligned}
\end{equation}
Set $k=2p\theta_0/(\alpha+p\theta_0)$. Since
$\theta\ge\theta_0>\alpha/p$, \eqref{eq:increment-exponents} yields
\[
 1<k=\frac{2p\theta_0}{\alpha+p\theta_0}\le\frac{2p\theta}{\alpha+p\theta}
      =\frac{\theta p'}{e_\theta}<2.
\]
Using \eqref{eq:balance-exponents}, $p'(1-1/p)=1$, and $0<h\le\tau\le t$, we obtain
\begin{equation}\label{eq3.116}
\begin{aligned}
 \left(h^{\theta p'}\tau^{1-\theta p'/p}
     t^{-r_2(\mu_\theta p'+\theta p'/p)}\right)^{1/e_\theta}
 &=\left((h/\tau)^{\theta p'}\tau^{1+\theta}t^{-r_2e_\theta-1-\theta}\right)^{1/e_\theta}\\
 &=t^{-r_2}(h/\tau)^{\theta p'/e_\theta}
          (\tau/t)^{(1+\theta)/e_\theta}
 \le t^{-r_2}(h/\tau)^k.
\end{aligned}
\end{equation}
Since $(h/\tau)^2\le(h/\tau)^k$, \eqref{eq3.115} and
\eqref{eq3.116} yield
\begin{equation}\label{eq3.117}
 \mathcal Q(t-h)+\int_{t-\tau/2}^{t-h}\mathcal Z_h(s)\dd s
 \le C\bigl[t^{-r_V}+t^{-r_2}(h/\tau)^k\bigr].
\end{equation}

Since $z_t\in C(I_h;L^2(\Om))$, \eqref{eq:difference-definitions} and \eqref{eq:difference-energy} imply
$\norm{v(t)-v(t-h)}_2^2=\norm{z_t(t-h)}_2^2\le2\mathcal Q(t-h)$,
which proves \eqref{eq3.92} by \eqref{eq3.117}.
By $L^p(\Om)\hookrightarrow L^2(\Om)$ and \eqref{eq:Z-control},
\[
 \norm{v(s+h)-v(s)}_2^p=\norm{z_t(s)}_2^p\le|\Om|^{p/2-1}\norm{z_t(s)}_p^p\le C\mathcal Z_h(s)
\]
for a.e. $s\in I_h$.
Integrating over $[t-\tau/2,t-h]$ and using \eqref{eq3.117}
proves \eqref{eq3.93}.
\end{proof}

\begin{proof}[Proof of Theorem~\ref{thm2.8}]
For $s\ge t>0$, restarting the solution at time $s-t$ and using
Proposition~\ref{prop2.1}, we obtain
\[
 \norm{\Pi u_t(s)}_2^2\le \sup_{(u_0,u_1)\in\mathcal X}\norm{\Pi u_t(t)}_2^2.
\]
Averaging over $[t,2t]$ and taking the supremum over the initial data
yields
\begin{equation}\label{eq:average-pointwise}
 \sup_{(u_0,u_1)\in\mathcal X}\frac1t\int_t^{2t}\norm{\Pi u_t(s)}_2^2\dd s
 \le \sup_{(u_0,u_1)\in\mathcal X}\norm{\Pi u_t(t)}_2^2.
\end{equation}
Since every admissible $\Pi$ is an orthogonal projection in $L^2(\Om)$,
\eqref{eq2.2}, \eqref{eq2.4}, and \eqref{eq2.6} imply
\begin{equation}\label{eq:pointwise-energy}
 \sup_{(u_0,u_1)\in\mathcal X}\norm{\Pi u_t(t)}_2^2\le 2\sup_{(u_0,u_1)\in\mathcal X} E(t).
\end{equation}
In Steps~2 and~3 we use \eqref{eq1.5} on $(0,2)$.

\textit{Step 1. Sharp bounds for $0<\alpha\le\alpha_c$.}
By \eqref{eq2.22} and \eqref{eq2.23}, $r_S=r_1$.
Squaring \eqref{eq3.21} in Lemma~\ref{lem3.2}, we find that
\[
 \sup_{(u_0,u_1)\in\mathcal X}\frac1t\int_t^{2t}\norm{\Pi u_t(s)}_2^2\dd s
 \ge c_*(t^{-1/\alpha})^2=c_*t^{-r_1}.
\]
Under \textup{(N)}, this also holds for $\Pi=\mathcal I$ since
$\norm{\Pi_0u_t(s)}_2\le\norm{u_t(s)}_2$.
Thus, by \eqref{eq:average-pointwise}, \eqref{eq:pointwise-energy}, and \eqref{eq2.30}, for all sufficiently small $t>0$,
\[
\begin{aligned}
 c_*t^{-r_1}
\le \sup_{(u_0,u_1)\in\mathcal X}\frac1t\int_t^{2t}\norm{\Pi u_t(s)}_2^2\dd s\le \sup_{(u_0,u_1)\in\mathcal X}\norm{\Pi u_t(t)}_2^2
 \le 2\sup_{(u_0,u_1)\in\mathcal X} E(t)\le Ct^{-r_1},
\end{aligned}
\]
which proves \eqref{eq2.37}.

\textit{Step 2. Time-averaged upper bound for
$\alpha_c<\alpha<\beta$.}
Since $r_S=r_2$ by \eqref{eq:above-critical}, \eqref{eq1.5} and \eqref{eq2.9} show that
$E(t)\le Ct^{-r_2}$ for $0<t\le1$.
By the $L^2$-contraction property of $\Pi$, H\"older's inequality
on $(t,2t)\times\Om$, and \eqref{eq2.15},
\begin{equation}\label{eq3.118}
\begin{aligned}
 \frac1t\int_t^{2t}\norm{\Pi u_t(s)}_2^2\dd s
 &\le\frac1t\int_t^{2t}\!\!\int_\Om |u_t(s,x)|^2\dd x\dd s\\
 &\le \frac{(t|\Om|)^{1-2/p}}{t}
 \left(\int_t^{2t}\norm{u_t(s)}_p^p\dd s\right)^{2/p}\\
 &\le C\left(\frac1t\int_t^{2t}\norm{u_t(s)}_p^p\dd s\right)^{2/p}\\
 &=C\left(\frac{E(t)-E(2t)}{ct}\right)^{2/p}\\
 &\le C\left(\frac{E(t)}{t}\right)^{2/p}
 \le Ct^{-2(r_2+1)/p}.
\end{aligned}
\end{equation}
Set $d=r_2/(\beta+2)=(\alpha+1)/(\beta-\alpha)$. Then
\begin{equation}\label{eq3.119}
 r_2+1
 =\frac{(\alpha+1)(\beta+2)+\beta-\alpha}{\beta-\alpha}
 =\frac{p(\beta+1)}{\beta-\alpha}
 =p(d+1)=\frac{pr_V}{2}.
\end{equation}
Taking the supremum over the initial data in \eqref{eq3.118}
and using \eqref{eq3.119} yields
\begin{equation}\label{eq:sharp-average-upper}
 \sup_{(u_0,u_1)\in\mathcal X}\frac1t\int_t^{2t}\norm{\Pi u_t(s)}_2^2\dd s
 \le Ct^{-r_V},\quad 0<t\le1.
\end{equation}

\textit{Step 3. Matching lower bounds for $\alpha_c<\alpha<\beta$.}
For $0<t\le t_0$, take the data \eqref{eq3.66} with
$A=\delta t^{-d}$ and $K=A^{\beta/2}$ as in \eqref{eq:osc-scales}
in the proof of Theorem~\ref{thm2.7}.
Since $\phi_K$ has zero mean by \eqref{eq3.62},
$\Pi\phi_K=\phi_K$. By \eqref{eq3.65}, \eqref{eq3.67},
and \eqref{eq1.5}, for $L\ge2$ with $Lt\le1$,
\[
\begin{aligned}
\norm{\Pi u(t)}_2
&\ge\frac{\pair{\Pi u(t)}{\phi_K}}{\norm{\phi_K}_2}
=\frac{\pair{u(t)}{\phi_K}}{\norm{\phi_K}_2}\ge c_*A,\\
\norm{\Pi u(Lt)}_2
&\le\norm{u(Lt)}_2
\le C\norm{u(Lt)}_{\beta+2}
\le C(Lt)^{-r_2/(\beta+2)}=CL^{-d}t^{-d},
\end{aligned}
\]
with constants independent of $t$ and $L$.
Fix an integer $L\ge2$ such that $CL^{-d}\le c_*\delta/2$
and take $0<t\le\min\{t_0,L^{-1}\}$.
With this choice,
\begin{equation}\label{eq:displacement-gap}
 \norm{\Pi u(Lt)}_2\le CL^{-d}t^{-d}
 \le\frac{c_*\delta}{2}t^{-d}=\frac{c_*A}{2},
 \quad
 \norm{\Pi u(t)}_2-\norm{\Pi u(Lt)}_2\ge\frac{c_*A}{2}.
\end{equation}

For $j=1,\ldots,L-1$, we restart the solution at $(j-1)t$
and bound its time average by the supremum over all initial data.
Thus
\[
\begin{aligned}
 \int_{jt}^{(j+1)t}\norm{\Pi u_t(s)}_2^2\dd s
 =\int_t^{2t}\norm{\Pi u_t(s+(j-1)t)}_2^2\dd s \le t\sup_{(u_0,u_1)\in\mathcal X}\frac1t\int_t^{2t}\norm{\Pi u_t(s)}_2^2\dd s.
\end{aligned}
\]
Summing these bounds and using \eqref{eq:displacement-gap}, \eqref{eq2.14}, and Cauchy--Schwarz,
we obtain
\[
\begin{aligned}
 \frac14 c_*^2A^2
 &\le\bigl(\norm{\Pi u(t)}_2-\norm{\Pi u(Lt)}_2\bigr)^2\\
 &\le\norm{\Pi u(Lt)-\Pi u(t)}_2^2\\
 &=\left\|\int_t^{Lt}\Pi u_t(s)\dd s\right\|_2^2\\
 &\le (L-1)t\int_t^{Lt}\norm{\Pi u_t(s)}_2^2\dd s\\
 &=(L-1)t\sum_{j=1}^{L-1}\int_{jt}^{(j+1)t}
       \norm{\Pi u_t(s)}_2^2\dd s\\
 &\le (L-1)^2t^2\sup_{(u_0,u_1)\in\mathcal X}\frac1t\int_t^{2t}\norm{\Pi u_t(s)}_2^2\dd s.
\end{aligned}
\]
Dividing by $(L-1)^2t^2$ yields the lower bound
\[
 \frac{c_*^2A^2}{4(L-1)^2t^2}
 =\frac{c_*^2\delta^2}{4(L-1)^2}\,t^{-2(d+1)},
\]
whose positive coefficient is independent of $t$ and will again be denoted by $c_*$.
Since $A=\delta t^{-d}$ and $r_V=2(d+1)$, \eqref{eq:average-pointwise} yields
\begin{equation}\label{eq:sharp-velocity-lower}
\begin{aligned}
 c_*t^{-r_V}=c_*t^{-2(d+1)}
 \le \sup_{(u_0,u_1)\in\mathcal X}\frac1t\int_t^{2t}\norm{\Pi u_t(s)}_2^2\dd s
 \le \sup_{(u_0,u_1)\in\mathcal X}\norm{\Pi u_t(t)}_2^2.
\end{aligned}
\end{equation}
Together with \eqref{eq:sharp-average-upper}, this proves the time-averaged bounds
and the fixed-time lower bound in \eqref{eq2.38}.

\textit{Step 4. Upper bound at the prescribed time via dyadic averages.}
Let $u$ be any energy solution and $k\in(1,2)$ be as in
Lemma~\ref{lem3.4}. Fix $t>0$ sufficiently small and set
$v=u_t$, $\tau=t/8$, $\ell_0=\tau/8$, and
\begin{equation}\label{eq:dyadic-average}
 A_\ell(t)=\frac1\ell\int_{t-\ell}^t v(s)\dd s,
 \quad 0<\ell\le\ell_0.
\end{equation}
Since $\ell_0=t/64$, Cauchy--Schwarz and \eqref{eq:sharp-average-upper} applied at $t/2$
with $\Pi=\mathcal I$ show
\begin{equation}\label{eq:initial-average}
\begin{aligned}
 \norm{A_{\ell_0}(t)}_2^2
 &\le\frac1{\ell_0}\int_{t-\ell_0}^t\norm{v(s)}_2^2\dd s
 \le\frac1{\ell_0}\int_{t/2}^t\norm{v(s)}_2^2\dd s\\
 &\le\frac{t}{2\ell_0}
 \sup_{(u_0,u_1)\in\mathcal X}\frac{2}{t}\int_{t/2}^t\norm{u_t(s)}_2^2\dd s
 \le Ct^{-r_V}.
\end{aligned}
\end{equation}

Set $\ell_j=2^{-j}\ell_0$ for $j=0,1,\ldots$ and let $n$ be
the first index such that $t^{-r_2}(\ell_n/\tau)^k\le t^{-r_V}$.
Such an index exists because $\ell_j/\tau=2^{-j}/8$ and
\[
 t^{-r_2}(\ell_j/\tau)^k\le t^{-r_V}
 \quad\Longleftrightarrow\quad
 2^{-jk}\le 8^k t^{r_2-r_V},
\]
where the right-hand side is positive for each fixed $t>0$.
For $0\le j<n$, write $\ell=\ell_j$. By \eqref{eq:dyadic-average},
\[
\begin{aligned}
 A_{\ell/2}(t)-A_\ell(t)
 &=\frac1\ell\left(\int_{t-\ell/2}^t v(s)\dd s
                 -\int_{t-\ell}^{t-\ell/2}v(s)\dd s\right)\\
 &=\frac1\ell\int_{t-\ell}^{t-\ell/2}
    \bigl(v(s+\ell/2)-v(s)\bigr)\dd s.
\end{aligned}
\]
Since $\ell\le\tau/8$, we may apply \eqref{eq3.93} with $h=\ell/2$.
Indeed, $[t-\ell,t-\ell/2]\subset[t-\tau/2,t-h]$ for this value of $h$.
By H\"older's inequality, $t^{-r_V}<t^{-r_2}(\ell/\tau)^k$,
and \eqref{eq3.119},
\begin{equation}\label{eq3.121}
\begin{aligned}
 \norm{A_{\ell/2}(t)-A_\ell(t)}_2
 &\le\frac1\ell\int_{t-\ell}^{t-\ell/2}
      \norm{v(s+\ell/2)-v(s)}_2\dd s\\
 &\le C\ell^{-1/p}
 \left(\int_{t-\ell}^{t-\ell/2}
      \norm{v(s+\ell/2)-v(s)}_2^p\dd s\right)^{1/p}\\
 &\le C\ell^{-1/p}\bigl[t^{-r_V}+t^{-r_2}(\ell/\tau)^k\bigr]^{1/p}\\
 &\le C\ell^{-1/p}t^{-r_2/p}(\ell/\tau)^{k/p}\\
 &\le C\tau^{-1/p}t^{-r_2/p}(\ell/\tau)^{(k-1)/p}\\
 &=C\,8^{1/p}t^{-(r_2+1)/p}(\ell/\tau)^{(k-1)/p}\\
 &\le Ct^{-r_V/2}(\ell/\tau)^{(k-1)/p}.
\end{aligned}
\end{equation}
Telescoping and using \eqref{eq:initial-average}, \eqref{eq3.121}, and $k>1$, we obtain
\begin{equation}\label{eq:last-average}
\begin{aligned}
 \norm{A_{\ell_n}(t)}_2
 &\le\norm{A_{\ell_0}(t)}_2
    +\sum_{j=0}^{n-1}\norm{A_{\ell_{j+1}}(t)-A_{\ell_j}(t)}_2\\
 &\le\norm{A_{\ell_0}(t)}_2
    +Ct^{-r_V/2}\sum_{j=0}^{n-1}2^{-j(k-1)/p}\\
 &\le\norm{A_{\ell_0}(t)}_2+
         \frac{Ct^{-r_V/2}}{1-2^{-(k-1)/p}}
 \le Ct^{-r_V/2}.
\end{aligned}
\end{equation}

For $0<h\le\ell_n$, the choice of $n$ and \eqref{eq3.92} imply
\[
 \norm{v(t)-v(t-h)}_2\le C[t^{-r_V}+ t^{-r_2}(\ell_n/\tau)^k]^{1/2}\le Ct^{-r_V/2}.
\]
Combining this estimate with \eqref{eq:dyadic-average} and \eqref{eq:last-average}, we obtain
\[
\begin{aligned}
 \norm{v(t)}_2
 &=\left\|A_{\ell_n}(t)+\frac1{\ell_n}\int_0^{\ell_n}
                  \bigl(v(t)-v(t-h)\bigr)\dd h\right\|_2\\
 &\le\norm{A_{\ell_n}(t)}_2+
 \left\|\frac1{\ell_n}\int_0^{\ell_n}\bigl(v(t)-v(t-h)\bigr)\dd h\right\|_2\\
 &\le\norm{A_{\ell_n}(t)}_2
   +\frac1{\ell_n}\int_0^{\ell_n}\norm{v(t)-v(t-h)}_2\dd h
 \le Ct^{-r_V/2}.
\end{aligned}
\]
Since this bound is uniform in the initial data and $\Pi$ is
contractive in $L^2(\Om)$, we obtain
\[
 \sup_{(u_0,u_1)\in\mathcal X}\norm{\Pi u_t(t)}_2^2\le Ct^{-r_V}.
\]
Together with \eqref{eq:sharp-average-upper} and \eqref{eq:sharp-velocity-lower}, this proves \eqref{eq2.38}.
\end{proof}

\appendix
\section{Global energy solutions}\label{app:energy-solutions}

\begin{proof}[Proof of Proposition~\ref{prop2.1}]
\textit{Step 1. Maximal monotonicity.}
Equip $\mathcal X$ with the inner product induced by
\eqref{eq2.8} in the first component. Define
\begin{equation}\label{eq:operator}
\begin{aligned}
 \mathcal A(u,v)
&=\bigl(-v,(\mathcal B+\mathcal I)u+g(v)\bigr),\\
 D(\mathcal A)
 &=\{(u,v)\in V\times\mathcal W\colon
   (\mathcal B+\mathcal I)u+g(v)\in L^2(\Om)\},
\end{aligned}
\end{equation}
where the sum in the second component is understood in $\mathcal W'$.
The domain $D(\mathcal A)$ contains all pairs of finite
linear combinations of smooth eigenfunctions of $\mathcal B$
and is therefore dense in $\mathcal X$ by the spectral theorem.
For $U_i=(u_i,v_i)\in D(\mathcal A)$, the symmetry of
$a_{\mathcal B+\mathcal I}$ and the monotonicity of $g$ yield
\begin{equation}\label{eqA.1}
\begin{aligned}
 &(\mathcal A U_1-\mathcal A U_2,U_1-U_2)_{\mathcal X}\\
 &\quad=-a_{\mathcal B+\mathcal I}(v_1-v_2,u_1-u_2)
          +a_{\mathcal B+\mathcal I}(u_1-u_2,v_1-v_2)\\
 &\qquad+\int_\Om[g(v_1)-g(v_2)](v_1-v_2)\dd x\\
 &\quad=\int_\Om [g(v_1)-g(v_2)](v_1-v_2)\dd x\ge0.
\end{aligned}
\end{equation}

By \eqref{eq:operator}, for $(h,k)\in\mathcal X$, the resolvent equation
$(\mathcal I+\mathcal A)(u,v)=(h,k)$ reduces to $u=h+v$ and
\begin{equation}\label{eq:resolvent}
 v+(\mathcal B+\mathcal I)v+g(v)
 =k-(\mathcal B+\mathcal I)h
 \quad\text{in }\mathcal W'.
\end{equation}
The left-hand side defines a continuous monotone operator
from the reflexive space $\mathcal W$ into $\mathcal W'$.
By \eqref{eq2.8},
\[
 \big\langle v+(\mathcal B+\mathcal I)v+g(v),v
 \big\rangle_{\mathcal W',\mathcal W}
 =a_{\mathcal B}(v,v)+2\norm{v}_2^2+c\norm{v}_p^p\ge c_*\bigl(\norm{v}_V^2+\norm{v}_p^p\bigr),
\]
so the operator is coercive.
Indeed, $p>2$ and the sum norm on $\mathcal W$ imply
\[
 \norm{v}_{\mathcal W}^2
 \le2\norm{v}_V^2+2\norm{v}_p^2
 \le 2\bigl(\norm{v}_V^2+\norm{v}_p^p+1\bigr).
\]
The Browder--Minty theorem yields a solution $v\in\mathcal W$ of \eqref{eq:resolvent}.
Since $(\mathcal B+\mathcal I)u+g(v)=k-v\in L^2(\Om)$,
we have $(u,v)\in D(\mathcal A)$.
Thus $\mathcal I+\mathcal A$ is onto, and $\mathcal A$
is maximal monotone by Minty's criterion.

\textit{Step 2. Global strong solutions.}
With $U(t)=(u(t),v(t))$ and $\mathcal F(u,v)=(0,u-f(u))$,
\eqref{eq1.1} reads $U'(t)+\mathcal A U(t)=\mathcal F(U(t))$.
By \eqref{eq2.11} for $\beta>0$ and linearity for $\beta=0$,
$\mathcal F$ is Lipschitz on bounded subsets of $\mathcal X$.
For $R>0$, let $\mathcal F_R$ be the globally Lipschitz map
obtained by applying $\mathcal F$ after metric projection
onto the closed ball of radius $R$ centered at zero in
$\mathcal X$.
By Step~1 and \cite[Theorem~3.17 and Remark~3.14]{B1973},
for each $U(0)\in D(\mathcal A)$ the equation
\begin{equation}\label{eq:truncated}
 U'(t)+\mathcal A U(t)=\mathcal F_R(U(t))
\end{equation}
has a unique global strong solution with
$U\in W^{1,\infty}(0,T;\mathcal X)$ for every $T>0$
and $U(t)\in D(\mathcal A)$ almost everywhere.

Since $u_t=v\in C([0,T];L^2(\Om))$ and
$\mathcal A U(\cdot)=\mathcal F_R(U(\cdot))-U'(\cdot)\in L^\infty(0,T;\mathcal X)$,
\eqref{eqA.1} implies
\[
 c\norm{u_t(\cdot)}_p^p
 =(\mathcal A U(\cdot),U(\cdot))_{\mathcal X}\in L^\infty(0,T).
\]
For $R>\norm{U(0)}_{\mathcal X}$, up to the first time
$\norm{U(t)}_{\mathcal X}=R$, we have
$\mathcal F_R(U(t))=\mathcal F(U(t))$.
In the chosen inner product,
\[
 E(t)=\frac12\norm{U(t)}_{\mathcal X}^2
        -\frac12\norm{u(t)}_2^2+P(u(t)).
\]
Taking the inner product of \eqref{eq:truncated} with $U(t)$ and using \eqref{eq2.12},
we obtain
\[
\begin{aligned}
 E'(t)&=\frac12\frac{\dd}{\dd t}\norm{U(t)}_{\mathcal X}^2
       -\pair{u(t)-f(u(t))}{u_t(t)}\\
 &=-(\mathcal A U(t),U(t))_{\mathcal X}
 =-c\norm{u_t(t)}_p^p
 \quad\text{a.e.}
\end{aligned}
\]
Since $E(\cdot)$ is absolutely continuous, integration yields
\eqref{eq2.15}. By \eqref{eq2.9} and H\"older's inequality,
\begin{equation}\label{eq:state-bound}
\begin{aligned}
 \norm{U(t)}_{\mathcal X}^2
 &=2E(t)-2P(u(t))+\norm{u(t)}_2^2\\
 &\le 2E(t)+\norm{u(t)}_2^2
 \le 2E(0)+C\norm{u(t)}_{\beta+2}^2\\
 &\le 2E(0)+CE(0)^{2/(\beta+2)}.
\end{aligned}
\end{equation}
Choosing $R^2$ larger than the bound in \eqref{eq:state-bound} precludes a first
contact with the sphere. Therefore, $u$ is a global strong
solution of \eqref{eq1.1} satisfying \eqref{eq2.15}.

\textit{Step 3. Stability and approximation.}
Fix $T>0$. For any solution $u$ of \eqref{eq1.1} satisfying
\eqref{eq2.14}, we have $f(u)\in C([0,T];L^2(\Om))$ and
$g(u_t)\in L^{p'}(Q_T)$. Applying \eqref{eq2.17} with
$z(\cdot)=u(\cdot)$, $F(\cdot)=-f(u(\cdot))$ and $G(\cdot)=-g(u_t(\cdot))$ and using \eqref{eq2.12}
establishes \eqref{eq2.15}.

Let $u_1,u_2$ be two such solutions with initial energies
at most $M$, and set $z(t)=u_1(t)-u_2(t)$. By the same argument as in \eqref{eq:state-bound},
\[
 \sup_{0\le t\le T}\norm{u_i(t)}_V\le C\bigl(M^{1/2}+M^{1/(\beta+2)}\bigr)\le C(1+M)^{1/2}.
\]
Applying \eqref{eq2.17} to the difference equation and adding
$\frac12\frac{\dd}{\dd t}\norm{z(t)}_2^2$, we obtain from
\eqref{eq3.6}, \eqref{eq2.8} and \eqref{eq2.11}
(or linearity of $f$ for $\beta=0$)
\begin{equation}\label{eqA.2}
\begin{aligned}
 &\frac{\dd}{\dd t}\mathcal E_{\mathcal B+\mathcal I}(z)(t)
 +c\,2^{2-p}\norm{z_t(t)}_p^p\\
 &\quad\le\frac{\dd}{\dd t}\mathcal E_{\mathcal B+\mathcal I}(z)(t)
 +\int_\Om\bigl[g(u_{1,t}(t,x))-g(u_{2,t}(t,x))\bigr]z_t(t,x)\dd x\\
 &\quad=\pair{z(t)-\bigl(f(u_1(t))-f(u_2(t))\bigr)}{z_t(t)}\\
 &\quad\le\bigl(\norm{z(t)}_2+
        \norm{f(u_1(t))-f(u_2(t))}_2\bigr)\norm{z_t(t)}_2\\
 &\quad\le C(1+M)^{\beta/2}\norm{z(t)}_V\norm{z_t(t)}_2\\
 &\quad\le C(1+M)^{\beta/2}
 \mathcal E_{\mathcal B+\mathcal I}(z)(t).
\end{aligned}
\end{equation}
Dropping the nonnegative dissipation term first, we find
\[
 \mathcal E_{\mathcal B+\mathcal I}(z)(t)
 \le \exp\bigl(C(1+M)^{\beta/2}t\bigr)
          \mathcal E_{\mathcal B+\mathcal I}(z)(0),\qquad 0\le t\le T.
\]
Retaining the dissipation term and integrating over $[0,t]$, we obtain
\[
\begin{aligned}
 &\mathcal E_{\mathcal B+\mathcal I}(z)(t)
 +c\,2^{2-p}\int_0^t\norm{z_t(s)}_p^p\dd s\\
 &\quad\le\mathcal E_{\mathcal B+\mathcal I}(z)(0)
 +C(1+M)^{\beta/2}\int_0^t
        \mathcal E_{\mathcal B+\mathcal I}(z)(s)\dd s.
\end{aligned}
\]
Gr\"onwall's inequality and integration of \eqref{eqA.2} yield
\begin{equation}\label{eqA.3}
\begin{aligned}
 &\sup_{0\le t\le T}\mathcal E_{\mathcal B+\mathcal I}(z)(t)
 +\int_0^T\norm{z_t(t)}_p^p\dd t\\
 &\quad\le C\mathcal E_{\mathcal B+\mathcal I}(z)(0)
  +C(1+M)^{\beta/2}\int_0^T\mathcal E_{\mathcal B+\mathcal I}(z)(t)\dd t\\
 &\quad\le C_{T,M}\mathcal E_{\mathcal B+\mathcal I}(z)(0).
\end{aligned}
\end{equation}
This proves uniqueness and continuous dependence in both spaces.

Choose initial data in $D(\mathcal A)$ converging to
$(u_0,u_1)$ in $\mathcal X$. Their energies are uniformly
bounded by the Sobolev embedding. By \eqref{eqA.3}, the
corresponding strong solutions from Step~2 have states $U_n$
Cauchy in $C([0,T];\mathcal X)$ and velocities $u_{n,t}$
Cauchy in $L^p(Q_T)$ for every $T>0$.
The limits agree on overlapping intervals.
Writing $u$ for the limit of $u_n$, both velocity limits
coincide with $u_t$ in distributions.
Thus $u$ satisfies \eqref{eq2.14} with the prescribed initial data.

By continuity of $f:V\to L^2(\Om)$ and
$g:L^p(Q_T)\to L^{p'}(Q_T)$,
\begin{equation}\label{eq:nonlinear-limit}
 f(u_n)\to f(u)\quad\text{in }C([0,T];L^2(\Om)),\quad
 g(u_{n,t})\to g(u_t)\quad\text{in }L^{p'}(Q_T).
\end{equation}
By the mean value theorem and H\"older's inequality with $1/p'=\alpha/p+1/p$,
\[
 \norm{g(u_{n,t})-g(u_t)}_{L^{p'}(Q_T)}
 \le C\bigl(\norm{u_{n,t}}_{L^p(Q_T)}^\alpha+
             \norm{u_t}_{L^p(Q_T)}^\alpha\bigr)
       \norm{u_{n,t}-u_t}_{L^p(Q_T)}
 \longrightarrow0.
\]
Using \eqref{eq:nonlinear-limit}, we pass to the limit in \eqref{eq2.16} with
$z(\cdot)=u_n(\cdot)$, $F(\cdot)=-f(u_n(\cdot))$ and $G(\cdot)=-g(u_{n,t}(\cdot))$.
This shows that $u$ solves \eqref{eq1.1} and therefore satisfies \eqref{eq2.15}.
\end{proof}

\section*{Disclosure on AI Use}

The author benefited from discussions with ChatGPT 6.2 in
developing the ideas of this paper, particularly the spectral-packet
construction in Lemma~\ref{lem3.2} and the weighted time-difference
estimates in Lemma~\ref{lem3.4}. ChatGPT 6.3 was used primarily
to polish the English and improve the presentation of several
proofs.  The author assumes responsibility for all content.


\begin{thebibliography}{99}

\bibitem{AH2019}
M. Abdelli, A. Haraux, The universal bound property for a class of second order ODEs, Port. Math. 76 (2019) 49--56.

\bibitem{ABH2013}
F. Aloui, I. Ben Hassen, A. Haraux, Compactness of trajectories
to some nonlinear second order evolution equations and applications,
J. Math. Pures Appl. 100 (2013) 295--326.

\bibitem{B1973}
H. Br\'ezis, Op\'erateurs maximaux monotones et semi-groupes de
contractions dans les espaces de Hilbert, North-Holland Mathematics
Studies, vol.~5, North-Holland, Amsterdam, 1973.


\bibitem{C1992}
A. Carpio, Sharp estimates of the energy for the solutions of some dissipative second order evolution equations, Potential Anal. 1 (1992) 265--289.

\bibitem{C1994}
A. Carpio, Existence of global solutions to some nonlinear dissipative wave equations, J. Math. Pures Appl. (9) 73 (1994) 471--488.

\bibitem{FL2025}
R. L. Frank, S. Larson, Riesz means asymptotics for Dirichlet and Neumann Laplacians on Lipschitz domains, Invent. Math. 241 (2025) 999--1079.

\bibitem{GGH2020}
M. Ghisi, M. Gobbino, A. Haraux, Universal bounds for a class of second order evolution equations and applications, J. Math. Pures Appl. (9) 142 (2020) 184--203.

\bibitem{H1981}
U. Haagerup,
The best constants in the Khintchine inequality,
Studia Math. 70 (1981) 231--283.

\bibitem{H1987}
A. Haraux, Semi-linear hyperbolic problems in bounded domains, Math. Rep. 3 (1987), Part 1, i--xxiv and 1--281.

\bibitem{HZ1988}
A. Haraux, E. Zuazua, Decay estimates for some semilinear
damped hyperbolic problems, Arch. Ration. Mech. Anal. 100 (1988) 191--206.

\bibitem{H2006}
A. Haraux, Decay rate of the range component of solutions to some semilinear evolution equations, Nonlinear Differ. Equ. Appl. 13 (2006) 435--445.

\bibitem{H2011}
A. Haraux, Sharp decay estimates of the solutions to a
class of nonlinear second order ODE's, Anal. Appl. 9 (2011) 49--69.

\bibitem{H2019}
A. Haraux, Some simple problems for the next generations, in: Partial Differential Equations Arising from Physics and Geometry, London Math. Soc. Lecture Note Ser., vol. 450, Cambridge Univ. Press, Cambridge, 2019, pp. 296--310.

\bibitem{H2025}
A. Haraux, The universal bound property, C. R. Math. 363 (2025) 1499--1506.

\bibitem{LT2001}
H. A. Levine, G. Todorova, Blow up of solutions of the Cauchy problem
for a wave equation with nonlinear damping and source terms and positive
initial energy, Proc. Amer. Math. Soc. 129 (2001) 793--805.

\bibitem{L2017}
P. Lindqvist, Notes on the $p$-Laplace Equation, 2nd edition, University of Jyväskylä, Department of Mathematics and Statistics, Report 161, 2017.

\bibitem{S1998}
P. Souplet, Critical exponents, special large-time behavior and oscillatory blow-up in nonlinear ODE's, Differential Integral Equations 11 (1998) 147--167.

\bibitem{S1966}
W. A. Strauss, On continuity of functions with values in various Banach
spaces, Pacific J. Math. 19 (1966) 543--551.

\end{thebibliography}
\end{document}